\documentclass[probabilitylayout,preprint]{preprintart}

\RequirePackage{amsthm,amsmath,amsfonts,amssymb}
\RequirePackage[numbers]{natbib}
\usepackage{graphicx,xcolor}
\usepackage{placeins}
\usepackage{tikz}
\usetikzlibrary{shapes.geometric,calc}
\usepackage[mathscr]{euscript}
\usepackage{xspace}
\usepackage[normalem]{ulem}
\usepackage{todonotes}
\usepackage{hyperref}
\hypersetup{colorlinks=true,linkcolor=black,citecolor=black,urlcolor=black}

\startlocaldefs
\newcommand{\Rae}{\text{resolvent-a.e.}\xspace}
\renewcommand{\theHequation}{\thesection.\arabic{equation}}
\theoremstyle{plain}
\newtheorem{theorem}{Theorem}
\newtheorem{corollary}{Corollary}
\newtheorem{proposition}{Proposition}
\newtheorem{lemma}{Lemma}
\theoremstyle{definition}
\newtheorem{definition}{Definition}
\newtheorem{example}{Example}
\theoremstyle{definition}
\newtheorem{remark}{Remark}
\newcommand{\sW}{{\mathscr{W}}}
\newcommand{\sV}{{\mathscr{V}}}
\newcommand{\sJ}{{\mathscr{J}}}
\newcommand{\EE}{\mathbb{E}}
\newcommand{\NN}{\mathbb{N}}
\newcommand{\RR}{\mathbb{R}}
\newcommand{\ee}{\mathrm{e}}
\newcommand{\calC}{\mathcal{C}}

\newcommand{\calS}{\mathcal{S}}
\newcommand{\calL}{\mathcal{L}}
\newcommand{\calH}{\mathcal{H}}
\newcommand{\calT}{\mathcal{T}}
\newcommand{\dd}{\mathrm{d}}
\newcommand{\calX}{\mathcal{X}}
\newcommand{\calF}{\mathcal{F}}
\newcommand{\PP}{\mathbb{P}}
\newcommand{\MP}{\mathcal M_r^{\mathrm P}}
\newcommand{\MD}{\mathcal M_r^{\mathrm D}}
\allowdisplaybreaks
\endlocaldefs

\begin{document}

\begin{frontmatter}
\title{Poisson optimal stopping and its high-intensity limit}
\runtitle{Poisson optimal stopping and its high-intensity limit}
\begin{aug}
\author{\inits{R.-J.}\fnms{Rutger-Jan}~\snm{Lange}}
\author{\inits{D.}\fnms{Daniel}~\snm{Ralph}}
\end{aug}
\begin{abstract}
We study optimal stopping for a Hunt process when stopping is restricted to the arrival times of an independent Poisson process, together with its high-intensity limit in which the Poisson arrival rate diverges. Our approach requires only resolvent integrability of the running and terminal
rewards, and uses neither generator equations nor smooth fit. 
First, for a given Poisson arrival rate, we show that
 the optimal value is the unique fixed point, in a natural function class, of the Poisson optional stopping times (POST) operator, defined through the resolvent.  The fixed point also yields an optimal policy among all history-dependent and randomized policies: stop at the first Poisson arrival for which the state lies in the  stopping set.
Second, as the arrival rate tends to infinity, the Poisson values increase to the high-intensity limit, which we characterize as the least function 
whose difference from the value of continuing forever is supermedian, allowing for infinite values,
and which majorizes the terminal reward up to
resolvent-null sets, that is, sets in which the process spends no time. 
Finally, we show that the high-intensity limit  equals the value of the classical (unrestricted) stopping problem if and only if the high-intensity limit majorizes the terminal reward pointwise. 
A sufficient condition for this is Poisson lower semicontinuity of the reduced reward, a new regularity condition that can hold even when classical conditions 
such as lower semicontinuity and Shiryaev's small-time condition fail. When the classical  value is finite, any of these regularity conditions also yields a generalized Dynkin
least-excessive-majorant characterization with a running reward. Together, these results provide a unified theory
of Poisson optimal stopping and its high-intensity
limit. 
\end{abstract}
\begin{keyword}[class=MSC]
\kwdgroup[type=primary]{\kwd{49K45} \kwd{60G40}}
\kwdgroup[type=secondary]{\kwd{60J35} \kwd{60J45}}
\end{keyword}
\begin{keyword}
\kwd{Hunt process}
\kwd{Poisson arrival times}
\kwd{resolvent operator}
\kwd{excessive functions}
\kwd{supermedian functions}
\end{keyword}
\end{frontmatter}

\section{Introduction}

Classical optimal stopping for continuous-time Markov
processes allows stopping at any stopping time. The associated value functions can be characterized through Snell envelopes,
excessive majorants, and free-boundary or variational
methods
\cite{snell1952applications,dynkin1963optimal,
taylor1968optimal,shiryaev1978optimal,peskir2006optimal}.
As Kai Lai Chung observed, ``A major device to `tame'
the continuum of time is the use of random times''
\cite[Sec.~1.3]{chung2006markov}.
One way to exploit this idea in the context of
optimal stopping is to restrict stopping opportunities
to the arrivals of an independent Poisson process.
The resulting \emph{Poisson optimal stopping problem}
can effectively be treated as a discrete-time problem,
with the exponential interarrival times yielding a
simple Bellman equation. We also study its high-intensity limit, in which the Poisson arrival rate diverges. As it turns out, this approach sheds new light on the classical optimal stopping problem, too.

\textbf{Three questions.} We study Poisson optimal stopping problems for
Hunt processes on general multidimensional state spaces. We focus on three questions:
\begin{enumerate}
\item Can the optimal stopping value for a fixed Poisson arrival rate be characterized by a Bellman-type equation without assuming boundedness, continuity or smoothness of the problem data and the solution?
\item As the Poisson arrival rate tends to infinity, can the limiting Poisson value be characterized on its own terms, again without assuming boundedness or continuity?
\item Does the high-intensity limit of the Poisson stopping value coincide with the value of the corresponding classical  (unrestricted) optimal stopping problem?
\end{enumerate}

We give a unified treatment of these questions. To our knowledge, these questions have not previously been addressed at this level of generality; our main results, all new, are the four theorems identified below.

\medskip

\textbf{Setup.} To explain further we need some notation, with  details given in Section~\ref{sec:setup}. We  assume a strong Markov process, indeed a Hunt process $X=\{X_t\}_{t\geq 0}$ on a state space $\calX$, problem data $f, g: \calX \to \RR$ called the {\em running} and {\em terminal} rewards, respectively, and also the discount rate $r \ge 0$. 
Conditional on the process starting at the state $X_0=x$, we seek a stopping time $\tau$ that maximizes the expected value 
\[
\EE^x\left[\ee^{-r\tau}g(X_\tau)1_{\{\tau<\infty\}}
+\int_0^\tau \ee^{-rt}f(X_t)\,\mathrm{d}t\right].
\]
This is the {\em classical} or {\em unrestricted} stopping problem, whose optimal value is denoted by $\sJ(x)$. Restricting the stopping times to the family of Poisson arrivals with rate $\lambda > 0$ gives the {\em Poisson (optimal) value}, denoted by $\sV_\lambda(x)$. Of course $ \sV_\lambda(x)\leq \sJ(x)$ and, unsurprisingly, $\sV_\lambda(x)$ is nondecreasing in $\lambda$. 
Hence there exists the {\em high-intensity limit}, $\sW(x) :=\lim_{\lambda \to \infty}\sV_\lambda(x)$, which may be $+\infty$.
Thus $\sV_\lambda\leq \sW\leq \sJ$, where the pointwise inequalities are extended to allow for infinite values.

\medskip

\textbf{For the first question}, in Section~\ref{sec:finite-poisson-intensity} we investigate $\sV_\lambda$ at fixed arrival rate $\lambda>0$. We show that $\sV_\lambda$ is the unique solution, in a natural function
class $\calH_r$ (Definition~\ref{def:hr-class}), of a resolvent version of the classical  Hamilton-Jacobi-Bellman (HJB) fixed-point equation (Theorem~\ref{thm:optimal-poisson-stopping}): 
\[
    V=R_{r+\lambda}\bigl(f+\lambda\max\{g,V\}\bigr),\qquad V\in \calH_r.
\]
Here, $R_{r+\lambda}$ is the resolvent of the state process at rate
$r+\lambda$. We call the map on the right-hand side the Poisson optional
stopping times (POST) operator (Definition~\ref{def:post}) and denote it by $P_\lambda(\cdot):=R_{r+\lambda}(f+\lambda\max\{g,\cdot\})$.  In other words, $\sV_\lambda$ is a \emph{POST fixed point}. 

In answering the first question, we follow \cite{lange2020real} in exploiting monotonicity.
We begin by observing that the resolvent is a positive
operator---it preserves nonnegativity---and hence the
POST operator is monotonic (order-preserving).
Thus simple fixed-point iteration generates a pointwise
nondecreasing (or nonincreasing) sequence if it is
initialized at a {\em subsolution} ({\em supersolution},
respectively), which is any function $h$ that is
pointwise bounded above (below, resp.) by $P_\lambda(h)$.
Under our standing assumptions, the pointwise limit
of such a sequence exists and, by Lebesgue dominated convergence, is a POST fixed point. 

Our only regularity assumption is integrability, over time $t$, of discounted expectations; namely if $f$ and $g$ lie in the domain of $R_r$, then sub- and supersolutions can immediately be constructed, giving existence of a fixed point between them.
Our other assumptions are also mild: $\{X_t\}$ need not be a diffusion, can be multidimensional, and we allow $r=0$. We show that the POST fixed point lies in the class $\calH_r$, the family of functions for which the expectation of their absolute value, discounted at the rate $r\geq 0$, remains bounded for all time $t\geq 0$ and vanishes as $t\to \infty$. 
Uniqueness of the fixed point
within $\calH_r$ rests on a {\em null property} (Lemma~\ref{lem:null-property}): $h=0$ is the only nonnegative function $h\in\calH_r$ for which
$h\le\lambda R_{r+\lambda}h$. Relative to the literature, monotonic convergence and the null property allow us to work in a natural and general setting, relying only on the condition of resolvent integrability. In particular, we can go beyond bounded data, for which contraction mapping arguments are attractive.\footnote{When $r>0$ and the data are bounded, the POST operator is a
contraction under the supremum norm, hence the Banach contraction-mapping theorem delivers the existence of a unique solution.
This approach goes back at least as far as Robin's 1978 PhD thesis, \cite[{p.}~9]{robin1978controle}. Our results require neither boundedness nor positive discounting, however.}

Answering the first question also yields an optimal policy among all history-dependent and randomized stopping rules: stop at the first Poisson arrival in a suitable stopping set.

\medskip

\textbf{For the second question}, in Section~\ref{sec:poisson-intensity-limit} we investigate the high-intensity limit $\sW$, which exists, possibly with infinite values, by monotonicity. We characterize $\sW$ on its own terms,
without assuming boundedness, continuity, or equality with
the classical  value $\sJ$. We first show that $\sW\ge g$
except possibly on \emph{resolvent-null} sets
(Proposition~\ref{prop:limiting-value-dominates-reward}),
that is, sets in which the process spends no time.
We refer to this as \emph{resolvent almost everywhere}
(resolvent-a.e.) majorization. Our main characterization
(Theorem~\ref{thm:poisson-dynkin-characterization}) shows
that $\sW$ is the least resolvent-a.e.\ majorant of $g$
whose difference from $R_rf$ is $r$-supermedian in the
extended sense, allowing infinite values.
Moreover, $\sW\in\calH_r$ if and only if such a majorant
exists in $\calH_r$
(Proposition~\ref{prop:limiting-value-boundedness}).

We later show that
$\sW-R_rf$ is, in fact, $r$-excessive in the extended sense. Since every excessive function is supermedian, the class of excessive majorants is contained in the supermedian class; nevertheless, it turns out that both have the same least member, $\sW$. Our characterization of $\sW$ thus mirrors Dynkin's
seminal least-excessive-majorant characterization
\cite{dynkin1963optimal}, with one essential difference: we require $\sW\geq g$ resolvent-a.e., not pointwise.

Mertens~\cite{mertens1973strongly} instead characterizes
the classical  stopping value $\sJ$ using strongly
supermedian pointwise majorants of the reward.
This differs from our characterization of $\sW$,
which requires only resolvent-a.e.\ majorization;
indeed, $\sW$ and $\sJ$ need not coincide.
To illustrate, let $X$ be standard Brownian motion
on $\RR$, with $f=0$, $r>0$, and $g=1_{\mathbb Q}$
the indicator function of the rational points.
At any independent Poisson arrival,
Brownian motion lies in $\mathbb Q$ with probability
zero, so $\sV_\lambda\equiv\sW\equiv0$.
In contrast, classical  stopping can hit rational points
arbitrarily soon, so $\sJ\equiv1$.
Hence, terminal rewards with upward spikes on
resolvent-null sets (like $\mathbb{Q}$, for this example) can create a wedge between
$\sW$ and $\sJ$.
In this case, both the classical  characterization of $\sJ$ and our characterization of $\sW$ hold, even though $\sW\neq \sJ$.
\medskip

\textbf{For the third question}, in
Section~\ref{sec:classical-relation} we demonstrate that
$\sW=\sJ$ if and only if $\sW$ dominates $g$ pointwise
(Theorem~\ref{thm:poisson-to-classical}); this does not
follow from the resolvent-a.e.\ majorization of $g$
established above.
We also introduce a new regularity notion, which we call
\emph{Poisson lower semicontinuity}
(Definition~\ref{def:poisson-lsc}): the value of a
function at a point does not exceed the limit superior,
as the intensity tends to infinity, of its expected
value at the first Poisson arrival.
In particular, it suffices for $\sW=\sJ$ that the
reduced reward $\widehat g:=(g-R_rf)^+$ be Poisson lower
semicontinuous (Theorem~\ref{thm:poisson-to-classical}).
This condition is implied by any of three conditions on
$g$ itself: (i) $g$ is Poisson lower semicontinuous, or
(ii) $g$ is lower semicontinuous (lsc), or
(iii) $g$ satisfies Shiryaev's~\cite{shiryaev1978optimal}
small-time condition
(Lemma~\ref{lem:poisson-lsc-original-reward}).
The latter two are classical conditions, but they are more restrictive than Poisson lower semicontinuity of
$\widehat g$.

When the classical value $\sJ$ is finite-valued,
any of these regularity conditions yields a Dynkin-type characterization allowing a nonzero running reward $f$
(Theorem~\ref{thm:dynkin-characterization}):
$\sJ$ is the least pointwise majorant $h$ of $g$
such that $h-R_rf$ is $r$-excessive. This yields a generalized Dynkin characterization
that holds under the mild assumption of Poisson lower semicontinuity
of the reduced reward $\widehat g$; this is a weaker condition than lower semicontinuity
of $g$ or Shiryaev's small-time condition
(Corollary~\ref{co:thm:poisson-to-classical}).
Thus the high-intensity analysis also provides
a new route to this classical characterization.

\medskip 

\textbf{Illustrations of the theory.}
Section~\ref{sec:examples} illustrates the theory. First, Section~\ref{subsec:examples-verification}
demonstrates how the resolvent fixed-point characterization
provides a verification principle without appealing to
smooth fit (Corollary~\ref{cor:post-verification}).
Next, Section~\ref{subsec:examples-robustness} shows that Poisson values are insensitive to
modifications of the terminal reward on resolvent-null
sets (Proposition~\ref{prop:reward-robustness}),
although classical stopping values need not be.
We also show that Poisson lower semicontinuity can hold even when
lower semicontinuity and Shiryaev's small-time condition
fail; moreover, this new regularity condition is sufficient but not necessary for the
equality $\sW=\sJ$.
Finally, Section~\ref{subsec:limit-outside-hr} illustrates
two boundary cases of the theory. In the first, letting the discount
rate tend to zero yields the least POST fixed point, even though at $r=0$ there is a continuum of fixed points. In the second, a bounded lsc reward at zero
discounting leads to a high-intensity limit
$\sW$ that lies outside $\calH_0$; nevertheless, the least-majorant characterization of $\sW$ in 
Theorem~\ref{thm:poisson-dynkin-characterization}
remains valid.

\medskip

\textbf{Related literature.} Poisson arrival times have been used to randomize
the maturity of American options
\cite{carr1998randomization}, as random intervention
or information times
\cite{dupuis2002optimal,lempa2012optimal},
and in work on real options
\cite{lange2020real,lange2024irreversible},
randomized stopping \cite{hobson2020randomised},
liquidity constraints \cite{hobson2022constrained},
the shape of value functions \cite{hobson2021shape},
Dynkin games \cite{liang2019dynkin},
linear diffusions via extremal processes
\cite{alvarez2024poissonian}, and related
Poisson stopping problems
\cite{saarinen2023poisson,lempa2026variable}.
Recently, Lempa, Saarinen and Taipale~\cite{lempa2026erlangization}
have extended the problem to Erlang-distributed stopping opportunities.
Dekker et al.~\cite{dekker2026randomly} study policy improvement and replace Poisson arrivals with more general arrival processes.

Three papers are particularly closely related to our work. Menaldi and
Robin~\cite{menaldi2016optimal} study constrained optimal stopping
for Markov--Feller processes on compact state spaces with general
renewal signals. Jasso-Fuentes and
V{\'a}squez-Rojas~\cite{jassof2025constrained} extend this to strong
Markov processes on Polish spaces, obtaining a contraction
under Feller continuity, bounded continuous nonnegative costs,
and positive discounting. Liang, Wei, Wu and
Xu~\cite{liangwei2025recursive} consider a finite-horizon
jump-diffusion model with a recursive objective, characterized
through a penalized stochastic differential equation.
While these authors allow more general arrival processes and
objectives, we deviate in allowing unbounded and discontinuous rewards under
resolvent integrability and possibly zero discounting.
Unlike earlier analyses in specific settings
(e.g.,~\cite{dupuis2002optimal,liang2019dynkin,saarinen2023poisson}),
we characterize the Poisson limit as an intrinsic object, without reference to
the classical stopping value, and identify precisely when the two values coincide.

\medskip

\textbf{Outline.} Section~\ref{sec:setup} introduces the notation, stopping problems and main function classes. Section~\ref{sec:finite-poisson-intensity} solves the finite-rate
Poisson problem. Section~\ref{sec:poisson-intensity-limit} characterizes the
high-intensity limit. Section~\ref{sec:classical-relation} relates this to
classical stopping and proves our Dynkin-type characterization.
Section~\ref{sec:examples} illustrates the theory by examples. Proofs not given in the main text are collected in Appendices A--E.

\section{Setup and preliminaries}
\label{sec:setup}

\subsection{Stochastic process, state space, and measurability}

Throughout,
\[
X=(\Omega,\calF,\{\calF_t\}_{t\ge0},\{X_t\}_{t\ge0},\{\mathbb P^x\}_{x\in\calX})
\]
is a Hunt process with infinite lifetime, in the standard Markov-family formulation;
\(\{\calF_t\}\) denotes the usual right-continuous augmentation. In particular,
\(X\) is strong Markov, has c\`adl\`ag paths, and is quasi-left-continuous.
Throughout, $t\downarrow0$ means $t>0$ with $t\to0$.

The state space \(\calX\) is a locally compact Hausdorff space with a countable base. 
We use the standard Borel Hunt-process convention (see, e.g., \cite[Ch.~I]{blumenthal2007markov}): for every Borel set \(A\subseteq\calX\), the map
$(t,x)\longmapsto \mathbb P^x(X_t\in A)$ is Borel measurable. 
We work with Hunt processes as a convenient standard framework; in particular, we do not seek minimal assumptions on the stochastic process. The individual results below often require only a subset of the standard Hunt assumptions.

Unless stated otherwise, functions on \(\calX\) are real-valued and
Borel measurable. For such functions $h_1$ and $h_2$, equality $h_1=h_2$ and inequalities like $h_1 \le h_2$ are pointwise (everywhere) unless otherwise stated.
Whenever the associated integrals are defined, the resolvents below preserve Borel measurability, as the map \((t,x)\mapsto\mathbb E^x h(X_t)\) is Borel for every nonnegative Borel \(h\). 
For $t\ge0$, write $Q_t h(x):=\EE^x h(X_t)$ for the transition
semigroup,  where $\EE^x$
denotes expectation under $\PP^x$, whenever the expectation is defined. 

\subsection{Problem formulation}
The decision maker receives a running reward $f:\calX\to\RR$ while continuing and a terminal reward $g:\calX\to\RR$ when stopping, with discount rate $r\ge0$. Let $\calT$ denote the stopping times for the filtration of $\{X_t\}$. The classical stopping problem has the optimal stopping value
\begin{equation}
\label{eq:classical-stopping-value}
\sJ(x):=
\sup_{\tau\in\calT}
\EE^x\left[
    \ee^{-r\tau}g(X_\tau)1_{\{\tau<\infty\}}
    +\int_0^\tau \ee^{-rt}f(X_t)\,\dd t
\right],\qquad x\in\calX.
\end{equation}
Here $\EE^x$ denotes expectation under $\PP^x$. The decision maker may never stop, setting $\tau=\infty$. In this case, the indicator removes the terminal payoff $g$. The supremum is taken over stopping times whose expected payoff is well defined in the extended sense, allowing infinite values.

We consider stopping restricted to Poisson arrival times, following
\cite{dupuis2002optimal,lempa2012optimal,lange2020real,hobson2020randomised,hobson2021shape,hobson2022constrained,saarinen2023poisson}. Let $N$ be a rate-one Poisson process, independent of $\{X_t\}$, with arrival times $S_i$, $i\in\NN$. For $\lambda>0$, set $T_{i,\lambda}:=S_i/\lambda$ and let $N^\lambda$ denote the corresponding rate-$\lambda$ Poisson process. For the Poisson problem, we enlarge the filtration of $X$ by the natural filtration of $N^\lambda$ and by auxiliary randomization independent of the pair $(X,N^\lambda)$. For simplicity, we continue to denote the enlarged filtration by $\{\calF_t\}$. Here, the enlarged filtration does not reveal future values of the stochastic process or Poisson arrivals; hence, $X$ remains strong Markov and $N^\lambda$ remains a rate-$\lambda$ Poisson process with respect to the enlarged filtration. The class $\calT$ defined above continues to refer to stopping times for the original filtration of $X$. 

For the Poisson stopping problem, let $\calT_\lambda$ be the stopping times in this enlarged filtration taking values in $\{T_{i,\lambda}\}_{i\in\NN}\cup\{\infty\}$. Thus Poisson stopping rules may be history-dependent and randomized. The Poisson stopping problem has the optimal stopping value
\begin{equation}
\label{eq:poisson-stopping-value}
\sV_\lambda(x):=
\sup_{\tau\in\calT_\lambda}
\EE^x\left[
    \ee^{-r\tau}g(X_\tau)1_{\{\tau<\infty\}}
    +\int_0^\tau \ee^{-rt}f(X_t)\,\dd t
\right],\qquad x\in\calX.
\end{equation}
Throughout the Poisson problem we keep both the running reward $f$ and the terminal reward $g$. In Section~\ref{sec:classical-relation}, when comparing the Poisson value with the classical value, we consider the standard reduction where $f$ is absorbed in a transformed terminal reward. 

Anticipating the monotonicity of $\sV_\lambda$ in $\lambda>0$, proved later, we define the pointwise limit
\begin{equation}
\label{eq:limiting-poisson-value}
\sW(x):=\lim_{\lambda\uparrow\infty}\sV_\lambda(x),\qquad x\in\calX.
\end{equation}
Restricting exercise opportunities to Poisson arrivals and then taking the limit $\lambda\to \infty$ cannot yield a higher value than the classical stopping value, since, conditional on the independent Poisson process and auxiliary randomization, each admissible Poisson rule is a classical stopping time for $X$. Averaging over this randomness gives
$\sV_\lambda(x)\le\sJ(x)$ for every $\lambda>0$. Since
$\sV_\lambda\uparrow\sW$, it follows that
\begin{equation}
\label{eq:poisson-below-classical}
\sW(x)\le\sJ(x),\qquad x\in\calX.
\end{equation}
We characterize $\sW$ even when this inequality is strict and later give
conditions for equality; in particular, we will show $\sW=\sJ$ if and only if $\sW\geq g$.

\subsection{Resolvents, function classes, and the null property}

Following~\cite{lempa2012optimal}, for $\mu\in\RR$, let $\calL_\mu^1$ be the class of (Borel-measurable) functions $h$ such that
\[
\int_0^\infty \ee^{-\mu t}\EE^x |h(X_t)| \,\dd t<\infty
\]
for each $x\in \calX$. If \(\mu\le \rho\), then \(\calL^1_\mu\subseteq \calL^1_\rho\).
Thus a larger discount rate imposes a weaker integrability condition. Throughout, we assume $f,g\in \calL_r^1$, with $r \geq 0$ the discount rate.

For $h\in \calL_\mu^1$, define the resolvent operator as
\[
R_{\mu}h(x):=\int_0^\infty \ee^{-\mu t}\EE^x h(X_t)\,\dd t.
\]
The resolvent is \emph{positive}: $h\ge0$ implies $R_\mu h\ge0$ pointwise.

\begin{lemma}[Resolvent equation]\label{lem:resolvent}
Fix $r\ge 0$ and $\lambda,\mu\ge 0$ with $\lambda\ne\mu$. If $h\in \calL_{r+\min\{\lambda,\mu\}}^1$, then
\begin{equation}
\label{eq:resolvent-equation}
R_{r+\lambda}h-R_{r+\mu}h=(\mu-\lambda)R_{r+\lambda}R_{r+\mu}h.
\end{equation}
In particular, for $\lambda>0$,
\begin{equation}
\label{eq:resolvent-equation-special}
\lambda R_{r+\lambda}R_r h=R_r h-R_{r+\lambda}h.
\end{equation}
\end{lemma}

\begin{proof}[Proof sketch; details in Appendix~\ref{app:proof:lem:resolvent}]
Use Fubini's theorem, justified by the assumed resolvent integrability, and the Markov property to rewrite the iterated resolvent as a double integral. A change of variables then gives the resolvent equation.
\end{proof}

While our requirement $f,g\in \calL_r^1$ implies integrability of their discounted expectations, we neither use nor need a classical condition involving a pathwise supremum bound. 

\begin{remark}[Relation to classical growth conditions]
A common classical assumption is
$\EE^x[\sup_{t\ge0}\ee^{-rt}|g(X_t)|]<\infty$; see, e.g.,
\cite{shiryaev1978optimal,peskir2006optimal}. It is not directly comparable
with our assumption $g\in\calL_r^1$ at the exact rate $r$, as it implies
$g\in\calL_{r'}^1$ for every $r'>r$, but not necessarily for $r'=r$. The more important difference is that our assumption $g\in\calL_r^1$ involves no supremum over paths. \end{remark}

The finite-rate optimal Poisson values $\sV_\lambda$ will turn out to be included in the function class $\calH_r$, defined next.

\begin{definition}[Function class $\calH_r$] \label{def:hr-class}
For $r\ge 0$, the class $\calH_r$ comprises Borel functions $h:\calX\to \RR$ such that, for each $x$, 
\begin{equation}
\label{eq:H_r}
    \sup_{t\ge0} \ee^{-rt}\,\EE^x \,|h(X_t)|<\infty
    \qquad\text{and}\qquad
    \ee^{-rt}\,\EE^x  \,|h(X_t)|\to0 \quad \text{ as }\quad t\to \infty.
\end{equation}
\end{definition}

\begin{lemma}[Closure of $\calH_r$ under $R_{r+\mu}$]\label{lem:hr-embedding-resolvent}
Let $r\ge0$ and $\mu>0$. Then $\calH_r\subseteq\calL^1_{r+\mu}$, so that
$R_{r+\mu}$ is well defined on $\calH_r$. Moreover, $R_{r+\mu}$ maps $\calH_r$ into itself.
\end{lemma}

\begin{proof}[Proof sketch; details in Appendix~\ref{app:proof:lem:hr-embedding-resolvent}]
The Markov property and Tonelli's theorem express
$\ee^{-rt}\EE^x[R_{r+\mu}|h|(X_t)]$ as an exponentially weighted average of
$\ee^{-r(t+s)}\EE^x|h(X_{t+s})|$. The defining bounds for $\calH_r$ and
dominated convergence then give both claims.
\end{proof}

The next lemma records the mapping property $R_r:\calL_r^1\to\calH_r$.

\begin{lemma}[$R_r$ maps $\calL_r^1$ into $\calH_r$]\label{lem:resolvent-maps-lr-to-hr}
If $r\ge0$ and $h\in\calL_r^1$,  then $R_r h\in\calH_r$.
\end{lemma}

\begin{proof}[Proof sketch; details in Appendix~\ref{app:proof:lem:resolvent-maps-lr-to-hr}]
Use the Markov property and Tonelli's theorem to express the required term $\ee^{-rt}\EE^x|R_rh(X_t)|$ as a tail integral of an $\calL^1_r$ function. The tail is bounded and vanishes, giving the defining condition of $\calH_r$.
\end{proof}

The next ``null property'' for functions in $\calH_r$ is our main tool for showing uniqueness.

\begin{lemma}[Null property] \label{lem:null-property}
Fix $r\ge 0$, $\lambda>0$, and $h\in \calH_r$. Then
\begin{enumerate}
\item $\lim_{n\uparrow \infty}(\lambda R_{r+\lambda})^n h = 0$ pointwise;
\item the zero function is the only member of $\calH_r$ for which $|h| \le  \lambda R_{r+\lambda} |h|$ pointwise.
\end{enumerate}
\end{lemma}

\begin{proof}[Proof sketch; details in Appendix~\ref{app:proof:lem:null-property}]
Represent $(\lambda R_{r+\lambda})^n h$ through the Erlang law of the $n$th Poisson arrival time and use the tail bound from Definition~\ref{def:hr-class}. Since the Erlang time tends to infinity in probability, the iterates vanish; the uniqueness/null-property part follows by iteration.
\end{proof}

For bounded $h$ and $r>0$, both conclusions of the lemma follow immediately from the sup-norm contraction
$\|\lambda R_{r+\lambda}h\|_\infty\le
\lambda(r+\lambda)^{-1}\|h\|_\infty$: the iterates vanish geometrically, and
$|h|\le\lambda R_{r+\lambda}|h|$ forces $\|h\|_\infty=0$.
The point of the lemma is that both conclusions remain valid for possibly unbounded $h\in\calH_r$, and for $r=0$.

The Erlang representation, described below, is used in the proof of the null property and will also be used to bound Poisson
stopping values (Lemma~\ref{lem:poisson-value-boundedness})
and truncate general Poisson stopping policies
(Proposition~\ref{prop:post-fixed-point-upper-bound}).

\begin{remark}[Erlang representation of resolvent iterates]
\label{rem:erlang}
The $n$th arrival time $T_{n,\lambda}$ of the rate-$\lambda$ Poisson
process is independent of $X$ and has the Erlang density
$\lambda^n t^{n-1}\ee^{-\lambda t}/(n-1)!$ on $(0,\infty)$. Let $h$ be Borel
and either nonnegative or a member of $\calH_r\cup\calL_r^1$. The Markov
property and Tonelli's theorem for nonnegative $h$, or Fubini's theorem
for $h\in\calH_r\cup\calL_r^1$, give
\begin{equation}
\label{eq:erlang-representation}
(\lambda R_{r+\lambda})^n h(x)
=\int_0^\infty \frac{\lambda^n t^{n-1}}{(n-1)!}\,\ee^{-\lambda t}\,
  \ee^{-rt}\,\EE^x h(X_t)\,\dd t
=\EE^x\!\left[\ee^{-rT_{n,\lambda}}h(X_{T_{n,\lambda}})\right].
\end{equation}
For $h\in\calH_r$,
$|(\lambda R_{r+\lambda})^n h(x)|\le\sup_{t\ge0}\ee^{-rt}\EE^x|h(X_t)|<\infty$
for every $n\in\NN$; the fact that these iterates vanish is part~1 of
Lemma~\ref{lem:null-property}. The Erlang densities sum to $\lambda$ over
$n\in\NN$, so for $h\in\calL_r^1$, summing
\eqref{eq:erlang-representation} gives the Campbell formula
$\EE^x\bigl[\sum_{n\ge1}\ee^{-rT_{n,\lambda}}h(X_{T_{n,\lambda}})\bigr]
=\lambda R_rh(x)$ used in
Lemma~\ref{lem:poisson-value-boundedness}.
\end{remark}

\section{Poisson optimal stopping with finite Poisson intensity}
\label{sec:finite-poisson-intensity}

In this section, we characterize the finite-intensity value $\sV_\lambda$ under the standing assumption $f,g\in\calL_r^1$. First, we introduce stopping values, policies, and the POST operator (Section~\ref{sec:poisson-values-post}). Second, we relate Poisson hitting values to fixed points (Section~\ref{sec:poisson-hitting-values-fixed-points}). Third---the objective of this section---, Theorem~\ref{thm:optimal-poisson-stopping} proves optimality of a Poisson hitting rule among all history-dependent and randomized policies (Section~\ref{sec:optimal-poisson-stopping}).

\subsection{Stopping values, stopping policies, and POST operator}
\label{sec:poisson-values-post}

For any Poisson stopping time $\tau\in\calT_\lambda$, not necessarily optimal, define the associated value by
\begin{equation} \label{eq:poisson-stopping-value-associated}
V(x) \ := \ \EE^x \left[\ee^{-r \tau} g(X_\tau)\,1_{\{\tau<\infty\}} + \int_0^{\tau} \ee^{-r t} f(X_t) \,\dd t \right], \qquad \forall x\in \calX.
\end{equation}
We call such $V$ a \emph{Poisson stopping value}. When it is useful to display dependence on the rule explicitly, we write this value as $V_\tau$. For $\lambda>0$, set
\[
U:=R_r(\lambda |g|+|f|),
\]
which will upper-bound all such values. The factor $\lambda$ reflects the expected discounted occupation of Poisson arrival times.

\begin{lemma}[Pointwise boundedness of Poisson stopping values]
\label{lem:poisson-value-boundedness} Fix $\lambda>0$ and suppose $f,g\in\calL_r^1$.
Then $U$ lies in $\calH_r$ and, for any $\tau \in \calT_\lambda$, the associated Poisson stopping value $V$ in equation~\eqref{eq:poisson-stopping-value-associated} satisfies $|V|\le U$ pointwise. If $V$ is Borel measurable, then $V\in\calH_r$.
\end{lemma}

\begin{proof}[Proof sketch; details in Appendix~\ref{app:proof:lem:poisson-value-boundedness}]
Bound the terminal payoff by summing over Poisson arrival times and applying the Campbell formula for the independent Poisson arrival process. Bound the running payoff by the full discounted resolvent, and then use Lemma~\ref{lem:resolvent-maps-lr-to-hr} to conclude $U\in\calH_r$.
\end{proof}

We distinguish three policy classes.
\begin{enumerate}
\item \emph{General Poisson stopping policies.}
A policy in $\calT_\lambda$ may depend on history, the arrival count, and auxiliary randomization. It need only stop at a Poisson arrival time, or never.

\item \emph{Markov Poisson policies.}
A Poisson policy is Markovian if its stop/continue decision at $T_{i,\lambda}$ depends only on $X_{T_{i,\lambda}}$. It may be deterministic or randomized; in the latter case the state determines a stopping probability, implemented using fresh independent randomization at each arrival.

\item \emph{Poisson hitting policies.}
A Poisson hitting policy or rule is a special case of a deterministic Markov Poisson policy. It prescribes stopping at the earliest Poisson arrival time at which the process is in a pre-specified measurable stopping set $\calS\subseteq\calX$, with complementary continuation set $\calC:=\calX\setminus\calS$; i.e., the Poisson stopping time is
\begin{equation}
\label{eq:poisson-hitting-time}
\tau_\lambda(\calS)
:=
\ {\min}\{{T_{i,\lambda}} :i\in \NN,X_{{T_{i,\lambda}}}\in \calS\},
\end{equation}
with the convention that the minimum of an empty set is $\infty$.
\end{enumerate}
Thus Poisson hitting rules are a subclass of Markov policies, which are themselves a subclass of $\calT_\lambda$.

\begin{definition}[POST operator; cf.~\cite{lange2020real}]
\label{def:post}
Fix $\lambda>0$. The Poisson optional stopping times (POST) operator is
\begin{equation}
\label{eq:post-operator}
P_\lambda(h):=R_{r+\lambda}\bigl(f+\lambda\max\{g,h\}\bigr),
\end{equation}
which is well defined on $\calH_r$ under the standing assumption
$f,g\in\calL_r^1$.
A function $h$ for which $P_\lambda(h)$ is well defined
(possibly in the extended sense) is called a POST
\emph{subsolution} if $h\le P_\lambda(h)$, a POST
\emph{supersolution} if $P_\lambda(h)\le h$, and a POST
\emph{fixed point} if $h=P_\lambda(h)$.
\end{definition}

We first characterize Poisson hitting values and use them as lower bounds for the POST fixed point.

\subsection{Poisson hitting values and fixed points}
\label{sec:poisson-hitting-values-fixed-points}

Poisson hitting policies lead to Poisson hitting values, which are Borel measurable, because the payoff is a jointly measurable functional of $X$ and the independent Poisson process and the transition function is Borel. Hence Poisson hitting values lie in $\calH_r$ by
Lemma~\ref{lem:poisson-value-boundedness}.

For a stopping set $\calS$ and continuation set $\calC=\calX\setminus\calS$ as above, a first-arrival decomposition suggests
that the Poisson hitting value $V$ solves
\begin{equation}
\label{eq:poisson-hitting-value-equation}
V
=
\lambda R_{r+\lambda}
\bigl({1}_{\calS}g+{1}_{\calC}V\bigr)
+R_{r+\lambda}f,
\qquad V\in\calH_r.
\end{equation}
We call equation~\eqref{eq:poisson-hitting-value-equation} the
\emph{value equation}.

\begin{lemma}[Characterization of Poisson hitting values]
\label{lem:poisson-hitting-value-characterization} Fix $\lambda>0$ and suppose $f,g\in\calL_r^1$.
Then for any measurable $\calS\subseteq \calX$, the Poisson hitting value associated with the Poisson hitting policy $\tau_\lambda(\calS)$ is the unique solution, in $\calH_r$, of equation~\eqref{eq:poisson-hitting-value-equation}.
\end{lemma}

\begin{proof}[Proof sketch; details in Appendix~\ref{app:proof:lem:poisson-hitting-value-characterization}]
Use the first-arrival decomposition underlying the value equation~\eqref{eq:poisson-hitting-value-equation} for the prescribed stopping set to verify that the hitting value solves the displayed equation. For uniqueness, subtract two solutions and apply the null property in Lemma~\ref{lem:null-property} on the continuation set.
\end{proof}

The value equation decomposes the total value into its parts before and after the first
Poisson arrival time. Since $1_{\calS}g+1_{\calC}V\le\max\{g,V\}$ and the resolvent is positive, every Poisson hitting value~\eqref{eq:poisson-hitting-value-equation} is a POST subsolution, as
\[
V\le\lambda R_{r+\lambda}\max\{g,V\}+R_{r+\lambda}f=P_\lambda(V).
\]
This motivates the study of POST fixed points
$V^{\mathrm{P}}=P_\lambda(V^{\mathrm{P}})$ in $\calH_r$. The next result shows that a unique fixed point exists between any subsolution and any supersolution in $\calH_r$.

\begin{proposition}[Sufficient conditions for existence and uniqueness of a POST fixed point]
\label{prop:post-sandwich-fixed-point}
Fix $\lambda>0$ and suppose $f,g\in\calL_r^1$.
If $h_{\textnormal{L}}\in \calH_r$ is a POST subsolution and $h_{\textnormal{U}} \in \calH_r$ is a POST supersolution, i.e., $h_{\textnormal{L}} \le P_\lambda(h_{\textnormal{L}})$ and $P_\lambda(h_{\textnormal{U}}) \le h_{\textnormal{U}}$, then there exists a unique POST fixed point $V^{\mathrm{P}} \in \calH_r$ that lies between them; i.e., $h_{\textnormal{L}} \le V^{\mathrm{P}} \le h_{\textnormal{U}}$.
\end{proposition}

\begin{proof}[Proof sketch; details in Appendix~\ref{app:proof:prop:post-sandwich-fixed-point}]
First compare the sub- and supersolution; the null property in
Lemma~\ref{lem:null-property} forces $h_{\textnormal L}\le h_{\textnormal U}$.
Monotonicity of $P_\lambda$ means that $\{(P_\lambda)^{n}(h_{\textnormal{L}})\}_{n\geq 1}$ is increasing in $n$ and bounded above by $h_{\textnormal U}$. Dominated
convergence gives a fixed point, and the same null-property comparison gives
uniqueness.
\end{proof}

Since every Poisson hitting value is a POST subsolution, Proposition~\ref{prop:post-sandwich-fixed-point} can be applied with a hitting value $V$ as the subsolution and with the bound $U$ of Lemma~\ref{lem:poisson-value-boundedness} as the supersolution.

\begin{proposition}[Existence and uniqueness of a POST fixed point]
\label{prop:post-fixed-point-existence}
Fix $\lambda>0$ and suppose $f,g\in\calL_r^1$. Then:
\begin{enumerate}
\item There exists a unique POST fixed point $V^{\mathrm{P}}\in\calH_r$.
\item Moreover $V\le V^{\mathrm{P}}\le U$ for any Poisson hitting value $V$ as in~\eqref{eq:poisson-hitting-value-equation}.
\end{enumerate}
\end{proposition}

\begin{proof}[Proof sketch; details in Appendix~\ref{app:proof:prop:post-fixed-point-existence}]
Let $V$ be a Poisson hitting value. The value equation~\eqref{eq:poisson-hitting-value-equation} gives
$V\le P_\lambda(V)$. For the supersolution $U$, write
$\max\{g,U\}=U+(g-U)^+$ and use the resolvent equation together with
$(g-U)^+\le|g|$ to obtain $P_\lambda(U)\le U$. Proposition~\ref{prop:post-sandwich-fixed-point}
then applies.
\end{proof}

The next result is the main comparison step at finite Poisson intensity. The unique POST fixed point provides an upper bound for every admissible Poisson stopping rule, including history-dependent and randomized rules.

\begin{proposition}[POST fixed point dominates Poisson stopping values]
\label{prop:post-fixed-point-upper-bound}
Fix $\lambda>0$ and suppose $f,g\in\calL_r^1$. Let $V^{\mathrm{P}}\in\calH_r$ satisfy $V^{\mathrm{P}}=P_\lambda(V^{\mathrm{P}})$. Then every Poisson stopping value $V$ associated with an arbitrary policy $\tau\in\calT_\lambda$ satisfies
\[
V\le V^{\mathrm{P}}
\]
pointwise. Equivalently, $\sV_\lambda\le V^{\mathrm{P}}$.
\end{proposition}

\begin{proof}[Proof sketch; details in Appendix~\ref{app:proof:prop:post-fixed-point-upper-bound}]
For an arbitrary Poisson stopping policy, truncate the value after the first
$n$ arrivals and replace any remaining continuation payoff by $V^{\mathrm{P}}$.
As $n\to \infty$, the truncated values decrease to the value of the original policy. At any Poisson  arrival, the truncated rule uses either $g$ or $V^{\mathrm{P}}$, while the fixed point uses $\max\{g,V^{\mathrm{P}}\}$. It follows that the truncated value is bounded above by $V^{\mathrm{P}}$. Letting $n\to \infty$ gives the result.
\end{proof}

The sandwich construction of Proposition~\ref{prop:post-sandwich-fixed-point} also provides a simple iterative procedure for
computing the POST fixed point.

\begin{remark}[POST algorithm]\label{rem:post-algorithm}
Given a POST subsolution $h_{\textnormal L}\in\calH_r$ and a POST supersolution
$h_{\textnormal U}\in\calH_r$, define the POST sequence $\{h_n\}_n$ by
\[
h_{n+1}=P_\lambda(h_n),\qquad n\ge0.
\]
Starting from $h_0=h_{\textnormal L}$ gives an increasing sequence, while
starting from $h_0=h_{\textnormal U}$ gives a decreasing sequence
by the same argument. Both converge pointwise to
the unique POST fixed point $V^{\mathrm{P}}$. The initialization
$h_{\textnormal L}=R_{r+\lambda}(\lambda g+f)$ used in~\cite{lange2020real}
corresponds to the stopping set $\calS=\calX$. One may also take
$h_{\textnormal L}=R_r f$, corresponding to the value associated with
$\calS=\emptyset$. More generally, any initial value $h_0$ satisfying
$h_{\textnormal L}\leq h_0\leq h_{\textnormal U}$ is allowed: the resulting
iterates are sandwiched between the lower and upper POST iterations. Monotonicity of $P_\lambda(\cdot)$ gives
the following sandwich, and hence pointwise convergence to $V^{\mathrm{P}}$ for \emph{any} initial iterate $h_0$ lying between $h_{\textnormal L}$ and $h_{\textnormal U}$:
\[
h_{\textnormal L}\leq (P_\lambda)^n(h_{\textnormal L})
\leq (P_\lambda)^n(h_0)
\leq (P_\lambda)^n(h_{\textnormal U})
\leq h_{\textnormal U},
\quad n\in\NN,\quad\text{whenever } h_{\textnormal L}\le h_0\le h_{\textnormal U}.
\]
\end{remark}

\subsection{Characterization of the Poisson optimal stopping value}
\label{sec:optimal-poisson-stopping}

Proposition~\ref{prop:post-fixed-point-upper-bound} shows that the POST fixed point is an upper bound for any Poisson stopping value. It remains to be shown that this bound can be achieved, which would imply optimality. The policy-improvement result below shows that any POST subsolution $h\in \calH_r$ is itself dominated by the value $V$ of a Poisson hitting rule with the derived stopping set $\{h\leq g\}$. Applied to the fixed point, which is itself a subsolution, this yields optimality.

\begin{proposition}[POST policy improvement]
\label{prop:post-policy-improvement} Fix $\lambda>0$, suppose $f,g\in\calL_r^1$, and let $h\in \calH_r$.
If $h \leq P_\lambda\big(h\big)$
and $V$ is the Poisson hitting value for $\calS=\{x:g(x)\ge h(x)\}$, then $h \le V$.
\end{proposition}

\begin{proof}[Proof sketch; details in Appendix~\ref{app:proof:prop:post-policy-improvement}]
Define the stopping set by the region where $g$ dominates the current function $h$. The value equation for the corresponding Poisson hitting value, together with $h\le P_\lambda(h)$, gives an inequality for $h-V$; the null property in Lemma~\ref{lem:null-property} then forces the positive part to vanish, so that $V\geq h$.
\end{proof}

Our main result in this section, Theorem~\ref{thm:optimal-poisson-stopping} below, is new to our knowledge in its generality and specificity: it establishes existence and uniqueness of the POST fixed point, identifies it with the optimal value, and proves optimality of the stated hitting rule among all possibly history-dependent and/or randomized policies. The proof combines pointwise monotonic iteration with the resolvent null property, without relying on
contraction arguments.

\begin{theorem}[Characterization of the optimal Poisson stopping value]
\label{thm:optimal-poisson-stopping} Fix $\lambda>0$ and suppose $f,g\in\calL_r^1$. Let $V^{\mathrm{P}}$ denote the unique POST fixed point in $\calH_r$, and define
\[
\calS^{\mathrm{P}}:=\{x\in\calX: V^{\mathrm{P}}(x)\le g(x)\}.
\]
Then:
\begin{enumerate}
\item $\sV_\lambda$ equals the Poisson hitting value for the stopping set $\calS^{\mathrm{P}}$. That is, the Poisson stopping problem is solved by the Poisson hitting time $\tau_\lambda(\calS^{\mathrm{P}})$ given by \eqref{eq:poisson-hitting-time} with $\calS= \calS^{\mathrm{P}}$.
\item $\sV_\lambda$ equals $V^{\mathrm{P}}$, the unique POST fixed point in $\calH_r$; hence, $\sV_\lambda=P_\lambda(\sV_\lambda)$. Consequently, $\calS^{\mathrm{P}}=\{x\in\calX:\sV_\lambda(x)\le g(x)\}$.
\item If $V$ is the value associated with any $\tau\in\calT_\lambda$, then
\[
V(x)\le V^{\mathrm{P}}(x)=\sV_\lambda(x),
\qquad x\in\calX.
\]
\end{enumerate}
\end{theorem}

\begin{proof}[Proof sketch; details in Appendix~\ref{app:proof:thm:optimal-poisson-stopping}]
Let $V'$ be the hitting value associated with
$\calS^{\mathrm{P}}=\{V^{\mathrm{P}}\le g\}$. Policy improvement gives
$V^{\mathrm{P}}\le V'$, while Proposition~\ref{prop:post-fixed-point-upper-bound}
gives $V'\le V^{\mathrm{P}}$ and also bounds every admissible Poisson stopping
value by $V^{\mathrm{P}}$. Hence $V'=V^{\mathrm{P}}=\sV_\lambda$, which proves all
three statements.
\end{proof}

Theorem~\ref{thm:optimal-poisson-stopping} identifies $\sV_\lambda$ with the POST fixed point. Since the fixed point is itself both a subsolution and a supersolution, Proposition~\ref{prop:post-sandwich-fixed-point} shows that it dominates every subsolution in $\calH_r$ and is dominated by every supersolution in $\calH_r$. Thus $\sV_\lambda$ is simultaneously the greatest subsolution and the least supersolution in $\calH_r$.

\begin{remark}[$\calH_r$ is what makes the fixed point unique]
\label{rem:two-classes}
For $f=g=0$ and $r>0$, the POST operator is $P_\lambda (V) = \lambda R_{r+ \lambda}\max\{0,V\}$ and $V=0$ is its unique fixed point in $\calH_r$.  However, uniqueness of the fixed point need not hold in the larger class $\calH_{r+\mu}$ with $\mu>0$. For example, for a Brownian motion the ($r$-harmonic) function $h(x)=\cosh(\sqrt{2r}\,x)$  is nonnegative and satisfies $\EE^x h(X_t)=\ee^{rt}h(x)$. 
It follows that $\lambda R_{r+\lambda}h=h$, so $h$ is a POST
fixed point. Moreover, $h=|h|$ is nonzero and satisfies
$|h|\le\lambda R_{r+\lambda}|h|$, so
$h\notin\calH_r$ by part~2 of Lemma~\ref{lem:null-property}. In sum, $\calH_r$ is both small enough to guarantee uniqueness of the POST fixed point and large enough to contain any (Borel-measurable) Poisson stopping value $V$ and the optimal value $\sV_\lambda$.
\end{remark}

\section{Poisson optimal stopping in the high-intensity limit}
\label{sec:poisson-intensity-limit}

In this section, we characterize the pointwise high-intensity limit $\sW$ from~\eqref{eq:limiting-poisson-value}, still under the standing assumption $f,g\in\calL_r^1$. First, we introduce Poisson regularity and supermediancy (Section~\ref{subsec:poisson-regularity-supermediancy}). Second, we show that $\sW$ dominates $g$, except possibly on resolvent-null sets (Section~\ref{subsec:dominance-resolvent-null}). Third---our main result here, Theorem~\ref{thm:poisson-dynkin-characterization}---we give a new least-supermedian characterization of $\sW$ (Section~\ref{subsec:least-supermedian-characterization}).

\subsection{Poisson regularity and supermediancy}
\label{subsec:poisson-regularity-supermediancy}

Two resolvent notions are useful for describing the limit. The first is a
lower-semicontinuity condition tailored to Poisson arrival times; the second is the standard potential-theoretic notion of
$r$-supermediancy; see, e.g., \cite[Ch.~II]{blumenthal2007markov}.

\begin{definition}[Poisson lower semicontinuity] \label{def:poisson-lsc}
We say a function $h$ is Poisson lower semicontinuous, or Poisson lsc, if it lies in $\calL_{\mu}^1$ for some $\mu>0$ and
\[
h\leq \limsup_{\mu \uparrow \infty}\mu R_\mu h\qquad \text{pointwise.}
\]
\end{definition}

Our terminology reflects the Poisson interpretation of the resolvent.
For any fixed $r\ge0$, the defining condition is unchanged if $\mu R_\mu h$ is replaced by $\mu R_{r+\mu}h$; the latter equals
\(
\EE^x[\ee^{-rT_{1,\mu}}h(X_{T_{1,\mu}})]
\), the expected discounted reward at the first Poisson arrival.

For functions that are bounded below, two classical regularity notions imply (hence are stronger than) Poisson lower semicontinuity. The first is lower semicontinuity,
$h(x)\le\liminf_{y\to x}h(y)$ for every $x\in\calX$, the usual hypothesis in
classical optimal stopping \cite{dynkin1963optimal,peskir2006optimal}. The
second is the \emph{small-time condition}
\begin{equation}
\label{eq:small-time}
h(x)\le\liminf_{t\downarrow0}h(X_t)
\qquad \PP^x\text{-a.s., for every }x\in\calX,
\end{equation}
which is the $\mathcal C_0$-lower semicontinuity condition used by
Shiryaev~\cite[Ch.~3, Thm.~1]{shiryaev1978optimal} to establish his
least-excessive-majorant characterization. Under the usual conventions of potential
theory, condition~\eqref{eq:small-time} is also known as \emph{fine lower semicontinuity}
\cite[Ch.~II]{blumenthal2007markov}. Lower
semicontinuity implies \eqref{eq:small-time} by right-continuity of the
paths. If $h$ is bounded below, then~\eqref{eq:small-time} implies Poisson lower semicontinuity, as we record next.

\begin{lemma}[A sufficient condition for Poisson lower semicontinuity]
\label{lem:lsc-poisson-lsc}
Let $h$ be bounded below and belong to $\calL_{\mu}^1$ for some $\mu>0$.
If $h$ is lower semicontinuous or satisfies the small-time condition~\eqref{eq:small-time}, then it is Poisson lsc.
\end{lemma}

\begin{proof}[Proof sketch; details in Appendix~\ref{app:proof:lem:lsc-poisson-lsc}]
After shifting by a constant, the small-time condition~\eqref{eq:small-time} and Fatou's lemma give the required resolvent inequality. Lower semicontinuity implies the small-time condition by right-continuity of $X$.
\end{proof}

\begin{definition}[$r$-supermedian functions] \label{def:r-supermedian}
For $r\geq 0$, a function $h:\calX\to \RR$ is called
$r$-supermedian if it is nonnegative and, for all $\mu>0$,
\begin{enumerate}
\item $h \in \calL_{r+\mu}^1$;
\item $h\geq \mu R_{r+\mu} h$.
\end{enumerate}
\end{definition}
We say that a Borel function $h:\calX\to[0,\infty]$ satisfies the $r$-supermedian inequality in the \emph{extended sense} if $h\ge\mu R_{r+\mu}h$ for every $\mu>0$, with both sides interpreted in $[0,\infty]$. 

Lemma~\ref{lem:poisson-value-monotonicity} below proves the monotonicity anticipated in Section~\ref{sec:setup} and therefore justifies the pointwise limit $\sW$ defined in~\eqref{eq:limiting-poisson-value}, possibly with infinite values.

\begin{lemma}[Monotonicity of POST fixed points in $\lambda$]
\label{lem:poisson-value-monotonicity} Suppose $f,g\in\calL_r^1$.
Then $\sV_\lambda$ is pointwise nondecreasing in the Poisson intensity $\lambda>0$; i.e., $\sV_\lambda \le \sV_\mu$ if $0 < \lambda \le \mu$.
\end{lemma}

\begin{proof}[Proof sketch; details in Appendix~\ref{app:proof:lem:poisson-value-monotonicity}]
Let $0<\lambda\le\mu$. The resolvent equation shows that the rate-$\lambda$ fixed point is dominated by the rate-$\mu$ POST operator applied to it. Proposition~\ref{prop:post-policy-improvement} and the fixed-point characterization then imply monotonicity.
\end{proof}

The finite-rate values $\sV_\lambda$ have a supermedian property that persists in the limit $\lambda\to \infty$.

\begin{proposition}[Potential representation and supermediancy of the Poisson values]\label{prop:r-supermediancy}
Suppose $f,g\in\calL_r^1$.
Then
\begin{enumerate}
\item for all $\lambda>0$, $\sV_\lambda\in\calH_r$ is such that $\sV_\lambda-R_rf$ is
$r$-supermedian. Moreover, the potential representation
$\sV_\lambda-R_rf= R_r\bigl(\lambda(g-\sV_\lambda)^+\bigr)$ holds; in particular,
$\lambda(g-\sV_\lambda)^+\in\calL_r^1$;
\item $\sW-R_r f$ is nonnegative and satisfies the $r$-supermedian inequality in the extended sense.
\end{enumerate}
\end{proposition}

\begin{proof}[Proof sketch; details in Appendix~\ref{app:proof:prop:r-supermediancy}]
For an arbitrary $\mu>0$, rewrite the fixed-point equation using the
resolvent equation to obtain $r$-supermediancy of $\sV_\lambda-R_r f$. The limit $\mu\downarrow0$ then gives the potential representation.
The limiting supermedian inequality follows by monotone convergence as
$\lambda\uparrow\infty$.
\end{proof}

\subsection{Dominance and resolvent-null sets}
\label{subsec:dominance-resolvent-null}

\begin{definition}[Resolvent-null sets and \Rae inequalities]
\label{def:resolvent-null}
A Borel set $A\subseteq\calX$ is \emph{resolvent-null} if
\[
R_01_A(x)=\int_0^\infty\PP^x(X_t\in A)\,\dd t=0\qquad\text{for every }x\in\calX,
\]
where the integral is taken in $[0,\infty]$. A relation between Borel
functions, such as $h_1\le h_2$, holds \emph{resolvent almost everywhere}
(\Rae) if the set on which it fails is resolvent-null.
\end{definition}

Resolvent-null sets are also known as sets of potential zero in Markov-process potential theory \cite[Ch.\ II, Def.\ 3.1]{blumenthal2007markov}. 
Here, $R_01_A(x)$ is the expected time that $X$ spends in $A$ when started at
$x$. Thus a set $A$ is resolvent-null exactly if, from every starting point, the process almost surely spends zero time in $A$. 
For a Brownian motion on the real line, \Rae means Lebesgue-a.e. 

\begin{lemma}[Resolvent-null sets]
\label{lem:resolvent-null}
Let $h\ge0$ be Borel. If $R_\mu h =0$ for some $\mu\ge0$,
then $R_\mu h =0$ for every $\mu\ge0$, and this holds if and only if
$R_01_{\{h>0\}}=0$. In particular, $h=0$ \Rae if and only if $R_\mu h=0$
for some, equivalently every, $\mu\ge0$.
\end{lemma}

\begin{proof}
For each $x \in \calX$ and $t \ge 0$,  $\ee^{-\mu t}\EE^x h(X_t)$ and $\PP^x(h(X_t)>0)$ vanish
together, and an integral of a nonnegative function vanishes exactly when the
integrand vanishes for a.e.\ $t$.
\end{proof}

The high-intensity limit $\sW$ dominates the terminal reward $g$ \Rae
Under Poisson lower semicontinuity of $g$, moreover, this dominance is pointwise, everywhere.

\begin{proposition}[$\sW\ge g$ \Rae]
\label{prop:limiting-value-dominates-reward}
Suppose $f,g\in\calL_r^1$. Then $\sW\ge g$ \Rae, allowing for infinite values; equivalently,
$R_r(g-\sW)^+=0$.
\end{proposition}

\begin{proof}[Proof sketch; details in Appendix~\ref{app:proof:prop:limiting-value-dominates-reward}]
By Proposition~\ref{prop:r-supermediancy},
$R_r(g-\sV_\lambda)^+=(\sV_\lambda-R_rf)/\lambda$, which bounds
$R_r(g-\sW)^+$ at every starting point. Lemma~\ref{lem:poisson-value-boundedness} can be used to show that $\sV_\lambda$ grows
sublinearly in $\lambda$; hence, the bound $(\sV_\lambda-R_rf)/\lambda$ vanishes as $\lambda\uparrow\infty$.
\end{proof}

\begin{proposition}[$\sW\geq g$ pointwise if $g$ is Poisson lsc]
\label{prop:limiting-value-pointwise-dominates-reward}
Suppose $f,g\in\calL_r^1$. If $g$ is Poisson lower semicontinuous, then
$\sW\ge g$ pointwise, even allowing for infinite values.
\end{proposition}

\begin{proof}[Proof sketch; details in Appendix~\ref{app:proof:prop:limiting-value-pointwise-dominates-reward}]
Stopping at the first Poisson arrival is feasible, so its value is bounded
above by $\sV_\lambda$. The resulting lower bound for $\sV_\lambda$ gives an
upper bound on $(g-\sV_\lambda)^+$. As $\lambda\uparrow\infty$, Poisson lower
semicontinuity of $g$ forces $(g-\sW)^+=0$.
\end{proof}

\subsection{Least-supermedian characterization}
\label{subsec:least-supermedian-characterization}

We introduce a \emph{majorant} class $\MP(f,g)$ for the
Poisson stopping problem (hence the superscript P), explicitly indicating the dependence on the discount
rate $r\geq0$ and the problem data $f$ and $g$. 
It consists of all (Borel) functions, which may take infinite values, as follows:
\begin{equation}\label{eq:poisson-majorant-class}
\MP(f,g):=
\left\{h:\calX\to\RR\cup\{+\infty\}:
\; \begin{array}{l}
h\ge g\ \text{\Rae},\\
h-R_rf\ge0,\\
h-R_rf\ge\mu R_{r+\mu}(h-R_rf), \forall\mu>0
\end{array}
\right\}.
\end{equation}
The first requirement says that $h$ majorizes $g$ in the \Rae sense. The second says that $h-R_rf$ is nonnegative, while the third requires this quantity to satisfy the $r$-supermedian inequality, possibly in the extended sense. 

Although $\MP(f,g)$ may contain functions outside $\calH_r$, its intersection with $\calH_r$ has a useful characterization: $\MP(f,g)\cap \calH_r$ consists precisely of the functions in $\calH_r$ that are POST supersolutions for every Poisson arrival rate.

\begin{lemma}[Supermedian majorants are POST supersolutions for all Poisson rates]
\label{lem:common-supersolutions}
Suppose $f,g\in\calL_r^1$ and $h\in\calH_r$. Then $h\in\MP(f,g)$ if and only
if $P_\mu(h)\le h$ for every $\mu>0$.
\end{lemma}

\begin{proof}[Proof sketch; details in Appendix~\ref{app:proof:lem:common-supersolutions}]
The resolvent equation gives
$$ h-P_\mu(h) \ =\ \bigl(\,\widehat h-\mu R_{r+\mu}\widehat h\,\bigr)-\mu R_{r+\mu}(g-h)^+
,$$
where $\widehat h:=h-R_rf$. If $h\in\MP(f,g)$, the first term is nonnegative by
supermediancy and the second vanishes by Lemma~\ref{lem:resolvent-null}, so
$P_\mu(h)\le h$. On the other hand, if the left-hand side is nonnegative for every $\mu$, then the first term on the right must also be nonnegative. Together with the null property, this makes $\widehat h$ supermedian. Finally, $h\ge\sV_\mu$ for every $\mu$, because $\sV_\mu$ is the
smallest supersolution, which by Proposition~\ref{prop:limiting-value-dominates-reward} implies $h\ge\sW\ge g$ in the \Rae sense. 
\end{proof}

The main result of this section, Theorem~\ref{thm:poisson-dynkin-characterization} below, gives a novel least-majorant characterization of $\sW$ that is independent of the classical value $\sJ$. It allows infinite values
and requires only resolvent-a.e.\ majorization
of the reward. 
This result complements the classical characterizations of Dynkin and Mertens of $\sJ$; Section~\ref{sec:classical-relation} explores the relationship between $\sW$ and $\sJ$.

\begin{theorem}[Least-supermedian characterization of $\sW$]\label{thm:poisson-dynkin-characterization}
Suppose $f,g\in\calL_r^1$. Then $\sW$ is the pointwise least member of $\MP(f,g)$.
\end{theorem}

\begin{proof}[Proof sketch; details in Appendix~\ref{app:proof:thm:poisson-dynkin-characterization}]
Propositions~\ref{prop:r-supermediancy} and
\ref{prop:limiting-value-dominates-reward} show that $\sW\in\MP(f,g)$.
For any $h\in\MP(f,g)$, we have
$0\le(\sV_\lambda-h)^+\le\sV_\lambda-R_rf$.
Thus $(\sV_\lambda-h)^+\in\calH_r$, even if $h$ does not
belong to $\calH_r$.
The fixed-point equation and the supermedian inequality give
$(\sV_\lambda-h)^+\le\lambda R_{r+\lambda}(\sV_\lambda-h)^+$,
so the null property implies $\sV_\lambda\le h$. Taking the limit gives
$\sW\le h$.
\end{proof}

The majorization $\sW\ge g$ always holds in the \Rae sense (Proposition~\ref{prop:limiting-value-dominates-reward}). Theorem~\ref{thm:poisson-dynkin-characterization} does not rely on $\sW$ dominating $g$ in the pointwise sense; for an illustration of the difference between pointwise and resolvent-a.e.\ majorization, see Example~\ref{ex:rational-dust}. 

The next result is an immediate consequence of the characterization above.

\begin{proposition}[$\calH_r$-membership of the limiting value $\sW$]
\label{prop:limiting-value-boundedness}
Suppose $f,g\in\calL_r^1$. Then
\[
\sW\in\calH_r
\quad\Longleftrightarrow\quad
\MP(f,g)\cap\calH_r\ne\emptyset.
\]
If these conditions hold, then $\sW$ is the pointwise least member of
$\MP(f,g)\cap\calH_r$ and also the least function in $\calH_r$ that is a POST supersolution at every rate.
\end{proposition}

\begin{proof}
If $\sW\in\calH_r$, then $\sW\in\MP(f,g)\cap\calH_r$
by Theorem~\ref{thm:poisson-dynkin-characterization}.
Conversely, if $h\in\MP(f,g)\cap\calH_r$, then by the same theorem $0\le\sW-R_rf\le h-R_rf$.
Thus $\sW-R_rf\in\calH_r$ and hence $\sW\in\calH_r$.
The final assertion follows from
Theorem~\ref{thm:poisson-dynkin-characterization} and
Lemma~\ref{lem:common-supersolutions}.
\end{proof}

Membership of the limiting value in $\calH_r$ reduces to the
construction of one admissible \Rae majorant in $\calH_r$. In general, such a majorant need not exist in $\calH_r$, as illustrated in Example~\ref{ex:limit-outside-hr}.
The next corollary gives a convenient pointwise sufficient condition.

\begin{corollary}[Sufficient majorant condition]\label{cor:sufficient-majorant-condition}
Suppose $f,g\in\calL_r^1$. If $g$ is Poisson lsc
and there exists a function $\phi \in \calL_r^1$ such that $g \le R_r \phi$ pointwise, then
$\MP(f,g)\cap\calH_r$ is nonempty, $\sW\in\calH_r$, and $\sW\ge g$
pointwise.
\end{corollary}

\begin{proof}[Proof sketch; details in Appendix~\ref{app:proof:cor:sufficient-majorant-condition}]
Take $h=R_r\max\{\phi,f\}$. Lemma~\ref{lem:resolvent-maps-lr-to-hr} gives $h\in\calH_r$, and the assumption $g\le R_r\phi$ gives $h\ge g$. Moreover,
\(
h-R_rf=R_r\big(\max\{\phi,f\}-f\big)=R_r(\phi-f)^+,
\)
which is $r$-supermedian by the resolvent equation, positivity of $(\phi-f)^+$, and Lemma~\ref{lem:hr-embedding-resolvent}. Hence $\MP(f,g)\cap\calH_r$ is nonempty. Proposition~\ref{prop:limiting-value-pointwise-dominates-reward} gives $\sW\ge g$, and Proposition~\ref{prop:limiting-value-boundedness} yields $\sW\in\calH_r$.
\end{proof}

The following remark gives a useful way to verify the sufficient condition $g\le R_r\phi$.

\begin{remark}[Construction of the majorant]\label{rem:resolvent-upper-solution}
Let $L$ denote the generator of $X$. If $g$ is in the domain of $L$, $(r-L)g\in\calL_r^1$, and $g=R_r(r-L)g$, then the sufficient condition $g\le R_r\phi$ holds with equality by taking $\phi=(r-L)g$. More generally, if $\widetilde g$ dominates $g$, lies in the domain of $L$, and satisfies $(r-L)\widetilde g\in\calL_r^1$ and $R_r(r-L)\widetilde g=\widetilde g$, then we can take $\phi=(r-L)\widetilde g$.
\end{remark}

Theorem~\ref{thm:poisson-dynkin-characterization} describes the high-intensity limit before any comparison with classical stopping. Theorem~\ref{thm:poisson-to-classical}, in the next section, will show that $\sW$ coincides with the unrestricted value exactly when the resolvent-a.e.\ majorization upgrades to pointwise majorization.

\section{Relation with classical optimal stopping}
\label{sec:classical-relation}

In this section, we compare the high-intensity limit $\sW$ with the classical stopping value $\sJ$. First, we reduce the stopping problem to a terminal-reward problem (Section~\ref{sec:classical-reduction}). Second, Theorem~\ref{thm:poisson-to-classical} characterizes precisely when $\sW=\sJ$ (Section~\ref{sec:poisson-to-classical}). Third, in Theorem~\ref{thm:dynkin-characterization} we establish a generalized Dynkin characterization of $\sJ$ (Section~\ref{sec:dynkin-comparison}).

\subsection{Reduction to a terminal-reward problem}
\label{sec:classical-reduction}

We introduce the \emph{reduced} stopping problem, which has zero running
reward and the \emph{reduced terminal reward}
\[
    \widehat g:=(g-R_rf)^+.
\]
Its classical value, finite-rate Poisson values and high-intensity limit are
\begin{equation}\label{eq:reduced-values}
\begin{aligned}
\widehat{\sJ}(x)&:=\sup_{\tau\in\calT}
  \EE^x\bigl[\ee^{-r\tau}\widehat g(X_\tau)1_{\{\tau<\infty\}}\bigr],\\
\widehat{\sV}_\lambda(x)&:=\sup_{\tau\in\calT_\lambda}
  \EE^x\bigl[\ee^{-r\tau}\widehat g(X_\tau)1_{\{\tau<\infty\}}\bigr],
  \qquad\lambda>0,\\
\widehat{\sW}(x)&:=\lim_{\lambda\uparrow\infty}\widehat{\sV}_\lambda(x),
\end{aligned}
\end{equation}
which are nonnegative because $\widehat g\ge0$, so every reduced stopping payoff is nonnegative, while the limit exists by
the next proposition.  Although $\widehat g\in\calL^1_{r+\mu}$ for every
$\mu>0$, it need not belong to $\calL_r^1$, so
Theorem~\ref{thm:optimal-poisson-stopping}
does not apply directly to the reduced problem with $f=0$ and $g=\widehat{g}$.
Nevertheless, the next proposition identifies the hatted values with the unhatted values minus $R_rf$.

\begin{proposition}[Reduction to nonnegative terminal reward]
\label{prop:classical-reduction}
Suppose $f,g\in\calL_r^1$ and $\lambda>0$. Then
\begin{equation}\label{eq:reduced-shift}
    \widehat{\sV}_\lambda=\sV_\lambda-R_rf\geq0 ,
    \qquad
    \widehat{\sW}=\sW-R_rf \geq 0,
    \qquad
    \widehat{\sJ}=\sJ-R_rf \geq 0.
\end{equation}
Moreover, $\widehat g\in\calL_{r+\mu}^1$ for every $\mu>0$.
\end{proposition}

\begin{proof}[Proof sketch; details in
Appendix~\ref{app:proof:prop:classical-reduction}]
The identities follow from the standard resolvent
decomposition, using the strong Markov property,
and the observation that, since never stopping is
admissible, replacing the transformed terminal
reward $g-R_rf$ by its positive part does not
change the stopping value. The integrability
claims are verified in the appendix.
\end{proof}

We next show that the reduced value satisfies a POST fixed-point equation with $f=0$ and $g=\widehat g$. 

\begin{lemma}[Reduced POST fixed point]
\label{lem:reduced-post-fixed-point}
Suppose $f,g\in\calL_r^1$ and $\lambda>0$. The reduced value $\widehat{\sV}_\lambda$ is the unique fixed point in $\calH_r$ of the POST operator with 
$f$ replaced by 0 and $g$ by $\widehat{g}$:
\[
\widehat{\sV}_\lambda = \lambda R_{r+\lambda}\max\{\widehat{g},\widehat{\sV}_\lambda\}.
\]
\end{lemma}

\begin{proof}[Proof sketch; details in
Appendix~\ref{app:proof:lem:reduced-post-fixed-point}]
Proposition~\ref{prop:classical-reduction} and the
resolvent identity yield a fixed point in $\calH_r$. 
The null property yields uniqueness, which needs only $\widehat{\sV}_\lambda\in \calH_r$ and $\widehat{g}\in \calL_{r+\lambda}^1$ to make sure the POST operator is well-defined; the hypothesis $\widehat{g}\in \calL_r^1$ is not needed.
\end{proof}

\subsection{A concise characterization of when $\sW=\sJ$} 
\label{sec:poisson-to-classical}

To understand when $\sW=\sJ$, we connect the resolvent notions from
Section~\ref{sec:poisson-intensity-limit} with unrestricted stopping. The
link is provided by $r$-excessive functions (Definition~\ref{def:r-excessive}) and their stopping-time domination property (Lemma~\ref{lem:excessive-stopping-domination}).

\begin{definition}[$r$-excessive functions]
\label{def:r-excessive}
For $r\geq 0$, a (Borel) function $h:\calX\to \RR$ is called
$r$-excessive if it is nonnegative and, for all $x\in \calX$,
\begin{enumerate}
\item  $ h(x)\ge \ee^{-rt}\EE^x h(X_t)$ for all $t>0$;
\item $\ee^{-rt}\EE^x h(X_t)
    \longrightarrow h(x)$ as
$t\downarrow 0$.
\end{enumerate}
\end{definition}

We say that a Borel function $h:\calX\to[0,\infty]$ is $r$-excessive in the
\emph{extended sense} if it satisfies the same two conditions, but with inequalities and limits interpreted in $[0,\infty]$.

Classical potential theory allows the slightly larger class of nearly Borel functions (see \cite[Def.~I(10.21)]{blumenthal2007markov}); however, as we only work with Borel-measurable functions, the distinction is not relevant for us. The next result is a standard consequence of optional sampling; see, e.g.,
\cite[Ch.~II]{blumenthal2007markov}.

\begin{lemma}[Stopping-time domination by excessive functions]
\label{lem:excessive-stopping-domination}
If $h$ is $r$-excessive, then, for every stopping time $\tau\in\calT$,
\[
    \EE^x\left[
        \ee^{-r\tau}h(X_\tau)1_{\{\tau<\infty\}}
    \right]
    \le h(x).
\]
\end{lemma}

\begin{proof}[Proof sketch; details in Appendix~\ref{app:proof:lem:excessive-stopping-domination}]
The Markov property and the inequality of excessive functions imply that 
$\{\ee^{-rt}h(X_t)\}_{t\ge0}$ is a nonnegative supermartingale. Optional
sampling gives the result for bounded stopping times and
Fatou's lemma can be used to extend this to the general case.
\end{proof}

\begin{proposition}[Excessiveness of $\widehat{\sV}_\lambda$]
\label{prop:poisson-potential-excessiveness}
Suppose $f,g\in\calL_r^1$ and $\lambda>0$. Then
the reduced value $\widehat{\sV}_\lambda$ is $r$-excessive.
\end{proposition}

\begin{proof}[Proof sketch; details in Appendix~\ref{app:proof:prop:poisson-potential-excessiveness}]
The finite-rate fixed-point equation $\sV_\lambda=P_\lambda(\sV_\lambda)$ yields a nonnegative resolvent representation for $\widehat{\sV}_\lambda$; the Markov property then gives $r$-excessiveness.
\end{proof}

\begin{lemma}[Stopping-time domination for the limiting Poisson value]
\label{lem:limiting-value-stopping-domination}
Suppose $f,g\in\calL_r^1$. Then, for every $x\in\calX$ and every
$\tau\in\calT$,
\[
    \EE^x\left[
        \ee^{-r\tau}\widehat{\sW}(X_\tau)1_{\{\tau<\infty\}}
    \right]
    \le\widehat{\sW}(x),
\]
with both sides interpreted in $[0,\infty]$. Moreover, $\widehat{\sW}$ is Borel measurable and $r$-excessive in the extended sense.
\end{lemma}

\begin{proof}[Proof sketch; details in Appendix~\ref{app:proof:lem:limiting-value-stopping-domination}]
The shifted values $\widehat{\sV}_\lambda$ are $r$-excessive
by Proposition~\ref{prop:poisson-potential-excessiveness}
and increase to $\widehat{\sW}$.
Monotone convergence gives
the inequality; $r$-excessiveness in the
extended sense follows from the same monotone limit.
\end{proof}

The next theorem gives a new necessary and sufficient condition for the equality $\sW=\sJ$: namely, $\sW$ must majorize $g$ pointwise, rather
than merely resolvent-a.e.
We also introduce Poisson lower semicontinuity
of the reduced reward $\widehat{g}$ as a new sufficient condition for $\sW\geq g$.

\begin{theorem}[Convergence to the classical value]
\label{thm:poisson-to-classical}
Suppose $f,g\in\calL_r^1$. Then, with equality understood in
$\RR\cup\{+\infty\}$,
\[
    \sW=\sJ \quad\Longleftrightarrow\quad \sW\ge g
    \qquad\text{pointwise}.
\]
In particular, if $\widehat g:=(g-R_rf)^+$ is Poisson lower
semicontinuous, then $\sW\ge g$, and hence
$ \sV_\lambda(x)\uparrow\sJ(x)$ for every $x\in\calX $ as $\lambda\uparrow\infty$.
\end{theorem}

\begin{proof}[Proof sketch; details in Appendix~\ref{app:proof:thm:poisson-to-classical}]
If $\sW=\sJ$, then $\sW\ge g$ because immediate stopping is admissible.
Conversely, suppose $\sW\ge g$. Then $\sW-R_r f\ge g-R_r f$, hence $(\sW-R_r f)^+\ge (g-R_r f)^+$. Next Proposition~\ref{prop:classical-reduction} says that $\sW-R_r f = \widehat{\sW} \ge 0$, yielding $\widehat{\sW}\geq (g-R_r f)^+=\widehat{g}$. Lemma~\ref{lem:limiting-value-stopping-domination} then gives $\widehat{\sJ}\le\widehat{\sW}$, while
\eqref{eq:poisson-below-classical} gives the reverse inequality. 
Hence $\sJ = \sW$ from Proposition~\ref{prop:classical-reduction}.
\end{proof}

\begin{lemma}[Sufficient conditions for Poisson lower semicontinuity of $\widehat g$]
\label{lem:poisson-lsc-original-reward}
Suppose $f,g\in\calL_r^1$. If (i) $g$ is Poisson lsc, or if (ii) $g$ is lsc, or if (iii) $g$
satisfies the small-time condition~\eqref{eq:small-time}, then the reduced reward $\widehat g:=(g-R_rf)^+$ is Poisson lsc.
\end{lemma}

\begin{proof}[Proof sketch; details in Appendix~\ref{app:proof:lem:poisson-lsc-original-reward}]
In case (i), apply Jensen's inequality for the
positive part to the probability kernel $\nu R_\nu$
and use $\nu R_\nu R_rf\to R_rf$. In cases (ii) and (iii), $R_rf$ is a difference
of finite $r$-excessive functions and hence
right-continuous along paths. Thus $\widehat g$
inherits the small-time condition, and
Lemma~\ref{lem:lsc-poisson-lsc} applies.
\end{proof}

Thus each of the three conditions of Lemma~\ref{lem:poisson-lsc-original-reward} is sufficient for the convergence in Theorem~\ref{thm:poisson-to-classical}; no lower bound on $g$ is needed. Poisson lower semicontinuity of $\widehat g$ is sufficient but not necessary for $\sW\ge g$; see Example~\ref{ex:harmless-upward-spike}. By Lemma~\ref{lem:lsc-poisson-lsc} it holds, in particular, whenever $\widehat g$ itself is lower semicontinuous, because $\widehat g\ge0$ and $\widehat g\in\calL_{r+1}^1$ by Proposition~\ref{prop:classical-reduction}. None of these conclusions requires Feller regularity.

\subsection{Dynkin-type characterization of $\sJ$}
\label{sec:dynkin-comparison}

Finally, we compare our least-supermedian
characterization of $\sW$ in
Theorem~\ref{thm:poisson-dynkin-characterization}
with Dynkin's least-excessive characterization of $\sJ$. By analogy with the Poisson majorant class $\MP(f,g)$, defined in~\eqref{eq:poisson-majorant-class}, here we introduce the Dynkin majorant class $\MD(f,g)$ for classical stopping problems with discount rate $r$ and problem data $f,g$.
It consists of all (Borel) functions $h$
satisfying two further requirements:
\begin{equation}
\label{eq:dynkin-class}
\MD(f,g):=
\left\{h:\calX\to\RR:
\; \begin{array}{l}
h\ge g,\\
h-R_rf\text{ is }r\text{-excessive}
\end{array} 
\right\}.
\end{equation}
Three differences with the class $\MP(f,g)$ are apparent.
First, the functions in $\MD(f,g)$ are finite valued. Second, the majorization of $g$ is required pointwise rather than in a \Rae sense.
Third, the shifted function $h-R_rf$ is required to be
$r$-excessive rather than merely $r$-supermedian.
Lemma~\ref{lem:excessive-implies-supermedian} below shows
that every $r$-excessive function is $r$-supermedian.
Consequently, the Dynkin majorant class is contained
in the Poisson majorant class:
\[
\MD(f,g)\subseteq\MP(f,g).
\]
The inclusion can be strict even among finite-valued functions,
as illustrated by Example~\ref{ex:rational-dust}.

\begin{lemma}[Excessive functions are supermedian]
\label{lem:excessive-implies-supermedian}
Every $r$-excessive function, allowing for infinite values, is $r$-supermedian in the extended sense.
\end{lemma}

\begin{proof}[Proof sketch; details in Appendix~\ref{app:proof:lem:excessive-implies-supermedian}]
Integrating the excessive inequality against the exponential
density with parameter $\mu$ gives the $r$-supermedian inequality
in the extended sense. When $h$ is also finite-valued, we obtain the required membership in $\calL_{r+\mu}^1$.
\end{proof}

By Lemma~\ref{lem:limiting-value-stopping-domination},
$\sW-R_rf$ is $r$-excessive in the extended sense.
Since every extended $r$-excessive function is also
extended $r$-supermedian
(Lemma~\ref{lem:excessive-implies-supermedian}),
Theorem~\ref{thm:poisson-dynkin-characterization}
shows that $\sW$ is also the least function $h$
satisfying $h\ge g$ \Rae, while $h-R_rf$ is $r$-excessive in the extended sense.
Thus the supermedian and excessive versions of the Poisson majorant class have the same least member, $\sW$, although the classes themselves can differ. 
In both characterizations, majorization holds in the 
resolvent-a.e.\ sense, rather than pointwise.

Our last theorem, below, is  new to our knowledge. It establishes a Dynkin-type least-majorant characterization of the finite classical stopping value with a running reward,
under merely Poisson lower semicontinuity of the reduced reward $\widehat{g}$. The proof uses the high-intensity Poisson limit, providing a new route to this
classical characterization.

\begin{theorem}[Generalized Dynkin characterization of $\sJ$]
\label{thm:dynkin-characterization}
Suppose $f,g\in\calL_r^1$. Every
$h\in\MD(f,g)$ dominates $\sJ$. In particular,
$\sJ$ is finite-valued whenever $\MD(f,g)$ is
nonempty. If, in addition, $\widehat g:=(g-R_rf)^+$ is Poisson lower
semicontinuous and $\sJ$ is finite-valued, then
$\sJ\in\MD(f,g)$ and hence $\sJ$ is its pointwise
least member.
\end{theorem}

\begin{proof}[Proof sketch; details in Appendix~\ref{app:proof:thm:dynkin-characterization}]
For the domination assertion, combine
Lemma~\ref{lem:excessive-stopping-domination} with
Proposition~\ref{prop:classical-reduction}. Under the additional hypotheses,
Theorem~\ref{thm:poisson-to-classical} gives $\sW=\sJ$, so
$\widehat{\sJ}=\widehat{\sW}$ is finite-valued and therefore $r$-excessive by
Lemma~\ref{lem:limiting-value-stopping-domination}. Since immediate stopping
gives $\sJ\ge g$, it follows that $\sJ$ belongs to the Dynkin class.
Combining this with the domination assertion gives minimality.
\end{proof}

Theorem~\ref{thm:poisson-to-classical} shows that
$\sW=\sJ$ if and only if $\sW\ge g$ pointwise.
Suppose $\sW$ is finite-valued. Then $\sW-R_rf$ is $r$-excessive (Lemma~\ref{lem:limiting-value-stopping-domination}). This gives
\[
\sW=\sJ
\quad\Longleftrightarrow\quad
\sW\ge g\ \text{pointwise}
\quad\Longleftrightarrow\quad
\sW\in\MD(f,g).
\]
Under these equivalent conditions,
Theorem~\ref{thm:poisson-dynkin-characterization}
identifies $\sW$ as the least member of $\MP(f,g)$,
while the Dynkin comparison in
Theorem~\ref{thm:dynkin-characterization}
identifies $\sJ$ as the least member of $\MD(f,g)$.
Consequently,
\[
\sW=\sJ=\min\MP(f,g)=\min\MD(f,g),
\]
where the minima are understood pointwise.
In particular, under $\sW\ge g$ (as guaranteed by
Poisson lower semicontinuity of $\widehat g$),
the Dynkin class is nonempty if and only if
$\sJ$ is finite-valued.

Theorem~\ref{thm:dynkin-characterization}
thus gives a running-reward version of Dynkin's
characterization through the classical resolvent
reduction, using Poisson lower semicontinuity
of $\widehat g=(g-R_rf)^+$ as a sufficient condition.
The familiar formulations under lower semicontinuity
or the small-time condition follow as special cases.

\begin{corollary}[Dynkin's characterization with running reward]
\label{co:thm:poisson-to-classical}
Suppose $f,g\in\calL_r^1$ and $\sJ$ is finite-valued. If (i) $g$ is Poisson lsc, or if (ii) $g$ is lsc, or if (iii) $g$ satisfies the small-time condition~\eqref{eq:small-time}, then $\sJ$ is the pointwise least majorant $h$ of $g$ such that $h-R_rf$ is $r$-excessive.
\end{corollary}

\begin{proof}
Under any of the three stated conditions, Lemma~\ref{lem:poisson-lsc-original-reward} shows that
$\widehat g=(g-R_rf)^+$ is Poisson lower semicontinuous, so
Theorem~\ref{thm:dynkin-characterization} applies.
\end{proof}

When $f=0$, the shift $R_rf$ vanishes, and the corollary reduces to Dynkin's classical characterization of $\sJ$ as the least $r$-excessive majorant of $g$ \cite{dynkin1963optimal}. Related least-majorant characterizations under nonlinear expectations are developed by Kosmala and Moriarty~\cite{kosmala2025nonlinear}. The examples in Section~\ref{subsec:examples-robustness} show that the hypothesis of Theorem~\ref{thm:dynkin-characterization} can hold when lower semicontinuity of $g$ fails.

\section{Illustrations of the theory}
\label{sec:examples}

We illustrate the theory in three parts. First, finite-intensity fixed points can be used for verification without smooth fit (Section~\ref{subsec:examples-verification}). Second, Poisson lower semicontinuity is shown to be a weaker sufficient condition for $\sW=\sJ$ than classical regularity conditions (Section~\ref{subsec:examples-robustness}). Third, examples at zero discounting illustrate nonuniqueness of POST fixed points outside $\calH_0$ and show that $\sW$ may lie outside $\calH_0$ (Section~\ref{subsec:limit-outside-hr}).

\subsection{Verification without smooth fit}
\label{subsec:examples-verification}

We first record a direct consequence of
Theorem~\ref{thm:optimal-poisson-stopping}, showing that it can be used as a verification tool.

\begin{corollary}[POST verification]
\label{cor:post-verification}
Fix $\lambda>0$ and suppose $f,g\in\calL_r^1$. Let
$\calS\subseteq\calX$ be measurable, with $\calC:=\calX\setminus\calS$, and let $V\in\calH_r$ satisfy the value equation:
\begin{equation}
\label{eq:post-verification-value}
V=\lambda R_{r+\lambda}
\bigl(1_{\calS}g+1_{\calC}V\bigr)+R_{r+\lambda}f.
\end{equation}
If
\begin{equation}
\label{eq:post-verification-sign}
g\ge V\ \text{on }\calS,
\qquad
g\le V\ \text{on }\calC,
\end{equation}
then $V=\sV_\lambda$, and $\tau_\lambda(\calS)$ is optimal.
\end{corollary}

\begin{proof}
By Lemma~\ref{lem:poisson-hitting-value-characterization}, $V$ is the value
of $\tau_\lambda(\calS)$. The sign conditions~\eqref{eq:post-verification-sign}
give $1_{\calS}g+1_{\calC}V=\max\{g,V\}$, so the value
equation~\eqref{eq:post-verification-value} becomes $V=P_\lambda(V)$.
Uniqueness in Theorem~\ref{thm:optimal-poisson-stopping} gives
$V=\sV_\lambda$, and hence $\tau_\lambda(\calS)$ is optimal.
\end{proof}

Verification requires only a resolvent value equation and two inequalities; hence, it can be used in cases where other methods (such as smooth fit) are unavailable.

\begin{example}[Two-sided jump stopping]
\label{ex:double-exponential-verification}
Let
\[
X_t=x+\sum_{i=1}^{J_t^+}Y_i^+-\sum_{i=1}^{J_t^-}Y_i^-,
\]
where $J^+$ and $J^-$ are independent Poisson processes of rate $\kappa/2$ and the jump sizes $Y_i^\pm\sim\operatorname{Exp}(\alpha)$ are i.i.d. and independent of $J^\pm$.
Take $f=0$, $r>0$, and $g(x)=|x|$, and put
\[
\beta=\alpha\sqrt{\frac r{r+\kappa}},
\qquad
\gamma_\lambda=\alpha\sqrt{\frac{r+\lambda}{r+\lambda+\kappa}}.
\]
Appendix~\ref{app:details:ex:double-exponential-verification} derives a unique
threshold $a_\lambda>0$ for which the Poisson hitting value is
\begin{equation}
\label{eq:double-exp-poisson-value}
V(x)=
\begin{cases}
\displaystyle
a_\lambda\frac{\cosh(\beta x)}{\cosh(\beta a_\lambda)},
& |x|<a_\lambda,\\[2ex]
\displaystyle
\frac{\lambda}{r+\lambda}|x|
+\frac r{r+\lambda}a_\lambda
\ee^{-\gamma_\lambda(|x|-a_\lambda)},
& |x|\ge a_\lambda.
\end{cases}
\end{equation}
The same appendix shows
$V\ge g$ on $(-a_\lambda,a_\lambda)$ and
$V\le g$ outside. Corollary~\ref{cor:post-verification} therefore
verifies $V=\sV_\lambda$ and the optimality of the first Poisson
observation outside $(-a_\lambda,a_\lambda)$. No smooth-fit condition is used; indeed, the derivative is discontinuous at the two points with $|x|=a_\lambda$. However, since $g$ is continuous and belongs to $\calL_r^1$,
Theorem~\ref{thm:poisson-to-classical} gives
$\sV_\lambda(x)\to\sJ(x)$. Appendix~\ref{app:details:ex:double-exponential-verification}
also shows $a_\lambda\to a_\infty$ and $\sV_\lambda$ recovers the solution of the classical two-sided
compound-Poisson problem. Like $\sV_\lambda$, the classical value $\sJ$ does not satisfy smooth fit, as noted by Mordecki and Oli\'u Eguren~\cite{mordeckiOliuEguren2021}.
\end{example}

\subsection{Upward and downward spikes on resolvent-null sets}
\label{subsec:examples-robustness}

Poisson stopping cannot see changes in the terminal reward that are invisible
to the resolvent, even though classical stopping may exploit them. For this
subsection, write $\sV_\lambda^g$, $\sW^g$, and $\sJ^g$ to make the
dependence on the terminal reward explicit.

\begin{proposition}[Resolvent-based sensitivity bound]
\label{prop:reward-robustness}
Fix $\lambda>0$ and suppose $f,g,\widetilde g\in\calL_r^1$. Then
\begin{equation}
\label{eq:value-reward-lipschitz}
\bigl|\sV_\lambda^g-\sV_\lambda^{\widetilde g}\bigr|
\le \lambda R_r|g-\widetilde g|.
\end{equation}
Hence $g=\widetilde g$ \Rae implies
$\sV_\lambda^g=\sV_\lambda^{\widetilde g}$ for every $\lambda>0$, and the
corresponding limiting Poisson values agree whenever defined.
\end{proposition}

\begin{proof}[Proof sketch; details in Appendix~\ref{app:proof:prop:reward-robustness}]
Compare the same Poisson stopping rule under the two rewards and bound the
terminal-payoff difference by the discounted sum over all Poisson arrivals;
the Campbell formula gives \eqref{eq:value-reward-lipschitz}.
\end{proof}

Thus the Poisson values are unchanged by reward modifications supported on a
resolvent-null set (Definition~\ref{def:resolvent-null}). 

The next three examples locate the main hypotheses and conclusions of
the high-intensity and classical-comparison results relative to one another.
They show, respectively, that Poisson lower semicontinuity can
hold without the small-time condition~\eqref{eq:small-time}, that the least
supermedian \Rae majorant in
Theorem~\ref{thm:poisson-dynkin-characterization} need not majorize $g$
everywhere, and that Poisson lower
semicontinuity is sufficient but not necessary for the pointwise
majorization condition $\sW\ge g$ in
Theorem~\ref{thm:poisson-to-classical}.

Table~\ref{tab:spikes} summarizes the three examples. Throughout the examples, $X$ is standard Brownian motion on
$\RR$, $f=0$, and $r>0$. Then $\widehat g=g$ for $g\ge0$, every
Lebesgue-null set is resolvent-null because the transition laws have
densities and the first hitting time $\tau_y$ of a point $y$ satisfies
$\EE^x[\ee^{-r\tau_y}]=\ee^{-\sqrt{2r}|x-y|}$.

\begin{table}[ht]
\centering
\small
\setlength{\tabcolsep}{3pt}
\begin{tabular}{@{}p{1.6cm}p{3.3cm}p{3.3cm}p{2.6cm}p{2.0cm}@{}}
\hline
Example & Terminal reward $g$ & Regularity of $g$ &
$\sW\ge g$ holds? &
\shortstack{Classical\\comparison}\\
\hline
\ref{ex:irrational-reward}
& $1_{\RR\setminus\mathbb Q}$
& Poisson lsc, not lsc
& everywhere
& $\sW=\sJ$\\[0.4ex]
\ref{ex:rational-dust}
& $1_{\mathbb Q}$
& Not Poisson lsc
& only \Rae
& $\sW<\sJ$\\[0.4ex]
\ref{ex:harmless-upward-spike}
& $\min\{|x|,1\}+c\,1_{\{0\}}$
& Not Poisson lsc
& everywhere
& $\sW=\sJ$\\
\hline
\end{tabular}
\caption{The three resolvent-null spike examples, with $f=0$, as boundary cases for
Theorems~\ref{thm:poisson-dynkin-characterization} and~\ref{thm:poisson-to-classical},
with the classical comparison recorded in the final column. In all three,
$\sW$ is the least supermedian \Rae majorant of $g$
(Theorem~\ref{thm:poisson-dynkin-characterization}).}
\label{tab:spikes}
\end{table}

\begin{example}[Downward spikes preserve $\sW=\sJ$]
\label{ex:irrational-reward}
Let $g=1_{\RR\setminus\mathbb Q}$, where $\mathbb Q$ denotes the rationals.
Then $\mu R_\mu g\equiv1\ge g$, so $g$ is Poisson lower semicontinuous,
although it is not lower semicontinuous. It also fails the
small-time condition~\eqref{eq:small-time}: if $x$ is irrational,
Brownian motion visits rational spatial values at arbitrarily small positive
times almost surely, so
$\liminf_{t\downarrow0}g(X_t)=0<1=g(x)$. At every Poisson arrival the reward
equals one almost surely, so stopping at the first arrival is optimal and
$\sV_\lambda=\lambda/(r+\lambda)\uparrow1=\sW$. Also $\sJ\equiv1$, because
$g(X_t)=1$ almost surely for every $t>0$.
Thus Theorems~\ref{thm:poisson-dynkin-characterization},
\ref{thm:poisson-to-classical} and~\ref{thm:dynkin-characterization} all
apply, although lower semicontinuity and the small-time condition fail.
\end{example}

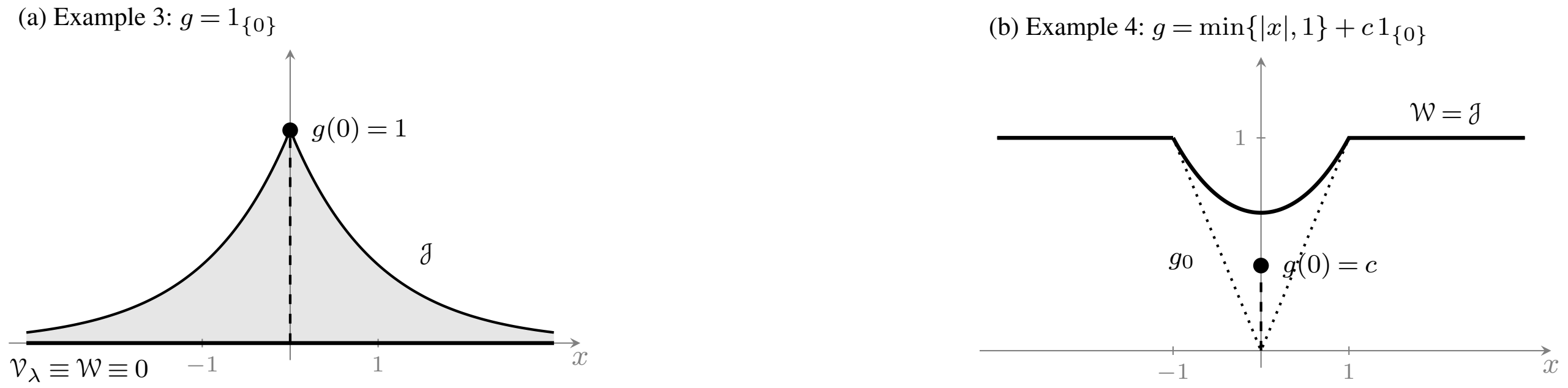
\begin{figure}[h!]
\centering
\begin{tikzpicture}[>=stealth, xscale=0.95, yscale=2.3]
  \fill[black!10] plot[domain=-3:3, samples=121, smooth] (\x, {exp(-abs(\x))}) -- (3,0) -- (-3,0) -- cycle;
  \draw[->, gray] (-3.2,0) -- (3.3,0) node[below] {\small $x$};
  \draw[->, gray] (0,-0.08) -- (0,1.38);
  \draw[gray] (-1,0.02) -- (-1,-0.02) node[below] {\scriptsize $-1$};
  \draw[gray] (1,0.02) -- (1,-0.02) node[below] {\scriptsize $1$};
  \draw[thick] plot[domain=-3:3, samples=121, smooth] (\x, {exp(-abs(\x))});
  \node at (1.55,0.42) {$\sJ$};
  \draw[very thick] (-3,0) -- (3,0);
  \node[below] at (-2.4,-0.03) {$\sV_\lambda\equiv\sW\equiv0$};
  \draw[thick, dashed] (0,0) -- (0,1);
  \node[circle, fill, inner sep=1.7pt, label={[label distance=1pt]right:$g(0)=1$}] at (0,1) {};
  \node[align=left, anchor=north west] at (-3.2,1.62) {(a) Example~\ref{ex:rational-dust}: $g=1_{\{0\}}$};
\end{tikzpicture}
\hfill
\begin{tikzpicture}[>=stealth, xscale=0.95, yscale=2.3]
  \draw[->, gray] (-3.2,0) -- (3.3,0) node[below] {\small $x$};
  \draw[->, gray] (0,-0.08) -- (0,1.38);
  \draw[gray] (-1,0.02) -- (-1,-0.02) node[below] {\scriptsize $-1$};
  \draw[gray] (1,0.02) -- (1,-0.02) node[below] {\scriptsize $1$};
  \draw[gray] (0.05,1) -- (-0.05,1) node[left] {\scriptsize $1$};
  \draw[thick, dotted] (-3,1) -- (-1,1) -- (0,0) -- (1,1) -- (3,1);
  \node at (-0.9,0.42) {$g_0$};
  \draw[very thick] (-3,1) -- (-1,1) plot[domain=-1:1, samples=61, smooth] (\x, {cosh(\x)/cosh(1)}) -- (3,1);
  \node[above] at (2.1,1.02) {$\sW=\sJ$};
  \draw[thick, dashed] (0,0) -- (0,0.4);
  \node[circle, fill, inner sep=1.7pt, label={[label distance=1pt]right:$g(0)=c$}] at (0,0.4) {};
  \node[align=left, anchor=north west] at (-3.2,1.62) {(b) Example~\ref{ex:harmless-upward-spike}: $g=\min\{|x|,1\}+c\,1_{\{0\}}$};
\end{tikzpicture}
\caption{The dichotomy of Theorem~\ref{thm:poisson-to-classical} for Brownian motion with $f=0$ and $r=1/2$. (a) A needle above $\sW$: $\sV_\lambda\equiv\sW\equiv0$ and the gap $\sJ-\sW$ (shaded) is positive everywhere. (b) A needle below $\sW$, with $c=0.4$, which leads to $\sW=\sJ$.}
\label{fig:needles}
\end{figure}

\begin{example}[Upward spikes above $\sW$ give $\sW<\sJ$]
\label{ex:rational-dust}
Let $g=1_{\mathbb Q}$. Then $R_rg=0$, so
Proposition~\ref{prop:reward-robustness} gives
$\sV_\lambda^g\equiv\sW^g\equiv0$, whereas hitting nearby rationals gives
$\sJ^g\equiv1$. Moreover, $\sW^g=0$ is the least member of
$\MP(0,g)$, although $\sW^g\not\ge g$ pointwise.
Hence this example illustrates the case allowed by
Theorem~\ref{thm:poisson-dynkin-characterization}: the Poisson limit retains
its least-supermedian characterization after pointwise majorization is
relaxed on a resolvent-null set. Since $\sW^g\not\ge g$,
Theorem~\ref{thm:poisson-to-classical} simultaneously gives
$\sW^g\ne\sJ^g$ (indeed $\sW^g<\sJ^g$). The needle $g=1_{\{0\}}$ of
Hobson and Zeng~\cite{hobson2020randomised} is the simplest instance,
illustrated in Figure~\ref{fig:needles}(a), and the
same mechanism applies to any resolvent-null set that classical stopping can
hit, such as a hyperplane for $d$-dimensional Brownian motion.

Nevertheless, $\sJ^g\equiv1$ is the least $r$-excessive majorant of $g$.
Indeed, if $h$ is an $r$-excessive majorant, then
Lemma~\ref{lem:excessive-stopping-domination} gives
$h(x)\ge\EE^x[\ee^{-r\tau_q}h(X_{\tau_q})]\ge\ee^{-\sqrt{2r}|x-q|}$ for every
$q\in\mathbb Q$. Letting $q\to x$ gives $h\ge1$, and the constant function
$1$ is $r$-excessive. Hence neither Poisson lower semicontinuity of $\widehat g$ nor the weaker
condition $\sW\ge g$ is necessary for the least-member conclusion of
Theorem~\ref{thm:dynkin-characterization}.
\end{example}

\begin{example}[Upward spikes below $\sW$ preserve $\sW=\sJ$]
\label{ex:harmless-upward-spike}
Let $g_0(x):=\min\{|x|,1\}$ and $g:=g_0+c\,1_{\{0\}}$ with
$0<c\le1/\cosh\sqrt{2r}$. Since $g_0$ is continuous and bounded,
Theorem~\ref{thm:poisson-to-classical} gives $\sW^{g_0}=\sJ^{g_0}$, and
stopping at the first exit from $(-1,1)$ shows that
$\sJ^{g_0}(0)\ge1/\cosh\sqrt{2r}\ge c$.
Proposition~\ref{prop:reward-robustness} gives
$\sW^g=\sW^{g_0}=\sJ^{g_0}\ge g$, so
Theorem~\ref{thm:poisson-to-classical} yields $\sW^g=\sJ^g$; see
Figure~\ref{fig:needles}(b). The common value is finite and hence is also the least Dynkin majorant by the
observation following Theorem~\ref{thm:dynkin-characterization}. However,
$g(0)=c>0=\lim_{\mu\uparrow\infty}\mu R_\mu g(0)$, so $g$ is not Poisson
lower semicontinuous. Thus Poisson lower semicontinuity is sufficient, but not necessary, for $\sW\ge g$.
\end{example}

\subsection{Limits at zero discounting}
\label{subsec:limit-outside-hr}

Two examples illustrate boundary cases at zero discounting.
In the first, a vanishing discount rate selects the least POST fixed point, even though at $r=0$ there is a continuum of such fixed
points. In the second example, a bounded lsc terminal reward $g\in \calL_0^1$ satisfying all our assumptions yields a limit $\sW$ that lies outside $\calH_0$, as permitted by
Theorem~\ref{thm:poisson-dynkin-characterization}.

\begin{example}[Vanishing discount selects the least POST fixed point]
\label{ex:vanishing-discount}
Let $f=0$ and $g\equiv1$.
For every positive discount rate $r'>0$, stopping at the
first Poisson arrival is optimal, and
$\sV_\lambda=\lambda/(r'+\lambda)$ is the unique POST
fixed point in $\calH_{r'}$
(Theorem~\ref{thm:optimal-poisson-stopping}).
As $r'\downarrow0$, these values increase to $1$,
although $g\notin\calL_0^1$, since $R_01=+\infty$,
and $1\notin\calH_0$, since
$\lim_{t\to\infty}\EE^x[1]=1\ne0$. At $r=0$, every constant $c$ no smaller than unity is a POST fixed point,
for then
\[
P_\lambda(c)=\lambda R_\lambda\max\{1,c\}=\lambda R_{\lambda} c= \lambda\int_0^\infty \ee^{-\lambda t}\EE^x[c] \,\dd t=c.
\]
On the other hand, every POST supersolution $V$ is at least unity, since
\[
V\ge P_\lambda(V)=\lambda R_\lambda\max\{V,1\}
\ge\lambda R_\lambda1=1.
\]
Thus, as the discount rate vanishes, the discounted values converge to $1$, the least POST fixed point at $r=0$, although the undiscounted operator has a continuum of fixed points.
\end{example}

\begin{figure}[!h]
\centering
\begin{tikzpicture}[>=stealth,xscale=0.76,yscale=2.15,
                    baseline=(current bounding box.north)]
  \foreach \n in {1,...,8} {
    \pgfmathsetmacro{\rightend}{\n+1/(\n*\n)}
    \fill[black!10] (\n,0) rectangle (\rightend,1);
    \draw[gray,densely dashed] (\n,0)--(\n,1)
      (\rightend,0)--(\rightend,1);
    \draw[thick] (\n,1)--(\rightend,1);
  }
  \draw[->,gray] (-0.15,0)--(8.65,0) node[below] {\small $x$};
  \draw[->,gray] (0,-0.08)--(0,1.25);
  \foreach \n in {1,...,8} {
    \draw[gray] (\n,0.02)--(\n,-0.02) node[below] {\scriptsize $\n$};
  }
  \draw[gray] (0.08,1)--(-0.08,1) node[left] {\scriptsize $1$};
  \node[anchor=north west] at (-0.15,1.52) {(a) Terminal reward $g$};
\end{tikzpicture}\hfill
\begin{tikzpicture}[>=stealth,xscale=0.42,yscale=2.15,
                    baseline=(current bounding box.north)]
  \draw[->,gray] (-0.25,0)--(15.8,0) node[below] {\small $x$};
  \draw[->,gray] (0,-0.08)--(0,1.25);
  \foreach \n in {3,6,9,12,15} {
    \draw[gray] (\n,0.02)--(\n,-0.02) node[below] {\scriptsize $\n$};
  }
  \draw[gray] (0.15,1)--(-0.15,1) node[left] {\scriptsize $1$};
  \foreach \rate/\linestyle in {0.5/{semithick},2/{thick,densely dotted},
                              5/{thick,dash dot},10/{very thick}} {
    \pgfmathsetmacro{\tail}{pi*pi/6}
    \pgfmathsetmacro{\val}{1-exp(-\rate*\tail)}
    \xdef\barcoords{(0,\val) (1,\val)}
    \foreach \n/\tail in {1/1.644934067, 2/0.644934067, 3/0.394934067, 4/0.283822956,
      5/0.221322956, 6/0.181322956, 7/0.153545178, 8/0.133137015,
      9/0.117512015, 10/0.105166336, 11/0.095166336, 12/0.086901873,
      13/0.079957428, 14/0.074040269} {
      \foreach \j in {1,...,16} {
        \pgfmathsetmacro{\xx}{\n+\j/(16*\n*\n)}
        \pgfmathsetmacro{\val}{1-exp(-\rate*(\tail-\j/(16*\n*\n)))}
        \xdef\barcoords{\barcoords\space (\xx,\val)}
      }
      \pgfmathsetmacro{\nexttail}{\tail-1/(\n*\n)}
      \pgfmathsetmacro{\val}{1-exp(-\rate*\nexttail)}
      \pgfmathtruncatemacro{\nextn}{\n+1}
      \xdef\barcoords{\barcoords\space (\nextn,\val)}
    }
    \edef\drawcurve{\noexpand\draw[\linestyle] plot coordinates {\barcoords};}
    \drawcurve
  }
  \draw[thick,dashed] (0,1)--(15,1);
  \node[above] at (11,1.02) {$\sW=\sJ$};
  \node[anchor=north west] at (-0.25,1.52) {(b) Poisson values $\sV_\lambda$};
  \draw[semithick] (0.3,-0.27)--(2.0,-0.27);
  \node[anchor=west] at (2.3,-0.27) {\scriptsize $\lambda=0.5$};
  \draw[thick,densely dotted] (8,-0.27)--(9.7,-0.27);
  \node[anchor=west] at (10,-0.27) {\scriptsize $\lambda=2$};
  \draw[thick,dash dot] (0.3,-0.49)--(2.0,-0.49);
  \node[anchor=west] at (2.3,-0.49) {\scriptsize $\lambda=5$};
  \draw[very thick] (8,-0.49)--(9.7,-0.49);
  \node[anchor=west] at (10,-0.49) {\scriptsize $\lambda=10$};
\end{tikzpicture}
\caption{(a) The terminal reward $g$: bars of height one
and widths $1/n^2$ (endpoints excluded).
(b) The Poisson values from~\eqref{eq:bar-poisson-value}
for several intensities, and their pointwise limit
$\sW=\sJ\equiv1$ (dashed).}
\label{fig:poisson-bar-values}
\end{figure}
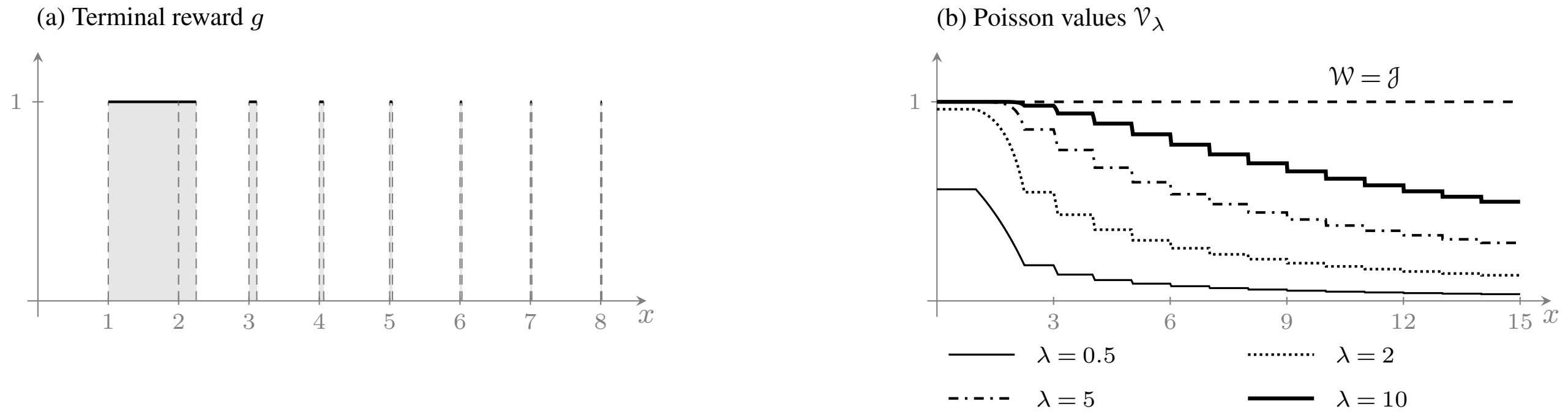

\begin{example}[A limiting value $\sW$ outside $\calH_0$]
\label{ex:limit-outside-hr}
Take the deterministic Hunt process $X_t=x+t$ on $\RR$,
with $r=0$ and $f=0$. Let $g$ be lsc and consist of bars of height one:
\[
g(x):=\sum_{n=1}^\infty 1_{(n,n+1/n^2)}(x).
\]
From each $x$, the remaining time spent in bars (to the right of $x$) is $R_0g(x)=\int_0^\infty g(x+t)\mathrm{d}t$, which can also be written as an integral over space, $\int_x^\infty g(y)\,\dd y$.  This quantity is bounded as the bar widths are summable:
\[
R_0g(x)=\int_x^\infty g(y)\,\dd y
\le\sum_{n=1}^\infty\frac1{n^2}<\infty,
\]
so our standing assumption $g\in\calL_0^1$ holds.
Clearly, $\sJ\equiv1$. For the Poisson problem, it is optimal to stop at the first Poisson arrival inside
a bar. The probability of missing all remaining bars is exponentially declining (at rate $\lambda$) in the remaining time spent in bars; hence, this probability is
$\ee^{-\lambda R_0g(x)}$. The Poisson optimal value is the probability of detecting at least one bar:
\begin{equation}
\label{eq:bar-poisson-value}
\sV_\lambda(x)=1-\ee^{-\lambda R_0g(x)},
\end{equation}
which is constant between bars and decreasing within each bar (see Figure~\ref{fig:poisson-bar-values}).

Next we consider two limits that do not commute:
$\lambda\uparrow\infty$ and $x\uparrow\infty$.
First, for fixed $x$, as $\lambda\uparrow\infty$,
we get $1-\exp(-\lambda R_0g(x))\uparrow1$; thus
$\sV_\lambda\uparrow\sW=\sJ\equiv1$. Second, for fixed $\lambda>0$, the remaining time
spent in bars $R_0g(x)$ decreases to zero as
$x\uparrow\infty$; hence
$1-\exp(-\lambda R_0g(x))\downarrow0$,
as illustrated in Figure~\ref{fig:poisson-bar-values}.

As a result, the convergence of $\sV_\lambda$ to $\sW$
is not uniform:
\[
\sup_{x\in\RR}|\sW(x)-\sV_\lambda(x)|=1
\qquad\text{for every }\lambda>0.
\]
At any fixed Poisson intensity $\lambda>0$, we have $\sV_\lambda\in\calH_0$ as $\sV_\lambda$ is bounded and
$\EE^x\sV_\lambda(X_t)=\sV_\lambda(x+t)\to0$ as $t\to\infty$.
However, the long-term expectation of $\sW\equiv1$ does not
vanish, so $\sW\notin\calH_0$. Still, Theorem~\ref{thm:poisson-dynkin-characterization}
says that $\sW\equiv1$ is the least member of $\MP(0,g)$ with $r=0$.
\end{example}

\FloatBarrier

\section{Conclusion}

This paper has developed a unified theory of
Poisson optimal stopping, showing that such
problems are tractable under mild conditions on
the stochastic process $X=\{X_t\}$ and the running
and terminal reward functions $f$ and $g$.
First, for a fixed Poisson intensity $\lambda > 0$, we find that the optimal value $\sV_\lambda$ is the unique solution of a resolvent fixed-point equation in the function class $\calH_r$, which admits nonsmooth, discontinuous and unbounded functions. This class allows us to exploit monotonicity and the null property to show existence and uniqueness of the fixed point, bypassing the lack of contractivity of the POST operator when the data are unbounded.
The fixed point also yields a hitting policy which is optimal among all history-dependent and randomized policies: stop at the first Poisson arrival at which the terminal gain $g$ dominates $\sV_\lambda$.

Second, we characterize the high-intensity limit of these fixed points, $\sW := \lim_{\lambda \uparrow \infty} \sV_\lambda$, independently of the classical stopping value and without assuming that the limit belongs to $\calH_r$:
 $\sW$ is
the least resolvent-a.e.\ majorant of the terminal reward whose difference from $R_rf$ is $r$-supermedian in the extended sense.
This characterization remains valid if extended supermediancy is replaced by extended excessiveness.
It mirrors Dynkin's classical least-excessive-majorant characterization, but with resolvent-a.e.\ majorization replacing Dynkin's pointwise majorization. The limiting value lies in $\calH_r$ if and only if such a majorant in $\calH_r$ exists.

Third, we show that the high-intensity limit $\sW$ equals the classical  stopping value $\sJ$ if and only if $\sW$ majorizes the terminal reward $g$ pointwise.
A discrepancy between $\sW$ and $\sJ$ arises precisely
when $\sW$ falls below $g$ at some state. The set of such states
is resolvent-null, although $\sW$ and $\sJ$ may differ at every state.
Equality between $\sW$ and $\sJ$ is guaranteed
under the new regularity notion of Poisson lower semicontinuity
of the reduced terminal reward $\widehat{g}$, which is implied by each of three sufficient conditions on the terminal reward $g$ itself: (i) Poisson lower semicontinuity, (ii) lower
semicontinuity, and (iii) Shiryaev's small-time condition.
Our examples show that (i) can hold even when the classical conditions (ii) and (iii) fail. When the classical value is finite, any of these regularity conditions also yields a generalized Dynkin-type
least-excessive-majorant characterization with a running reward. 

\section*{Acknowledgments}
We thank Jan van Casteren and Geoffrey Pritchard for helpful early discussions.

\section*{AI use}

The mathematical contributions of this paper substantially predate the availability of generative AI tools. AI tools were subsequently used as an aid in reviewing the mathematical arguments, improving the clarity of expression, and exploring the wider literature. The authors take full responsibility for the results, proofs, and presentation of the paper.

\bibliographystyle{spr-ims-number}
\bibliography{references}

\clearpage
\begin{appendix}
\numberwithin{equation}{section}
\setcounter{equation}{0}
\renewcommand{\theHequation}{appendix.\thesection.\arabic{equation}}

\section{Proofs for Section~\ref{sec:setup}: Setup and preliminaries}\label{app:proofs-setup}

\subsection{Proof details for Lemma~\ref{lem:resolvent}}\label{app:proof:lem:resolvent}

\begin{proof}
Let $a=r+\lambda$ and $b=r+\mu$. By Fubini's theorem, justified by the assumed resolvent integrability, and the Markov property,
\begin{align*}
R_aR_b h(x)
&=\int_0^\infty \ee^{-at}\EE^x\!\left[\int_0^\infty \ee^{-bs}\EE^{X_t} h(X_s)\,\dd s\right]\dd t \\
&=\int_0^\infty\int_0^\infty \ee^{-at-bs}\EE^x h(X_{t+s})\,\dd s\,\dd t.
\end{align*}
With the change of variables $u=t+s$ and $0\le t\le u$, this becomes
\[
\begin{aligned}
R_aR_b h(x)
&=
\int_0^\infty \EE^x h(X_u)\left(\int_0^u \ee^{-at-b(u-t)}\,\dd t\right)\dd u \\
&=
\int_0^\infty \EE^x h(X_u)\,\ee^{-bu}\left(\int_0^u \ee^{-(a-b)t}\,\dd t\right)\dd u \\
&=
\int_0^\infty \frac{\ee^{-au}-\ee^{-bu}}{b-a}\,\EE^x h(X_u)\,\dd u
=
\frac{R_a h(x)-R_b h(x)}{b-a}.
\end{aligned}
\]
This gives \eqref{eq:resolvent-equation}. Equation~\eqref{eq:resolvent-equation-special} is the special case $\mu=0$.
\end{proof}

\subsection{Proof details for Lemma~\ref{lem:hr-embedding-resolvent}}
\label{app:proof:lem:hr-embedding-resolvent}

\begin{proof}
By the Markov property and Tonelli's theorem,
\[
\ee^{-rt}\EE^x[R_{r+\mu}|h|(X_t)]
=\int_0^\infty \ee^{-\mu s}
  \ee^{-r(t+s)}\EE^x|h(X_{t+s})|\,\dd s.
\]
The right-hand side is finite and uniformly bounded in $t$, and tends to zero
as $t\to\infty$ by Definition~\ref{def:hr-class} and dominated convergence.
At $t=0$ it also gives $R_{r+\mu}|h|(x)<\infty$. Since
$|R_{r+\mu}h|\le R_{r+\mu}|h|$, both claims follow.
\end{proof}

\subsection{Proof details for Lemma~\ref{lem:resolvent-maps-lr-to-hr}}\label{app:proof:lem:resolvent-maps-lr-to-hr}

\begin{proof}
Using the Markov property and Tonelli's theorem, we have for $t\ge0$,
\begin{align*}
\EE^x R_r|h|(X_t)
&=\EE^x\left[\int_0^\infty \ee^{-rs}\,\EE^{X_t}|h(X_s)|\,\dd s\right]\\
&=\int_0^\infty \ee^{-rs}\,\EE^x|h(X_{t+s})|\,\dd s.
\end{align*}
Multiplying by $\ee^{-rt}$ and changing variables $u=t+s$ gives
\[
\ee^{-rt}\EE^x R_r|h|(X_t)
=
\int_t^\infty \ee^{-ru}\EE^x|h(X_u)|\,\dd u.
\]
The right-hand side is a tail integral of a nonnegative integrable function. Hence it is bounded above by $R_r|h|(x)<\infty$ and tends to zero as $t\to\infty$. Since
\[
\ee^{-rt}\EE^x|R_rh(X_t)|
\le
\ee^{-rt}\EE^x R_r|h|(X_t),
\]
Definition~\ref{def:hr-class} gives $R_rh\in\calH_r$.
\end{proof}

\subsection{Proof details for Lemma~\ref{lem:null-property}}\label{app:proof:lem:null-property}

\begin{proof}
Fix $h\in\calH_r$ and define
\[
C(x,t):=\sup_{s\ge t}\ee^{-rs}\EE^x|h(X_s)|,\qquad t\ge0.
\]
Then $C(x,t)$ is nonnegative, finite, nonincreasing in $t$, and $C(x,t)\downarrow 0$ as $t\uparrow\infty$. Let $T_{n,\lambda}$ denote the $n$th arrival time of a Poisson process of rate $\lambda$. By iterating the resolvent kernel, or equivalently by using the Erlang density of $T_{n,\lambda}$ (see Remark~\ref{rem:erlang}),
\[
(\lambda R_{r+\lambda})^n|h|(x)
=
\int_0^\infty \frac{\lambda^n t^{n-1}}{(n-1)!}\ee^{-(r+\lambda)t}\EE^x|h(X_t)|\,\dd t.
\]
Since $\ee^{-rt}\EE^x|h(X_t)|\le C(x,t)$, it follows that
\[
(\lambda R_{r+\lambda})^n|h|(x)
\le
\int_0^\infty \frac{\lambda^n t^{n-1}}{(n-1)!}\ee^{-\lambda t}C(x,t)\,\dd t
=
\EE\!\left[C(x,T_{n,\lambda})\right].
\]
Fix $T>0$. Because $C(x,\cdot)$ is nonincreasing,
\[
C(x,T_{n,\lambda})
\le
C(x,0)\,1_{\{T_{n,\lambda}\le T\}}+C(x,T)\,1_{\{T_{n,\lambda}>T\}},
\]
and therefore
\[
\EE\!\left[C(x,T_{n,\lambda})\right]
\le
C(x,0)\,\mathbb{P}(T_{n,\lambda}\le T)+C(x,T).
\]
Now $T_{n,\lambda}\to\infty$ in probability as $n\uparrow\infty$, so $\mathbb{P}(T_{n,\lambda}\le T)\to0$. Hence
\[
\limsup_{n\uparrow\infty}(\lambda R_{r+\lambda})^n|h|(x)\le C(x,T).
\]
Letting $T\uparrow\infty$ yields
\[
\lim_{n\uparrow\infty}(\lambda R_{r+\lambda})^n|h|(x)=0,
\]
and therefore also $(\lambda R_{r+\lambda})^n h(x)\to0$. This proves part~(1). For part~(2), assume $|h|\le \lambda R_{r+\lambda}|h|$ pointwise. By induction,
\[
0\le |h|\le (\lambda R_{r+\lambda})^n|h|,\qquad n\in\NN.
\]
Letting $n\uparrow\infty$ and using part~(1) gives $|h|=0$, so $h=0$.
\end{proof}

\section{Proofs for Section~\ref{sec:finite-poisson-intensity}: Poisson optimal stopping with finite Poisson intensity}\label{app:proofs-finite}

\subsection{Proof details for Lemma~\ref{lem:poisson-value-boundedness}}\label{app:proof:lem:poisson-value-boundedness}

\begin{proof}
Let $\tau \in \calT_\lambda$ and let $V$ be given by~\eqref{eq:poisson-stopping-value-associated}. Writing the terminal reward as a sum over Poisson arrival times,
\[
\ee^{-r\tau} g(X_\tau)1_{\{\tau<\infty\}}
=
\sum_{i=1}^\infty \ee^{-rT_{i,\lambda}} g(X_{T_{i,\lambda}})1_{\{\tau=T_{i,\lambda}\}},
\]
we obtain, by Tonelli's theorem and the Campbell formula for the Poisson process $N^\lambda$ independent of $X$,
\begin{align*}
\EE^x\!\left[\ee^{-r\tau} |g(X_\tau)|1_{\{\tau<\infty\}}\right]
&\le
\EE^x\!\left[\sum_{i=1}^\infty \ee^{-rT_{i,\lambda}}|g(X_{T_{i,\lambda}})|\right] \\
&=
\EE^x\!\left[\int_0^\infty \ee^{-rt}|g(X_t)|\,\dd N_t^\lambda\right] \\
&=
\lambda\,\EE^x\!\left[\int_0^\infty \ee^{-rt}|g(X_t)|\,\dd t\right]
=
\lambda R_r|g|(x).
\end{align*}
For the running payoff,
\[
\EE^x\!\left[\int_0^\tau \ee^{-rt}|f(X_t)|\,\dd t\right]
\le
\EE^x\!\left[\int_0^\infty \ee^{-rt}|f(X_t)|\,\dd t\right]
=
R_r|f|(x).
\]
Therefore
\[
|V(x)|
\le
\EE^x\!\left[\ee^{-r\tau} |g(X_\tau)|1_{\{\tau<\infty\}}+\int_0^\tau \ee^{-rt}|f(X_t)|\,\dd t\right]
\le
R_r(\lambda |g|+|f|)(x)
=
U(x).
\]
Finally, $U\in\calH_r$ by Lemma~\ref{lem:resolvent-maps-lr-to-hr},
since $\lambda|g|+|f|\in\calL_r^1$. If $V$ is Borel measurable, then $|V|\le U$
implies $V\in\calH_r$.
\end{proof}

\subsection{Proof details for Lemma~\ref{lem:poisson-hitting-value-characterization}}
\label{app:proof:lem:poisson-hitting-value-characterization}

\begin{proof}
Let $V_\calS$ be the value of $\tau_\lambda(\calS)$ and
$\calC:=\calX\setminus\calS$. Write $T_1:=T_{1,\lambda}$ for the first rate-$\lambda$ Poisson arrival. At $T_1$, the rule
stops on $\{X_{T_1}\in\calS\}$ and otherwise restarts from $X_{T_1}$.
The Markov property at the independent arrival time $T_1$ and the
memoryless property therefore give
\begin{align*}
V_\calS(x)
&=\EE^x\left[\int_0^{T_1}\ee^{-rt}f(X_t)\,\dd t\right]\\
&\quad+\EE^x\left[\ee^{-rT_1}
\bigl(1_\calS(X_{T_1})g(X_{T_1})
+1_\calC(X_{T_1})V_\calS(X_{T_1})\bigr)\right]\\
&=R_{r+\lambda}f(x)
 +\lambda R_{r+\lambda}(1_\calS g+1_\calC V_\calS)(x).
\end{align*}
Lemma~\ref{lem:poisson-value-boundedness} gives $V_\calS\in\calH_r$.

If $h,h'\in\calH_r$ solve the same equation, then
\[
h-h'=\lambda R_{r+\lambda}\bigl(1_\calC(h-h')\bigr)
\le\lambda R_{r+\lambda}((h-h')^+).
\]
Taking positive parts and applying the null property gives $h\le h'$; reversing
the roles gives equality.
\end{proof}

\subsection{Proof details for Proposition~\ref{prop:post-sandwich-fixed-point}}
\label{app:proof:prop:post-sandwich-fixed-point}

\begin{proof}
Let $h_{\mathrm L},h_{\mathrm U}\in\calH_r$ satisfy
$h_{\mathrm L}\le P_\lambda(h_{\mathrm L})$ and
$P_\lambda(h_{\mathrm U})\le h_{\mathrm U}$. We first show that the
subsolution is indeed below the supersolution. We have
\begin{align*}
h_{\mathrm L}-h_{\mathrm U}
&\le P_\lambda(h_{\mathrm L})-P_\lambda(h_{\mathrm U})\\
&=\lambda R_{r+\lambda}
\left(\max\{g,h_{\mathrm L}\}-\max\{g,h_{\mathrm U}\}\right)\\
&\le \lambda R_{r+\lambda}\bigl((h_{\mathrm L}-h_{\mathrm U})^+\bigr).
\end{align*}
Since the right-hand side is nonnegative,
\[
0\le(h_{\mathrm L}-h_{\mathrm U})^+
\le\lambda R_{r+\lambda}\bigl((h_{\mathrm L}-h_{\mathrm U})^+\bigr).
\]
Because $\calH_r$ is closed under taking positive parts of differences, the
null property gives $h_{\mathrm L}\le h_{\mathrm U}$.

The operator $P_\lambda$ maps $\calH_r$ into itself. Indeed,
$R_{r+\lambda}|f|$ and $R_{r+\lambda}|g|$ are dominated by
$R_r|f|$ and $R_r|g|$, respectively, which lie in $\calH_r$ by
Lemma~\ref{lem:resolvent-maps-lr-to-hr}; and
$R_{r+\lambda}|h|\in\calH_r$ by Lemma~\ref{lem:hr-embedding-resolvent}.
Since $|f+\lambda\max\{g,h\}|\le |f|+\lambda|g|+\lambda|h|$, the claim follows.

Now put $h_0=h_{\mathrm L}$ and $h_{n+1}=P_\lambda(h_n)$. Since
$h_{\mathrm L}\le P_\lambda(h_{\mathrm L})$, monotonicity of $P_\lambda$
gives
\[
h_0\le h_1\le h_2\le\cdots.
\]
Monotonicity combined with $h_{\mathrm L}\le h_{\mathrm U}$ and
$P_\lambda(h_{\mathrm U})\le h_{\mathrm U}$ gives
\[
h_1=P_\lambda(h_{\mathrm L})
\le P_\lambda(h_{\mathrm U})
\le h_{\mathrm U}. 
\]
Then, by induction, we obtain $h_n\le h_{\mathrm U}$ for every $n$. Thus
\[
h_{\mathrm L}=h_0\le h_1\le\cdots\le h_n\le h_{\mathrm U}.
\]
Let $V^{\mathrm{P}}:=\lim_n h_n$. Then
$\max\{g,h_n\}\to\max\{g,V^{\mathrm{P}}\}$ pointwise and is dominated, for the
$R_{r+\lambda}$ integral, by $|g|+|h_{\mathrm L}|+|h_{\mathrm U}|$.
This function lies in $\calL_{r+\lambda}^1$ as
$g\in\calL_r^1$, such that Lemma~\ref{lem:hr-embedding-resolvent} applies. Dominated convergence therefore gives
\[
V^{\mathrm{P}}
=\lim_{n\to\infty}P_\lambda(h_n)
=R_{r+\lambda}\bigl(f+\lambda\max\{g,V^{\mathrm{P}}\}\bigr)
=P_\lambda(V^{\mathrm{P}}).
\]
The sandwich also puts $V^{\mathrm{P}}$ in $\calH_r$.

Finally, if $V_1$ and $V_2$ are two POST fixed points
in $\calH_r$, then
\[
0\le(V_1-V_2)^+
\le\lambda R_{r+\lambda}(V_1-V_2)^+,
\]
so the null property gives $V_1\le V_2$;
interchanging $V_1$ and $V_2$ gives equality.
\end{proof}

\subsection{Proof details for Proposition~\ref{prop:post-fixed-point-existence}}\label{app:proof:prop:post-fixed-point-existence}

\begin{proof}
Let $V$ be any Poisson hitting value and set
\[
U:=R_r(\lambda|g|+|f|).
\]
We apply Proposition~\ref{prop:post-sandwich-fixed-point} with
$h_{\mathrm L}=V$ and $h_{\mathrm U}=U$. Lemma~\ref{lem:poisson-value-boundedness}
gives $V,U\in\calH_r$. Let $\calS$ be the stopping set associated with
$V$ and write $\calC:=\calX\setminus\calS$. By
Lemma~\ref{lem:poisson-hitting-value-characterization}, $V$ satisfies the
hitting-value equation, and therefore
\[
V
=\lambda R_{r+\lambda}(1_\calS g+1_\calC V)+R_{r+\lambda}f
\le \lambda R_{r+\lambda}\max\{g,V\}+R_{r+\lambda}f
=P_\lambda(V).
\]
Thus it remains only to verify that $P_\lambda(U)\le U$.

We have
\begin{align*}
P_\lambda(U)
&=\lambda R_{r+\lambda}\max\{g,U\}+R_{r+\lambda}f\\
&=\lambda R_{r+\lambda}\bigl(U+(g-U)^+\bigr)+R_{r+\lambda}f\\
&=\lambda R_{r+\lambda}U
  +\lambda R_{r+\lambda}(g-U)^+
  +R_{r+\lambda}f.
\end{align*}
Since $U\ge0$, $(g-U)^+\le g^+\le |g|$. By the resolvent equation,
\[
\lambda R_{r+\lambda}U
=\lambda R_{r+\lambda}R_r(\lambda|g|+|f|)
=(R_r-R_{r+\lambda})(\lambda|g|+|f|).
\]
Hence
\begin{align*}
P_\lambda(U)
&=(R_r-R_{r+\lambda})(\lambda|g|+|f|)
  +\lambda R_{r+\lambda}(g-U)^+
  +R_{r+\lambda}f\\
&=\underbrace{R_r(\lambda|g|+|f|)}_{=U}
  -\lambda R_{r+\lambda}\underbrace{\bigl(|g|-(g-U)^+\bigr)}_{\ge0}
  -R_{r+\lambda}\underbrace{(|f|-f)}_{\ge0}\\
&\le U.
\end{align*}
Proposition~\ref{prop:post-sandwich-fixed-point} therefore gives a unique POST
fixed point $V^{\mathrm{P}}$ satisfying $V\le V^{\mathrm{P}}\le U$.
\end{proof}

\subsection{Proof details for Proposition~\ref{prop:post-fixed-point-upper-bound}}
\label{app:proof:prop:post-fixed-point-upper-bound}

\begin{proof}
By Proposition~\ref{prop:post-fixed-point-existence}, there exists a unique
POST fixed point $V^{\mathrm P}\in\calH_r$. Fix an arbitrary admissible
Poisson stopping rule $\tau\in\calT_\lambda$; hence, the arbitrary policy $\tau$ can stop only at the independent Poisson arrival times (or never). Also fix an initial
state $x\in\calX$.

We show that
\[
V_\tau(x)\le V^{\mathrm P}(x).
\]
Since $\tau$ is arbitrary, this will imply
$\sV_\lambda\le V^{\mathrm P}$ as desired.

The proof proceeds in four parts. We first derive a fixed-point
identity for $V^\mathrm{P}$ evaluated at the $n$th Poisson arrival time $T_{n,\lambda}$, for arbitrary $n$,
and then introduce suitable truncated rewards $Y_n$. The remaining two parts establish the inequality and the limit in the following proof strategy:
\begin{equation}
\label{eq:prop3-proof-strategy}
V^{\mathrm P}(x)
 \ge
\EE^x[Y_n]
\longrightarrow
V_\tau(x)
\qquad\text{as }n\to\infty.
\end{equation}

\emph{The fixed-point identity.}
Write $T_n:=T_{n,\lambda}$ and $T_0:=0$. The fixed point satisfies
$V^{\mathrm P}=P_\lambda(V^{\mathrm P})$, or
\[
V^{\mathrm P}
=
R_{r+\lambda}f
+
\lambda R_{r+\lambda}\max\{g,V^{\mathrm P}\}.
\]
As $T_1\sim\operatorname{Exp}(\lambda)$ is independent of $X$, this is
equivalent to
\begin{equation}
\label{eq:fixed-point-one-arrival}
V^{\mathrm P}(x)
=
\EE^x\left[
\int_0^{T_1}\ee^{-rt}f(X_t)\,\dd t
+
\ee^{-rT_1}\max\{g,V^{\mathrm P}\}(X_{T_1})
\right].
\end{equation}
The integrability needed here follows from
$f,g\in\calL_r^1$ and
$V^{\mathrm P}\in\calH_r\subseteq\calL_{r+\lambda}^1$.

Next, we evaluate \eqref{eq:fixed-point-one-arrival} at
$X_{T_n}$. Using the Markov property at the independent arrival time
$T_n$, together with the independence and memorylessness of the Poisson
arrivals, we obtain the restarted identity at $T_n$.
Discounting back to time $0$ then yields, for every $n\ge0$,
\begin{equation}
\label{eq:fixed-point-restarted}
\ee^{-rT_n}V^{\mathrm P}(X_{T_n})
=
\EE^x\left[
\left.
\int_{T_n}^{T_{n+1}}\ee^{-rt}f(X_t)\,\dd t
+
\ee^{-rT_{n+1}}
\max\{g,V^{\mathrm P}\}(X_{T_{n+1}})
\right|
\calF_{T_n}
\right].
\end{equation}
This restarted identity will be used in the one-step comparison below.

\emph{Truncated rewards.}
For $n\ge0$, define the truncated (at time $T_n$) stopping reward associated
with the stopping policy $\tau$ by
\begin{equation}
\label{eq:Yn-definition}
Y_n
:=
\int_0^{\tau\wedge T_n}\ee^{-rt}f(X_t)\,\dd t
+
\ee^{-r\tau}g(X_\tau)1_{\{\tau\le T_n\}}
+
\ee^{-rT_n}V^{\mathrm P}(X_{T_n})1_{\{\tau>T_n\}}.
\end{equation}
Thus $Y_n$ adheres to the rule $\tau$ up to $T_n$. If the rule $\tau$ has not yet
stopped, then $Y_n$ is determined by replacing the remaining running and terminal payoffs by the
continuation value $V^{\mathrm P}(X_{T_n})$.

Since $T_0=0<\tau$ almost surely, $Y_0=V^{\mathrm P}(X_0)=V^{\mathrm P}(x)$
under $\PP^x$. Thus $\EE^x[Y_0]=V^{\mathrm P}(x)$, which is the starting point for
the inequality in \eqref{eq:prop3-proof-strategy}.

Moreover, the expectation of $Y_n$ is finite, as its definition~\eqref{eq:Yn-definition} yields the bound
\[
\EE^x\,|Y_n| 
\le
R_r|f|(x)
+
\lambda R_r|g|(x)
+
(\lambda R_{r+\lambda})^n|V^{\mathrm P}|(x)
<\infty.
\]
The first two terms bound the running and terminal payoffs as in
Lemma~\ref{lem:poisson-value-boundedness} and are finite since
$f,g\in\calL_r^1$. For the third term, dropping the indicator and applying
the Erlang representation~\eqref{eq:erlang-representation} gives
\[
\EE^x\left[\ee^{-rT_n}|V^{\mathrm P}(X_{T_n})|1_{\{\tau>T_n\}}\right]
\le
\EE^x\left[\ee^{-rT_n}|V^{\mathrm P}(X_{T_n})|\right]
=
(\lambda R_{r+\lambda})^n|V^{\mathrm P}|(x),
\]
with the right-hand side interpreted as $|V^{\mathrm P}|(x)$ when $n=0$.
It is finite by $V^{\mathrm P}\in\calH_r$ and Remark~\ref{rem:erlang}.

\emph{The one-step comparison.}
Next, we compare $Y_n$ and $Y_{n+1}$. Subtracting their
definitions~\eqref{eq:Yn-definition} gives
\begin{align*}
Y_{n+1}-Y_n
={}&
\left(
\int_0^{\tau\wedge T_{n+1}}\ee^{-rt}f(X_t)\,\dd t
-
\int_0^{\tau\wedge T_n}\ee^{-rt}f(X_t)\,\dd t
\right)
\\
&\quad+
\ee^{-r\tau}g(X_\tau)
\left(
1_{\{\tau\le T_{n+1}\}}
-
1_{\{\tau\le T_n\}}
\right)
\\
&\quad+
\ee^{-rT_{n+1}}V^{\mathrm P}(X_{T_{n+1}})
1_{\{\tau>T_{n+1}\}}
-
\ee^{-rT_n}V^{\mathrm P}(X_{T_n})
1_{\{\tau>T_n\}}.
\end{align*}
The two terms involving $f$ combine as
\[
\int_0^{\tau\wedge T_{n+1}}\ee^{-rt}f(X_t)\,\dd t
-
\int_0^{\tau\wedge T_n}\ee^{-rt}f(X_t)\,\dd t
=
1_{\{\tau>T_n\}}
\int_{T_n}^{T_{n+1}}\ee^{-rt}f(X_t)\,\dd t.
\]
On $\{\tau\le T_n\}$, both minima equal $\tau$; on $\{\tau>T_n\}$,
admissibility forces $\tau\ge T_{n+1}$, so the minima are $T_n$ and
$T_{n+1}$, respectively, which gives the integral on the right.

For the terms involving $g$, we use
\[
1_{\{\tau\le T_{n+1}\}}
-
1_{\{\tau\le T_n\}}
=1_{\{\tau\le T_{n+1}\}\setminus \{\tau\le T_n\} }
=1_{\{\tau=T_{n+1}\}},
\]
where again we have used the fact that $\tau$ can only take values in the set of Poisson arrivals.

Using the last two displayed equations, we obtain
\begin{align}
Y_{n+1}-Y_n
={}&
1_{\{\tau>T_n\}}
\int_{T_n}^{T_{n+1}}\ee^{-rt}f(X_t)\,\dd t
+
\ee^{-rT_{n+1}}g(X_{T_{n+1}})
1_{\{\tau=T_{n+1}\}}
\notag\\
&\quad+
\ee^{-rT_{n+1}}V^{\mathrm P}(X_{T_{n+1}})
1_{\{\tau>T_{n+1}\}}
-
\ee^{-rT_n}V^{\mathrm P}(X_{T_n})
1_{\{\tau>T_n\}}.
\label{eq:Yn-difference}
\end{align}
The right-hand side has four terms. Here we combine the second and third
terms, which involve the common discount factor $\exp(-rT_{n+1})$. 
These two terms describe the two possibilities at $T_{n+1}$ under the
stopping rule $\tau$: if $\tau=T_{n+1}$, the terminal payoff is
$g(X_{T_{n+1}})$, whereas if $\tau>T_{n+1}$, our truncation procedure assigns the terminal payoff $V^{\mathrm P}(X_{T_{n+1}})$. In either case, and whatever the stopping policy $\tau$, the
resulting value is bounded above by
$\max\{g,V^{\mathrm P}\}(X_{T_{n+1}})$.
Accordingly, we use the pointwise inequalities
\[
g(X_{T_{n+1}})
\le
\max\{g,V^{\mathrm P}\}(X_{T_{n+1}})
\quad\text{and}\quad
V^{\mathrm P}(X_{T_{n+1}})
\le
\max\{g,V^{\mathrm P}\}(X_{T_{n+1}}).
\]
Moreover, again because $\tau$ takes values only in the Poisson arrival times, $1_{\{\tau=T_{n+1}\}} + 1_{\{\tau>T_{n+1}\}} = 1_{\{\tau > T_n\}}$. Hence the sum of the second and third terms in~\eqref{eq:Yn-difference} is bounded above by
$\ee^{-rT_{n+1}}\max\{g,V^{\mathrm P}\}(X_{T_{n+1}})1_{\{\tau>T_n\}}$.

We thus obtain
\begin{align}
&Y_{n+1}-Y_n
\le\notag
\\
&\quad 1_{\{\tau>T_n\}}
\Bigg[
\int_{T_n}^{T_{n+1}}\ee^{-rt}f(X_t)\,\dd t
+
\ee^{-rT_{n+1}}
\max\{g,V^{\mathrm P}\}(X_{T_{n+1}})
-
\ee^{-rT_n}V^{\mathrm P}(X_{T_n})
\Bigg].
\label{eq:Yn-difference-bound}
\end{align}
We now take conditional expectations given $\calF_{T_n}$. The indicator
$1_{\{\tau>T_n\}}$ is $\calF_{T_n}$-measurable and can therefore be
kept outside the conditional expectation. By
\eqref{eq:fixed-point-restarted}, the conditional expectation of the
expression inside the square brackets in
\eqref{eq:Yn-difference-bound} is zero. Hence, by the tower property,
\[
\EE^x[Y_{n+1}-Y_n]\le0.
\]
Consequently,
\[
\EE^x[Y_{n+1}]\le\EE^x[Y_n],
\qquad n\ge0.
\]
Together with $\EE^x[Y_0]=V^{\mathrm P}(x)$, this gives
\[
\EE^x[Y_n]\le V^{\mathrm P}(x),
\qquad n\ge0.
\]
This proves the inequality in
\eqref{eq:prop3-proof-strategy}.

\emph{Removing the truncation.}
It only remains to let $n\to\infty$ in the definition of $Y_n$, to prove the limit in equation~\eqref{eq:prop3-proof-strategy}. 
For the running payoff term involving $f$, since $T_n\uparrow\infty$ a.s.,
\[
\left|
\int_0^{\tau\wedge T_n}\ee^{-rt}f(X_t)\,\dd t
-
\int_0^\tau\ee^{-rt}f(X_t)\,\dd t
\right|
\le
\int_{T_n}^\infty\ee^{-rt}|f(X_t)|\,\dd t
\longrightarrow 0 \ \quad\mbox{a.s.}
\]
The right-hand side is dominated by
$\int_0^\infty\ee^{-rt}|f(X_t)|\,\dd t$, which is integrable because
$f\in\calL_r^1$. Hence the expected value of the truncated running payoff converges to that of the full running payoff.

Similarly, for the term involving $g$,
\[
\ee^{-r\tau}g(X_\tau)1_{\{\tau\le T_n\}}
\longrightarrow
\ee^{-r\tau}g(X_\tau)1_{\{\tau<\infty\}}  \quad \mbox{a.s.}
\]
Moreover,
\[
\left|
\ee^{-r\tau}g(X_\tau)1_{\{\tau\le T_n\}}
\right|
\le
\sum_{i\ge1}\ee^{-rT_i}|g(X_{T_i})|,
\]
whose expectation is $\lambda R_r|g|(x)<\infty$. Thus the terminal-payoff
term also converges in $L^1$.

Finally, the truncation term involving $V^{\mathrm P}$ vanishes in $L^1$,
since the Erlang representation (Remark~\ref{rem:erlang}) and part~1 of
the null property (Lemma~\ref{lem:null-property}) applied to
$|V^{\mathrm P}|\in\calH_r$ give
\[
\EE^x\left[
\ee^{-rT_n}|V^{\mathrm P}(X_{T_n})|
1_{\{\tau>T_n\}}
\right]
\le
(\lambda R_{r+\lambda})^n|V^{\mathrm P}|(x)
\longrightarrow0.
\]
Consequently,
\[
Y_n
\longrightarrow
\int_0^\tau\ee^{-rt}f(X_t)\,\dd t
+
\ee^{-r\tau}g(X_\tau)1_{\{\tau<\infty\}}
\qquad\text{in }L^1.
\]
It follows that
\[
\EE^x[Y_n]\longrightarrow V_\tau(x).
\]
This proves the convergence in
\eqref{eq:prop3-proof-strategy} and the proof is complete.
\end{proof}

\subsection{Proof details for Proposition~\ref{prop:post-policy-improvement}}
\label{app:proof:prop:post-policy-improvement}

\begin{proof}
Let
\[
\calS:=\{h\le g\},
\qquad
\calC:=\calX\setminus\calS,
\]
and let $V$ be the value of the hitting rule $\tau_\lambda(\calS)$. By the
choice of $\calS$,
\[
\max\{g,h\}=1_\calS g+1_\calC h.
\]
The subsolution inequality and the hitting-policy value equation therefore give
\begin{align*}
h
&\le R_{r+\lambda}f
   +\lambda R_{r+\lambda}(1_\calS g+1_\calC h),\\
V
&= R_{r+\lambda}f
   +\lambda R_{r+\lambda}(1_\calS g+1_\calC V).
\end{align*}
Subtracting yields
\[
h-V\le \lambda R_{r+\lambda}\bigl(1_\calC(h-V)\bigr).
\]
Since the resolvent is positive and $(R_{r+\lambda}k)^+\le R_{r+\lambda}k^+$,
\[
0\le (h-V)^+
\le \lambda R_{r+\lambda}\bigl(1_\calC(h-V)^+\bigr)
\le \lambda R_{r+\lambda}(h-V)^+.
\]
Because $h,V\in\calH_r$, the positive part of their difference belongs to
$\calH_r$. The null property in Lemma~\ref{lem:null-property} therefore gives
$(h-V)^+=0$. Hence $h\le V$ pointwise.
\end{proof}

\subsection{Proof details for Theorem~\ref{thm:optimal-poisson-stopping}}
\label{app:proof:thm:optimal-poisson-stopping}

\begin{proof}
By Proposition~\ref{prop:post-fixed-point-existence}, there is a unique POST
fixed point $V^{\mathrm{P}}\in\calH_r$. Proposition~\ref{prop:post-fixed-point-upper-bound}
shows that $V^{\mathrm{P}}$ dominates every Poisson stopping value.

Apply Proposition~\ref{prop:post-policy-improvement} with $h=V^{\mathrm{P}}$. Since
$V^{\mathrm{P}}=P_\lambda(V^{\mathrm{P}})$, it gives a Poisson hitting value $V'$ for
\[
\calS^{\mathrm{P}}:=\{x\in\calX:V^{\mathrm{P}}(x)\le g(x)\}
\]
such that $V^{\mathrm{P}}\le V'$. But $V'$ is itself a Poisson stopping value, so
Proposition~\ref{prop:post-fixed-point-upper-bound} also gives
$V'\le V^{\mathrm{P}}$. Hence $V'=V^{\mathrm{P}}$.

Thus the fixed point is attained by the Poisson hitting rule
$\tau_\lambda(\calS^{\mathrm{P}})$ and dominates every admissible Poisson stopping
rule. Taking the supremum over the full history-dependent and randomized
class gives
\[
\sV_\lambda=V^{\mathrm{P}}=V_{\tau_\lambda(\calS^{\mathrm{P}})}.
\]
Finally, substituting $V^{\mathrm{P}}=\sV_\lambda$ in the definition of
$\calS^{\mathrm{P}}$ gives the stated stopping set.
\end{proof}

\section{Proofs for Section~\ref{sec:poisson-intensity-limit}: Poisson optimal stopping in the high-intensity limit}\label{app:proofs-limit}

\subsection{Proof details for Lemma~\ref{lem:lsc-poisson-lsc}}
\label{app:proof:lem:lsc-poisson-lsc}

\begin{proof}
Fix $x\in\calX$. Since $h$ is bounded below, choose a constant $c$
such that $h+c\ge0$. Because $X$ has infinite lifetime, $Q_t1=1$ and hence
$\nu R_\nu1=1$; therefore the Poisson-lsc inequality is invariant under
addition of constants. Replacing $h$ by $h+c$, we may thus assume $h\ge0$.

The small-time condition~\eqref{eq:small-time} is invariant under the same constant shift, and therefore continues to hold for the shifted function:
\[
    h(x)\le \liminf_{t\downarrow0} h(X_t)
    \qquad \mathbb P^x\text{-a.s.}
\]
For an ordinarily lower semicontinuous $h$, this condition follows from
right-continuity of $X$, since $X_t\to x$ almost surely as $t\downarrow0$.

Taking expectations and then applying Fatou's lemma, using $h(X_t)\ge0$,
gives
\[
    h(x)
    \le \EE^x\!\left[\liminf_{t\downarrow0}h(X_t)\right]
    \le \liminf_{t\downarrow0}\EE^x h(X_t).
\]
For $\nu>0$, using the definition of the resolvent $R_\nu$ and then the change of variables
$s=\nu t$,
\[
    \nu R_\nu h(x)
    =\nu\int_0^\infty \ee^{-\nu t}\EE^x h(X_t)\,\dd t
    =\int_0^\infty \ee^{-s}\EE^x h(X_{s/\nu})\,\dd s.
\]
For each fixed $s>0$, we have $s/\nu\downarrow0$ as
$\nu\uparrow\infty$, and hence
\[
    h(x)\le
    \liminf_{\nu\uparrow\infty}
    \EE^x h(X_{s/\nu}).
\]
Since the integrand is nonnegative, Fatou's lemma gives
\begin{align*}
\liminf_{\nu\uparrow\infty}\nu R_\nu h(x)
&=
\liminf_{\nu\uparrow\infty}
\int_0^\infty
\ee^{-s}\EE^x h(X_{s/\nu})\,\dd s\\
&\ge
\int_0^\infty
\ee^{-s}
\liminf_{\nu\uparrow\infty}
\EE^x h(X_{s/\nu})\,\dd s\\
&\ge
h(x)\int_0^\infty \ee^{-s}\,\dd s
=h(x).
\end{align*}
Since $x\in\calX$ was arbitrary, $h$ is Poisson lsc. In fact, the argument gives the
stronger estimate $h\le\liminf_{\nu\uparrow\infty}\nu R_\nu h$, whereas
Definition~\ref{def:poisson-lsc} requires only the corresponding $\limsup$
inequality. The same holds for the shifted resolvent: with $\nu=r+\mu$,
\[
    \mu R_{r+\mu}h
    =\frac{\nu-r}{\nu}\,\nu R_\nu h,
\]
and since $(\nu-r)/\nu\to1$ and $\nu R_\nu h$ is bounded below, we obtain
$h\le\liminf_{\mu\uparrow\infty}\mu R_{r+\mu}h$ for the original $h$ as well.
\end{proof}

\subsection{Proof details for Lemma~\ref{lem:poisson-value-monotonicity}}
\label{app:proof:lem:poisson-value-monotonicity}

\begin{proof}
Fix $0<\lambda\le\mu$ and write $V_\lambda:=\sV_\lambda$. We show directly that $V_\lambda\le P_\mu(V_\lambda)$. Since
\[
V_\lambda=R_{r+\lambda}\big(\lambda\max\{g,V_\lambda\}+f\big),
\]
the resolvent equation gives
\begin{align*}
V_\lambda
&=
\left[R_{r+\mu}+(\mu-\lambda)R_{r+\lambda}R_{r+\mu}\right]
\big(\lambda\max\{g,V_\lambda\}+f\big)\\
&=R_{r+\mu}\big(\lambda\max\{g,V_\lambda\}+f\big)
 +(\mu-\lambda)R_{r+\mu}V_\lambda,
\end{align*}
where the second equality uses commutativity of resolvents and the fixed-point identity for $V_\lambda$. Therefore
\begin{align*}
P_\mu(V_\lambda)-V_\lambda
&=R_{r+\mu}\big(\mu\max\{g,V_\lambda\}+f\big)
 -R_{r+\mu}\big(\lambda\max\{g,V_\lambda\}+f\big)
 -(\mu-\lambda)R_{r+\mu}V_\lambda\\
&=(\mu-\lambda)R_{r+\mu}\left(\max\{g,V_\lambda\}-V_\lambda\right)
=(\mu-\lambda)R_{r+\mu}(g-V_\lambda)^+\ge0.
\end{align*}
Thus $V_\lambda\le P_\mu(V_\lambda)$. By Proposition~\ref{prop:post-policy-improvement}, the function $V_\lambda$ lies below a Poisson hitting value for rate $\mu$, and by Proposition~\ref{prop:post-fixed-point-upper-bound} that hitting value is bounded above by the unique rate-$\mu$ fixed point $\sV_\mu$. Hence $\sV_\lambda=V_\lambda\le\sV_\mu$.
\end{proof}

\subsection{Proof details for Proposition~\ref{prop:r-supermediancy}}\label{app:proof:prop:r-supermediancy}

\begin{proof}
\emph{Part 1.} First, $\sV_\lambda\ge R_r f$ because never stopping is admissible. More technically, $R_r f$ is a POST subsolution (Remark~\ref{rem:post-algorithm}), so it is dominated by $\sV_\lambda$ (Proposition~\ref{prop:post-sandwich-fixed-point}). Hence $\sV_\lambda-R_r f$ is nonnegative. Since $\sV_\lambda,R_rf\in\calH_r$, their difference $\sV_\lambda-R_r f$ belongs to $\calH_r$, and Lemma~\ref{lem:hr-embedding-resolvent} gives $\sV_\lambda-R_rf\in\calL^1_{r+\mu}$ for every $\mu>0$.

Fix $\mu>0$ and assume first that $\mu\ne\lambda$. Taking $h=\lambda\max\{g,\sV_\lambda\}+f$ and using $\sV_\lambda=R_{r+\lambda}h$, we have
\begin{align*}
\sV_\lambda
-R_{r+\mu}(\lambda\max\{g,\sV_\lambda\}+f)
&=(R_{r+\lambda}-R_{r+\mu})h \\
&=(\mu-\lambda)R_{r+\mu}R_{r+\lambda}h \\
&=(\mu-\lambda)R_{r+\mu}\sV_\lambda,
\end{align*}
where the second equality uses the resolvent equation~\eqref{eq:resolvent-equation}.
Subtracting $R_r f$ from both sides and rearranging gives
\[
\sV_\lambda-R_r f
=\mu R_{r+\mu}\sV_\lambda
+R_{r+\mu}\bigl(\lambda(g-\sV_\lambda)^+\bigr)
+(R_{r+\mu}-R_r)f.
\]
Using the resolvent equation again, we have
$(R_{r+\mu}-R_r)f=-\mu R_{r+\mu}R_r f$,
and therefore
\begin{equation}
\label{eq:supermedian-potential-aux}
\sV_\lambda-R_r f
=\mu R_{r+\mu}(\sV_\lambda-R_r f)
+R_{r+\mu}\bigl(\lambda(g-\sV_\lambda)^+\bigr),
\end{equation}
which, by the nonnegativity of $\lambda(g-\sV_\lambda)^+$, implies the supermedian inequality
\[
\sV_\lambda-R_r f
\geq \mu R_{r+\mu}(\sV_\lambda-R_r f), \qquad \mu\neq \lambda.
\]

So far we excluded the case $\mu=\lambda$.
In this case, the same identity~\eqref{eq:supermedian-potential-aux}
follows directly from the fixed-point equation
$\sV_\lambda=R_{r+\lambda}
(\lambda\max\{g,\sV_\lambda\}+f)$.
Indeed, subtracting $R_rf$ from both sides,
using the resolvent equation
$R_{r+\lambda}f-R_rf=-\lambda R_{r+\lambda}R_rf$
and writing
$\max\{g,\sV_\lambda\}
=\sV_\lambda+(g-\sV_\lambda)^+$
gives
\[
\sV_\lambda-R_rf
=\lambda R_{r+\lambda}(\sV_\lambda-R_rf)
+R_{r+\lambda}\bigl(\lambda(g-\sV_\lambda)^+\bigr),
\]
which is precisely~\eqref{eq:supermedian-potential-aux}
for $\mu=\lambda$.
Hence the supermedian inequality holds for all $\mu>0$.

Next, we let $\mu\downarrow0$ in~\eqref{eq:supermedian-potential-aux}
and show by dominated and monotone convergence that this yields
the following potential representation:
\[
\sV_\lambda-R_rf
= R_r\bigl(\lambda(g-\sV_\lambda)^+\bigr).
\]
To this end, we establish the two limits
\[
\mu R_{r+\mu}(\sV_\lambda-R_r f)\to 0,
\qquad \text{and}\qquad
R_{r+\mu}\bigl(\lambda(g-\sV_\lambda)^+\bigr)
\to R_r\bigl(\lambda(g-\sV_\lambda)^+\bigr),
\]
using dominated convergence in the first limit, and monotone convergence in the second limit, which is initially understood in the extended sense, allowing the value $+\infty$.

To show the first limit, put
$\widehat{\sV}_\lambda:=\sV_\lambda-R_rf$ and,
for fixed $x$,
$a_x(t):=\ee^{-rt}\EE^x\widehat{\sV}_\lambda(X_t)$.
Since $\widehat{\sV}_\lambda\in\calH_r$,
the function $a_x$ is bounded and
$a_x(t)\to0$ as $t\to\infty$.
Hence dominated convergence gives
\[
\begin{aligned}
\mu R_{r+\mu}\widehat{\sV}_\lambda(x)
&=\mu\int_0^\infty \ee^{-(r+\mu)t}
\EE^x\widehat{\sV}_\lambda(X_t)\,\dd t\\
&=\mu\int_0^\infty \ee^{-\mu t}a_x(t)\,\dd t\\
&=\int_0^\infty \ee^{-s}a_x(s/\mu)\,\dd s
\to0,
\end{aligned}
\]
where the last equality follows from a change of variables, and dominated convergence applies as $a_x(s/\mu)\to0$ for every $s>0$, while
$|a_x(s/\mu)|$ is bounded uniformly in $\mu>0$. 

To show the second limit, note that $\lambda(g-\sV_\lambda)^+$ is nonnegative,
so monotone convergence as $\mu\downarrow 0$ gives
\[
R_{r+\mu}\bigl(\lambda(g-\sV_\lambda)^+\bigr)
\uparrow \lambda R_r((g-\sV_\lambda)^+).
\]
Using both limits in~\eqref{eq:supermedian-potential-aux}
yields the claimed potential representation.
Since $\widehat{\sV}_\lambda\in\calH_r$ is finite everywhere,
the potential representation also implies that
$(g-\sV_\lambda)^+\in\calL_r^1$. 

\emph{Part 2.} The monotone limit $\sW$ also satisfies $\sW\ge R_r f$, and hence $\sW-R_r f$ is nonnegative. To show that $\sW-R_r f$ satisfies the $r$-supermedian inequality in the extended sense, observe that
\[
\sW-R_r f
=\lim_{\lambda\uparrow\infty}[\sV_\lambda-R_r f]
\ge\lim_{\lambda\uparrow\infty}
[\mu R_{r+\mu}(\sV_\lambda-R_r f)]
=\mu R_{r+\mu}(\sW-R_r f),
\quad \forall\mu>0,
\]
where the inequality follows from $r$-supermediancy of $\sV_\lambda-R_r f$, and the final equality from monotone convergence.
\end{proof}

\subsection{Proof details for Proposition~\ref{prop:limiting-value-dominates-reward}}\label{app:proof:prop:limiting-value-dominates-reward}

\begin{proof}
Fix $x\in\calX$, $\lambda>0$ and $M\ge0$. Since $\sV_\lambda\le\sW$, we
have $(g-\sW)^+\le(g-\sV_\lambda)^+$, where $(g-\sW)^+=0$ on
$\{\sW=\infty\}$. Since $g\le M+(g-M)^+$, every Poisson stopping value for the
rewards $(f,g)$ is at most $M$ plus the corresponding value for
$(f,(g-M)^+)$, which Lemma~\ref{lem:poisson-value-boundedness} bounds by
$R_r\bigl(\lambda(g-M)^++|f|\bigr)$. Hence
$\sV_\lambda\le M+\lambda R_r(g-M)^++R_r|f|$, and
Proposition~\ref{prop:r-supermediancy} gives
\[
0\le R_r(g-\sW)^+(x)
\le R_r(g-\sV_\lambda)^+(x)
=\frac{\sV_\lambda(x)-R_rf(x)}{\lambda}
\le\frac{M+2R_r|f|(x)}{\lambda}+R_r(g-M)^+(x).
\]
Let first $\lambda\uparrow\infty$ and then $M\uparrow\infty$. Since
$(g-M)^+\downarrow0$, $(g-M)^+\le g^+$ and $R_rg^+(x)<\infty$, dominated
convergence gives $R_r(g-\sW)^+(x)=0$. As $x$ was arbitrary, we have $R_r(g-\sW)^+=0$ and Lemma~\ref{lem:resolvent-null} gives $\sW\ge g$ \Rae
\end{proof}

\subsection{Proof details for Proposition~\ref{prop:limiting-value-pointwise-dominates-reward}}\label{app:proof:prop:limiting-value-pointwise-dominates-reward}

\begin{proof}
The Poisson hitting rule with stopping set $\calS=\calX$ has value
$h_\lambda:=R_{r+\lambda}(\lambda g+f)$, so $h_\lambda\le \sV_\lambda$. Consequently,
\begin{align*}
(g-\sV_\lambda)^+
&\le (g-h_\lambda)^+
= (g-R_{r+\lambda}(\lambda g+f))^+ \\
&= (g-(r+\lambda)R_{r+\lambda}g+R_{r+\lambda}(rg-f))^+ \\
&\le (g-(r+\lambda)R_{r+\lambda}g)^+ + R_{r+\lambda}(r|g|+|f|).
\end{align*}
Since $\sV_\lambda\uparrow \sW$, the left-hand side decreases pointwise to $(g-\sW)^+$. Also, because $f,g\in\calL_r^1$, the function $r|g|+|f|$ lies in $\calL_r^1$, so
\[
R_{r+\lambda}(r|g|+|f|)(x)\to 0
\qquad\text{as }\lambda\uparrow\infty
\]
for each $x$. Taking $\liminf_{\lambda\uparrow\infty}$ in the previous display therefore gives
\[
(g-\sW)^+
\le
\liminf_{\lambda\uparrow\infty}(g-(r+\lambda)R_{r+\lambda}g)^+.
\]
Now set $\mu=r+\lambda$. Because the map $y\mapsto (g-y)^+$ is continuous and nonincreasing,
\[
\liminf_{\lambda\uparrow\infty}(g-(r+\lambda)R_{r+\lambda}g)^+
=
\bigl(g-\limsup_{\mu\uparrow\infty}\mu R_\mu g\bigr)^+.
\]
By the assumed Poisson lower semicontinuity of $g$,
\[
g\le \limsup_{\mu\uparrow\infty}\mu R_\mu g,
\]
so the right-hand side is $0$. Hence $(g-\sW)^+=0$, which is equivalent to $\sW\ge g$.
\end{proof}

\subsection{Proof details for Lemma~\ref{lem:common-supersolutions}}\label{app:proof:lem:common-supersolutions}

\begin{proof}
Fix $h\in\calH_r$ and write $\widehat h:=h-R_rf$.
Lemma~\ref{lem:resolvent-maps-lr-to-hr} gives $R_rf\in\calH_r$, so
$\widehat h\in\calH_r$, and Lemma~\ref{lem:hr-embedding-resolvent} gives
$\widehat h\in\calL^1_{r+\mu}$ for every $\mu>0$. Also
$(g-h)^+\le|g|+|h|$, which lies in $\calL^1_{r+\mu}$. Fix $\mu>0$. The
resolvent equation~\eqref{eq:resolvent-equation-special} gives
$R_{r+\mu}(\mu h+f)=R_rf+\mu R_{r+\mu}\widehat h$, and since
$\max\{g,h\}=h+(g-h)^+$,
\begin{equation}\label{eq:post-decomposed}
h-P_\mu(h)=\bigl(\widehat h-\mu R_{r+\mu}\widehat h\bigr)-\mu R_{r+\mu}(g-h)^+.
\end{equation}
The majorization and supermediancy requirements defining
$\MP(f,g)$ concern the two terms on the right:
$r$-supermediancy of $\widehat h$ makes the first term nonnegative, and, by
Lemma~\ref{lem:resolvent-null}, $h\ge g$ \Rae makes the second term vanish.

\emph{Only if.} If $h\in\MP(f,g)$, the first term in~\eqref{eq:post-decomposed}
is nonnegative and the second vanishes, so $P_\mu(h)\le h$. As $\mu>0$ was
arbitrary, $h$ is a POST supersolution at every rate.

\emph{If.} Suppose that $P_\mu(h)\le h$ for every $\mu>0$. We verify the supermediancy and majorization requirements
in turn. First, we need to show that $\widehat h$ is
$r$-supermedian. Since $h-P_\mu(h)\ge0$ and
$\mu R_{r+\mu}(g-h)^+\ge0$,
equation~\eqref{eq:post-decomposed} implies
\[
\widehat h-\mu R_{r+\mu}\widehat h\ge0
\]
for every $\mu>0$. Fix $\mu>0$. Positivity of the resolvent and induction give
$\widehat h\ge(\mu R_{r+\mu})^n\widehat h$ for every $n\in\NN$, and part~1 of
Lemma~\ref{lem:null-property} shows that the right-hand side tends to zero
pointwise. Hence $\widehat h\ge0$, and $\widehat h$ is $r$-supermedian.

Second, we need to show that $h\ge g$ \Rae This does not follow from~\eqref{eq:post-decomposed}
directly. However, by Theorem~\ref{thm:optimal-poisson-stopping}, $\sV_\mu$ is the unique POST
fixed point in $\calH_r$. Hence $\sV_\mu$ is a subsolution; since $h$ is a supersolution, Proposition~\ref{prop:post-sandwich-fixed-point} and uniqueness give $\sV_\mu\le h$. Letting $\mu\uparrow\infty$ gives $\sW\le h$. Because $h$ dominates $\sW$ pointwise, and $\sW$ dominates $g$ in the \Rae \ sense, $h$ must also dominate $g$ in the \Rae sense. More technically, $\{g>h\}\subseteq\{g>\sW\}$, where $\{g>\sW\}$ is resolvent-null by
Proposition~\ref{prop:limiting-value-dominates-reward}. A subset of a resolvent-null set is also resolvent-null. In sum, $h\in\MP(f,g)$.
\end{proof}

\subsection{Proof details for Theorem~\ref{thm:poisson-dynkin-characterization}}\label{app:proof:thm:poisson-dynkin-characterization}

\begin{proof}
By monotonicity in $\lambda$, we have
$\sW=\sup_{n\ge1}\sV_n$, so $\sW$ is Borel measurable.
Proposition~\ref{prop:r-supermediancy} gives nonnegativity and the
extended supermedian inequality for $\sW-R_rf$, while
Proposition~\ref{prop:limiting-value-dominates-reward} gives
$\sW\ge g$ \Rae Together, this means $\sW\in\MP(f,g)$.

To show minimality of $\sW$ in the class $\MP(f,g)$, we will consider any other function $h$ satisfying the requirements of $\MP(f,g)$ and show that these imply $h\geq \sW$. To this end, fix $\lambda>0$ and let $h\in\MP(f,g)$. Then $h\ge R_rf$, so
\[
0\le(\sV_\lambda-h)^+\le\sV_\lambda-R_rf,
\]
where $(\sV_\lambda-h)^+=0$ wherever $h=+\infty$.
Since $\sV_\lambda-R_rf\in\calH_r$, the displayed
inequality implies that $(\sV_\lambda-h)^+\in\calH_r$ even when $h\notin \calH_r$.
Moreover, since $h\ge g$ \Rae, we have
\[
\begin{aligned}
\max\{g-R_rf,\sV_\lambda-R_rf\}
&\le\max\{h-R_rf,\sV_\lambda-R_rf\}\\
&=h-R_rf+(\sV_\lambda-h)^+
\qquad \Rae
\end{aligned}
\]

Next, we take the fixed-point equation for $\sV_\lambda$ and use this {\Rae} inequality together with the resolvent identity
$R_{r+\lambda}f-R_rf=-\lambda R_{r+\lambda}R_rf$ to yield
\[
\begin{aligned}
\sV_\lambda-R_rf
&=\lambda R_{r+\lambda}\max\{g,\sV_\lambda\}
  +(R_{r+\lambda}f-R_rf)\\
&=\lambda R_{r+\lambda}\max\{g,\sV_\lambda\}
  -\lambda R_{r+\lambda}R_rf\\
  &=\lambda R_{r+\lambda}(\max\{g,\sV_\lambda\}
  -R_rf)\\
  &=\lambda R_{r+\lambda}
  \max\{g-R_rf,\sV_\lambda-R_rf\}\\
&\le\lambda R_{r+\lambda}
  \bigl(h-R_rf+(\sV_\lambda-h)^+\bigr)\\
&=\lambda R_{r+\lambda}(h-R_rf)
  +\lambda R_{r+\lambda}(\sV_\lambda-h)^+\\
&\le h-R_rf
  +\lambda R_{r+\lambda}(\sV_\lambda-h)^+.
\end{aligned}
\]
The first inequality follows from the preceding \Rae inequality
and Lemma~\ref{lem:resolvent-null}, and the second from the
extended $r$-supermediancy of $h-R_rf$, since $h\in\MP(f,g)$.
The resolvents of nonnegative functions are understood in the
extended sense.

Wherever $h$ is finite, adding $R_rf$ to both sides and subtracting $h$ gives
\[
\sV_\lambda-h
\le\lambda R_{r+\lambda}(\sV_\lambda-h)^+.
\]
Since the right-hand side is nonnegative, taking
positive parts yields
\[
(\sV_\lambda-h)^+
\le\lambda R_{r+\lambda}(\sV_\lambda-h)^+.
\]
The inequality also holds wherever $h=+\infty$,
since the left-hand side is then zero. Since $(\sV_\lambda-h)^+\in\calH_r$, the null property
(Lemma~\ref{lem:null-property}) implies
$(\sV_\lambda-h)^+=0$.
Thus $\sV_\lambda\le h$ for every $\lambda>0$. Letting
$\lambda\uparrow\infty$ yields the desired conclusion: $\lim_{\lambda\to \infty}\sV_\lambda=\sW\le h$. In sum, every $h\in \MP(f,g)$ dominates $\sW$ pointwise.
\end{proof}

\subsection{Proof details for Corollary~\ref{cor:sufficient-majorant-condition}}\label{app:proof:cor:sufficient-majorant-condition}

\begin{proof}
We will show that $h := R_r \max\{\phi, f\}$ lies in $\MP(f,g)\cap\calH_r$.
Then Proposition~\ref{prop:limiting-value-pointwise-dominates-reward} gives $\sW\ge g$, and Proposition~\ref{prop:limiting-value-boundedness} gives $\sW\in\calH_r$.
Note that $h \in \calH_r$ because $\max\{\phi, f\} \in \calL^1_r$.
Also $h \ge g$ pointwise, and in particular \Rae, since $R_r \max\{\phi, f\} \ge \max\{R_r \phi, R_r f\} \ge \max\{g, R_r f\} \ge g$.
To show $r$-supermediancy, note that $h-R_r f=R_r((\phi-f)^+)\ge0$. Lemma~\ref{lem:resolvent-maps-lr-to-hr} puts this difference in $\calH_r$, and Lemma~\ref{lem:hr-embedding-resolvent} gives membership in $\calL^1_{r+\mu}$ for every $\mu>0$. The resolvent equation then gives
\begin{align*}
\mu R_{r+\mu}R_r\big((\phi-f)^+\big)
&= (R_r-R_{r+\mu})\big((\phi-f)^+\big)
\le R_r\big((\phi-f)^+\big),
\end{align*}
where the last inequality follows because $R_{r+\mu}$ is nonnegative.
That is, $h - R_r f$ is $r$-supermedian, and $h \in \MP(f,g)\cap\calH_r$.
\end{proof}

\section{Proofs for Section~\ref{sec:classical-relation}: Relation with classical\texorpdfstring{\newline}{ }optimal stopping}\label{app:proofs-classical}

\subsection{Proof details for Proposition~\ref{prop:classical-reduction}}\label{app:proof:prop:classical-reduction}

\begin{proof} Nonnegativity of the three hatted values follows directly from~\eqref{eq:reduced-values}, because all three are optimal stopping values for a nonnegative stopping gain, $\widehat{g}\geq 0$.

To prove the three equalities, first set $\widetilde g:=g-R_rf$.
Since $f\in\calL_r^1$, the random variable
$\int_0^\infty\ee^{-rt}|f(X_t)|\,\dd t$ is $\PP^x$-integrable. Splitting
the integral at $\tau$ and applying the strong Markov property on
$\{\tau<\infty\}$ therefore gives, for every stopping time $\tau$,
\[
R_rf(x)=\EE^x\left[\int_0^\tau \ee^{-rt}f(X_t)\,\dd t
+\ee^{-r\tau}R_rf(X_\tau)1_{\{\tau<\infty\}}\right],
\]
with both terms inside the expectation integrable; indeed, the same identity
for $|f|$ gives
$\EE^x[\ee^{-r\tau}R_r|f|(X_\tau)1_{\{\tau<\infty\}}]\le R_r|f|(x)<\infty$.
The identity holds equally for $\tau\in\calT_\lambda$, because the Poisson
process and the auxiliary randomization are independent of $X$. Let the superscripts on the values indicate the running and terminal payoffs. Hence,
\[
\sJ^{f,g}(x)=R_rf(x)+\sJ^{0,\widetilde g}(x),
\qquad
\sV_\lambda^{f,g}(x)=R_rf(x)+\sV_\lambda^{0,\widetilde g}(x).
\]
Since never stopping is allowed, the value with terminal reward $\widetilde g$ is the same as the value with terminal reward $\widetilde g^+$. Indeed, given an admissible stopping time $\tau$, define
\[
\widehat\tau:=\tau 1_{\{\tau<\infty,\,\widetilde g(X_\tau)\ge0\}}
+\infty 1_{\{\tau=\infty\}\cup\{\tau<\infty,\,\widetilde g(X_\tau)<0\}}.
\]
The new policy $\widehat\tau$ is admissible whenever the original policy $\tau$ is admissible. Moreover, it removes negative terminal payoffs. In fact, the terminal payoff of $\widehat\tau$ under $\widetilde g$ equals that of $\tau$ under $\widetilde g^+$, pathwise. The running gain is integrable, and, on the event
$\{\widehat\tau<\infty\}$, we have
$g(X_{\widehat\tau})\ge R_rf(X_{\widehat\tau})\ge-R_r|f|(X_{\widehat\tau})$. Hence the discounted expectation of the right-hand side is finite by the bound above. This proves the identities for $\sJ$ and $\sV_\lambda$. Letting $\lambda\uparrow\infty$ in the latter gives the identity for $\sW$; in particular, the limit defining $\widehat{\sW}$ in~\eqref{eq:reduced-values} exists.

Finally, we prove the integrability claim. Set $\widehat g:=\widetilde g^+=(g-R_rf)^+$. 
Let $\mu>0$ be arbitrary. Lemma~\ref{lem:resolvent-maps-lr-to-hr}
gives $R_rf\in\calH_r$, and Lemma~\ref{lem:hr-embedding-resolvent}
therefore gives $R_rf\in\calL_{r+\mu}^1$. Since
$g\in\calL_r^1\subseteq\calL_{r+\mu}^1$ and
$\widehat g\le |g|+|R_rf|$, it follows that
$\widehat g\in\calL_{r+\mu}^1$.
\end{proof}

\subsection{Proof details for Lemma~\ref{lem:reduced-post-fixed-point}}
\label{app:proof:lem:reduced-post-fixed-point}

\begin{proof}
By Proposition~\ref{prop:classical-reduction},
$\widehat{\sV}_\lambda=\sV_\lambda-R_rf$.
This is nonnegative because $\widehat g\ge0$, so every
reduced stopping payoff is nonnegative.
Further, $\sV_\lambda,R_rf\in\calH_r$ implies
$\widehat{\sV}_\lambda\in\calH_r$, as used below.
Taking the POST fixed-point
equation $\sV_\lambda=R_{r+\lambda}(\lambda\max\{g,\sV_\lambda\}+f)$, subtracting $R_r f$ from both sides, and using the resolvent identity
$R_{r+\lambda}f-R_rf=-\lambda R_{r+\lambda}R_rf$, we obtain
\[
\begin{aligned}
\widehat{\sV}_\lambda
&=\sV_\lambda-R_rf\\
&=\lambda R_{r+\lambda}\max\{g,\sV_\lambda\}
  +(R_{r+\lambda}f-R_rf)\\
&=\lambda R_{r+\lambda}\max\{g,\sV_\lambda\}
  -\lambda R_{r+\lambda}R_rf\\
&=\lambda R_{r+\lambda}
  \max\{g-R_rf,\sV_\lambda-R_r f\}\\
&=\lambda R_{r+\lambda}
  \max\{(g-R_rf)^+,\widehat{\sV}_\lambda\}.
\end{aligned}
\]
In the last line, we replaced $g-R_rf$ by its positive
part $(g-R_rf)^+=\widehat g$, which is permissible
because the second argument of the maximum,
$\widehat{\sV}_\lambda$, is nonnegative.
Hence $\widehat{\sV}_\lambda\in\calH_r$
satisfies the desired fixed-point equation. 

To show uniqueness, note that for any two fixed points
$h_1,h_2\in\calH_r$,
\[
|h_1-h_2|\le\lambda R_{r+\lambda}|h_1-h_2|.
\]
Uniqueness in $\calH_r$ therefore follows from the
null property (Lemma~\ref{lem:null-property}).
This argument does not require
$\widehat g\in\calL_r^1$. Rather, for each fixed $\lambda>0$,
the right-hand side of the reduced fixed-point
equation is well-defined for every $h\in\calH_r$,
because $\widehat g\in\calL_{r+\mu}^1$ for all $\mu>0$
implies, in particular, that
$\widehat g\in\calL_{r+\lambda}^1$.
\end{proof}

\subsection{Proof details for Lemma~\ref{lem:excessive-stopping-domination}}
\label{app:proof:lem:excessive-stopping-domination}

\begin{proof}
Fix $x\in\calX$ and let us work under $\PP^x$. Set
\[
    M_t:=\ee^{-rt}h(X_t),\qquad t\ge0.
\]
First, we show that $(M_t)_{t\ge0}$ is a nonnegative supermartingale. For
$0\le s\le t$, the Markov property gives, 
\[
    \EE^x[M_t\mid\calF_s]
    =
    \ee^{-rt}Q_{t-s}h(X_s)
    =
    \ee^{-rs}
    \bigl[\ee^{-r(t-s)}Q_{t-s}h\bigr](X_s),\qquad \PP^x\text{-a.s.}
\]
Because $h$ is $r$-excessive by assumption,
\[
    \ee^{-r(t-s)}Q_{t-s}h(y)\le h(y)
    \qquad\text{for every }y\in\calX.
\]
Next, we evaluate this inequality at $y=X_s$, yielding
\[
    \EE^x[M_t\mid\calF_s]
    \le
    \ee^{-rs}h(X_s)
    =
    M_s,
    \qquad \PP^x\text{-a.s.}
\]
Hence the process $(M_t)_{t\ge0}$ is a nonnegative supermartingale. As $X$ is a Hunt process and $h$ is $r$-excessive, it follows that $t\mapsto h(X_t)$ is
$\PP^x$-a.s.\ right-continuous; see
\cite[Thm.~II(2.12)]{blumenthal2007markov}. In sum, we have established that $M$ is a right-continuous
supermartingale. As such, optional sampling applies to bounded stopping times.

Let us denote $\tau_n:=\tau\wedge n$. Since $\tau_n$ is bounded, optional sampling yields
\[
    \EE^x[M_{\tau_n}]
    \le
    \EE^x[M_0]
    =
    h(x).
\]
On the event $\{\tau<\infty\}$, it holds that $\tau_n=\tau$ for all sufficiently large $n$.
As $M_{\tau_n}\ge0$, we therefore obtain the pointwise inequality
\[
    \ee^{-r\tau}h(X_\tau)1_{\{\tau<\infty\}}
    \le
    \liminf_{n\to\infty}M_{\tau_n}.
\]
Finally, we take expectations and apply Fatou's lemma, which gives
\[
    \EE^x\!\left[
        \ee^{-r\tau}h(X_\tau)1_{\{\tau<\infty\}}
    \right]
    \le
    \liminf_{n\to\infty}\EE^x[M_{\tau_n}].
\]
Because this holds for every $n$, we get
\[
    \liminf_{n\to\infty}\EE^x[M_{\tau_n}]
    \le h(x).
\]
Thus we conclude
\[
    \EE^x\!\left[
        \ee^{-r\tau}h(X_\tau)1_{\{\tau<\infty\}}
    \right]
    \le h(x).
\]
\end{proof}

\subsection{Proof details for Proposition~\ref{prop:poisson-potential-excessiveness}}
\label{app:proof:prop:poisson-potential-excessiveness}

\begin{proof}
By Propositions~\ref{prop:classical-reduction} and~\ref{prop:r-supermediancy},
$\widehat{\sV}_\lambda=\sV_\lambda-R_rf=R_r\pi_\lambda$ with
$\pi_\lambda:=\lambda(g-\sV_\lambda)^+$ and
$\pi_\lambda\in\calL_r^1$. Equivalently,
\[
\sV_\lambda=R_r\bigl(f+\lambda(g-\sV_\lambda)^+\bigr).
\]

It remains to prove excessiveness. We already know that
$\widehat{\sV}_\lambda\ge0$. For every $x\in\calX$ and $t>0$, the potential
representation, the Markov property, and Tonelli's theorem give
\[
    \ee^{-rt}\EE^x\widehat{\sV}_\lambda(X_t)
    =
    \EE^x\left[
        \int_t^\infty \ee^{-rs}\pi_\lambda(X_s)\,\dd s
    \right]
    \le
    \EE^x\left[
        \int_0^\infty \ee^{-rs}\pi_\lambda(X_s)\,\dd s
    \right]
    =
    \widehat{\sV}_\lambda(x).
\]
This is the first condition in Definition~\ref{def:r-excessive}. As
$t\downarrow0$, monotone convergence gives
\[
    \ee^{-rt}\EE^x\widehat{\sV}_\lambda(X_t)
    \longrightarrow
    \EE^x\left[
        \int_0^\infty \ee^{-rs}\pi_\lambda(X_s)\,\dd s
    \right]
    =
    \widehat{\sV}_\lambda(x),
\]
which is the second condition. Hence $\widehat{\sV}_\lambda$ is
$r$-excessive.
\end{proof}

\subsection{Proof details for Lemma~\ref{lem:limiting-value-stopping-domination}}
\label{app:proof:lem:limiting-value-stopping-domination}

\begin{proof}
By Proposition~\ref{prop:poisson-potential-excessiveness},
$\widehat{\sV}_\lambda$ is $r$-excessive for every $\lambda>0$.
Hence Lemma~\ref{lem:excessive-stopping-domination} gives,
for every $\tau\in\calT$,
\[
\EE^x\left[
    \ee^{-r\tau}\widehat{\sV}_\lambda(X_\tau)
    1_{\{\tau<\infty\}}
\right]
\le\widehat{\sV}_\lambda(x).
\]
Since $0\le\widehat{\sV}_\lambda\uparrow\widehat{\sW}$,
letting $\lambda\uparrow\infty$ and applying monotone
convergence gives
\[
\EE^x\left[
    \ee^{-r\tau}\widehat{\sW}(X_\tau)
    1_{\{\tau<\infty\}}
\right]
\le\widehat{\sW}(x).
\]

It remains to establish $r$-excessiveness in the extended
sense. Taking $\tau=t$ in the preceding inequality gives
\[
\ee^{-rt}\EE^x\widehat{\sW}(X_t)
\le\widehat{\sW}(x).
\]
Moreover, since $\widehat{\sW}\ge\widehat{\sV}_\lambda$
and $\widehat{\sV}_\lambda$ is $r$-excessive, we have
\[
\begin{aligned}
\liminf_{t\downarrow0}
\ee^{-rt}\EE^x\widehat{\sW}(X_t)
&\ge
\lim_{t\downarrow0}
\ee^{-rt}\EE^x\widehat{\sV}_\lambda(X_t)\\
&=\widehat{\sV}_\lambda(x).
\end{aligned}
\]
Letting $\lambda\uparrow\infty$ yields
\[
\liminf_{t\downarrow0}
\ee^{-rt}\EE^x\widehat{\sW}(X_t)
\ge\widehat{\sW}(x).
\]
Together with the reverse inequality for the $\limsup$,
this establishes the small-time normalization.
Thus $\widehat{\sW}$, which is nonnegative and Borel
measurable, is $r$-excessive in the extended sense.
\end{proof}

\subsection{Proof details for Theorem~\ref{thm:poisson-to-classical}}
\label{app:proof:thm:poisson-to-classical}

\begin{proof}
Recall the reduced problem with zero running reward and terminal reward
$\widehat{g} = (g-R_rf)^+$ and its corresponding reduced value functions
from~\eqref{eq:reduced-values}: the classical value $\widehat{\sJ}$, Poisson value
$\widehat{\sV}_\lambda$ and its high-intensity limit $\widehat{\sW}$.
Proposition~\ref{prop:classical-reduction} says these are nonnegative; moreover, adding $R_rf$ gives
the original value functions: $\sJ$, $\sV_\lambda$ and $\sW$, respectively.

Suppose first that $\sW=\sJ$. Since immediate stopping is admissible in the
classical problem, $\sJ\ge g$, and hence $\sW\ge g$.

Conversely, suppose that $\sW\ge g$.
Since $0 \le \widehat{\sW} = \sW -R_rf$ (Proposition~\ref{prop:classical-reduction}),  $\widehat{\sW}$ is lower bounded by both $0$ and $ g - R_rf$, i.e., 
\[
    \widehat{\sW}\ge(g-R_rf)^+=\widehat g.
\]
For every $\tau\in\calT$,
Lemma~\ref{lem:limiting-value-stopping-domination} gives
\[
\begin{aligned}
    \EE^x\left[
        \ee^{-r\tau}\widehat g(X_\tau)1_{\{\tau<\infty\}}
    \right]
    &\le
    \EE^x\left[
        \ee^{-r\tau}\widehat{\sW}(X_\tau)1_{\{\tau<\infty\}}
    \right] \\
    &\le\widehat{\sW}(x).
\end{aligned}
\]
Taking the supremum over $\tau\in\calT$ gives
$\widehat{\sJ}\le\widehat{\sW}$. The comparison
\eqref{eq:poisson-below-classical} gives the reverse inequality. Thus
$\widehat{\sW}=\widehat{\sJ}$, and adding $R_rf$ to both sides yields $\sW=\sJ$.

It remains to prove the sufficient condition. By the reduced
fixed-point equation in Lemma~\ref{lem:reduced-post-fixed-point},
\[
    \widehat{\sV}_\lambda
    =\lambda R_{r+\lambda}
      \max\{\widehat g,\widehat{\sV}_\lambda\}
    \ge\lambda R_{r+\lambda}\widehat g.
\]
Taking $\lambda\uparrow\infty$ yields $\widehat{\sW}$ on the left. Thus, if $\widehat g$ is Poisson lower semicontinuous, then
\[
    \widehat{\sW}
    \ge\limsup_{\lambda\uparrow\infty}
       \lambda R_{r+\lambda}\widehat g
    \ge\widehat g.
\]
Since $\widehat{\sW}\ge\widehat g\ge g-R_rf$, it follows that
$\sW\ge g$. The equivalence proved above gives $\sW=\sJ$, and
$\sV_\lambda\uparrow\sW$ gives the claimed convergence.
\end{proof}

\subsection{Proof details for Lemma~\ref{lem:poisson-lsc-original-reward}}
\label{app:proof:lem:poisson-lsc-original-reward}

\begin{proof}
Set $\widehat g:=(g-R_rf)^+$. By Proposition~\ref{prop:classical-reduction},
$\widehat g\in\calL_{r+1}^1$, which supplies the integrability required in
Definition~\ref{def:poisson-lsc}. We treat two cases: (a) $g$ is Poisson
lower semicontinuous; (b) $g$ satisfies the small-time
condition~\eqref{eq:small-time}, which covers lower semicontinuous $g$ by
right-continuity of $X$. Case~(b) does not reduce to case~(a):
Lemma~\ref{lem:lsc-poisson-lsc} turns the small-time condition into Poisson
lower semicontinuity only for functions that are bounded below, and $g$ need
not be. In case~(b) we therefore transfer the small-time condition from $g$ to
the nonnegative function $\widehat g$, and apply
Lemma~\ref{lem:lsc-poisson-lsc} to $\widehat g$ instead.

\emph{Case (a): $g$ is Poisson lower semicontinuous.} We first show that
\[
    \nu R_\nu R_rf(x)\longrightarrow R_rf(x)
    \qquad\text{as }\nu\uparrow\infty.
\]
For $\nu>r$, the resolvent equation gives
$(\nu-r)R_\nu R_rf=R_rf-R_\nu f$, and therefore
\[
    \nu R_\nu R_rf
    =\frac{\nu}{\nu-r}\bigl(R_rf-R_\nu f\bigr).
\]
Since $f\in\calL_r^1$, dominated convergence yields $R_\nu f(x)\to0$ as
$\nu\uparrow\infty$, which gives the claim.

Because $X$ has infinite lifetime, $\nu R_\nu1=1$, so $\nu R_\nu$ is a
probability kernel. Jensen's inequality for the convex positive-part map gives
\[
    \nu R_\nu\widehat g
    =\nu R_\nu(g-R_rf)^+
    \ge
    \bigl(\nu R_\nu g-\nu R_\nu R_rf\bigr)^+.
\]
Take the limit superior as $\nu\uparrow\infty$. Since
$\nu R_\nu R_rf(x)\to R_rf(x)$ and the positive-part map is continuous and
nondecreasing, Poisson lower semicontinuity of $g$ gives
\[
    \limsup_{\nu\uparrow\infty}\nu R_\nu\widehat g(x)
    \ge\Bigl(\limsup_{\nu\uparrow\infty}\nu R_\nu g(x)-R_rf(x)\Bigr)^+
    \ge\bigl(g(x)-R_rf(x)\bigr)^+
    =\widehat g(x).
\]
Hence $\widehat g$ is Poisson lower semicontinuous.

\emph{Case (b): $g$ satisfies the small-time condition.} The argument in the proof of Proposition~\ref{prop:poisson-potential-excessiveness}, applied to $f^+$ and $f^-$, shows that $R_rf^+$ and
$R_rf^-$ are finite $r$-excessive functions. Since $X$ is a Hunt process,
their compositions with $X$ have almost-surely right-continuous paths; see
\cite[Thm.~II(2.12)]{blumenthal2007markov}. Thus $R_rf(X_t)\to R_rf(x)$
almost surely under $\PP^x$ as $t\downarrow0$, and, since the positive-part
map is continuous and nondecreasing,
\[
\liminf_{t\downarrow0}\widehat g(X_t)
\ge\Bigl(\liminf_{t\downarrow0}g(X_t)-R_rf(x)\Bigr)^+
\ge\widehat g(x)
\qquad\PP^x\text{-a.s.}
\]
Since $\widehat g\ge0$ and $\widehat g\in\calL_{r+1}^1$,
Lemma~\ref{lem:lsc-poisson-lsc} shows that $\widehat g$ is Poisson lower
semicontinuous.
\end{proof}

\subsection{Proof details for Lemma~\ref{lem:excessive-implies-supermedian}}
\label{app:proof:lem:excessive-implies-supermedian}

\begin{proof}
For every $\mu>0$, the excessive inequality gives
\[
\mu R_{r+\mu}h(x)
=
\int_0^\infty
\mu\ee^{-\mu t}
\bigl(\ee^{-rt}\EE^x h(X_t)\bigr)\,\dd t
\le h(x).
\]
This proves the supermedian inequality in the extended sense.
If $h$ is finite-valued, $0\le R_{r+\mu}h(x)\le h(x)/\mu<\infty$, so
$h\in\calL_{r+\mu}^1$. Hence $h$ is $r$-supermedian.
\end{proof}

\subsection{Proof details for Theorem~\ref{thm:dynkin-characterization}}
\label{app:proof:thm:dynkin-characterization}

\begin{proof}
Recall $\widehat g$, $\widehat{\sJ}$ and $\widehat{\sW}$
from~\eqref{eq:reduced-values}; by Proposition~\ref{prop:classical-reduction},
$\widehat{\sJ}=\sJ-R_rf$ and $\widehat{\sW}=\sW-R_rf$.
For the domination assertion, fix $h\in\MD(f,g)$ and write
$\widehat h:=h-R_rf$. By definition, $\widehat h$ is $r$-excessive and
therefore nonnegative. Since $h\ge g$,
\[
    \widehat h\ge(g-R_rf)^+=\widehat g.
\]
For every $\tau\in\calT$,
Lemma~\ref{lem:excessive-stopping-domination} gives
\[
    \EE^x\left[
        \ee^{-r\tau}\widehat g(X_\tau)1_{\{\tau<\infty\}}
    \right]
    \le
    \EE^x\left[
        \ee^{-r\tau}\widehat h(X_\tau)1_{\{\tau<\infty\}}
    \right]
    \le \widehat h(x).
\]
Taking the supremum over $\tau\in\calT$ and using
Proposition~\ref{prop:classical-reduction} yields
$\widehat{\sJ}\le\widehat h$, that is, $\sJ\le h$. Never stopping gives
$\sJ\ge R_rf$, which is finite-valued. Since $h$ is also finite-valued,
$\sJ$ is finite-valued whenever the Dynkin class is nonempty.

Now suppose that $\widehat g$ is Poisson lower semicontinuous and
that $\sJ$ is finite-valued. Theorem~\ref{thm:poisson-to-classical} gives
$\sW=\sJ$. Hence
$\widehat{\sJ}=\widehat{\sW}$ is finite-valued, and
Lemma~\ref{lem:limiting-value-stopping-domination} shows that it is
$r$-excessive. Immediate stopping gives $\sJ\ge g$. Thus
$\sJ\in\MD(f,g)$, and the domination assertion above
shows that $\sJ$ is the pointwise least member of this class.
\end{proof}

\section{Proofs and details for Section~\ref{sec:examples}: Illustrations of the theory}
\label{app:proofs-examples}

\subsection{Details for Example~\ref{ex:double-exponential-verification}}
\label{app:details:ex:double-exponential-verification}

Put $\nu:=r+\lambda$ and define the symmetric exponential-jump averaging
operator
\[
(Kh)(x):=\frac{\alpha}{2}\int_{\RR}\ee^{-\alpha|y|}h(x+y)\,\dd y.
\]
The state process has total jump intensity $\kappa$. Conditioning the
$\nu$-resolvent on the first state jump shows that the Poisson hitting-value
equation for the stopping set
$\calS_a=(-\infty,-a]\cup[a,\infty)$ is equivalent to
\begin{equation}
\label{eq:double-exp-renewal}
(\nu+\kappa)V-\kappa KV
=\lambda\bigl(1_{\calS_a}|\cdot|+1_{(-a,a)}V\bigr).
\end{equation}
For functions of at most linear growth, $F:=KV$ is continuously
differentiable and satisfies, away from the joining points,
\[
F''=\alpha^2(F-V).
\]
Hence, on $|x|<a$, equation~\eqref{eq:double-exp-renewal} gives
\[
V''=\beta^2V,
\qquad
\beta=\alpha\sqrt{\frac r{r+\kappa}},
\]
whereas for $x>a$ it gives
\[
V''=\gamma_\lambda^2V
-\frac{\lambda\alpha^2}{\nu+\kappa}x,
\qquad
\gamma_\lambda
=\alpha\sqrt{\frac \nu{\nu+\kappa}}.
\]
By symmetry and the growth condition, a continuous candidate that changes
from continuation to stopping at $a$ must therefore have the form
\begin{equation}
\label{eq:double-exp-general-form}
V(x)=
\begin{cases}
C\cosh(\beta x),& |x|<a,\\[1ex]
\displaystyle \frac{\lambda}{\nu}|x|
+B \ee^{-\gamma_\lambda(|x|-a)},& |x|\ge a.
\end{cases}
\end{equation}
Continuity at a switching point forces value matching; it need not be assumed. Indeed, continuity of $KV$ and the two region-wise forms of~\eqref{eq:double-exp-renewal} give
\[
(r+\kappa)V(a^-)=(\nu+\kappa)V(a^+)-\lambda a.
\]
If $V$ is continuous at $a$, then $\nu=r+\lambda$ makes this identity equivalent to $V(a)=a=g(a)$. Hence
\[
C=\frac{a}{\cosh(\beta a)},
\qquad
B=\frac r\nu a.
\]
Thus value matching is a consequence of continuity of the optimal candidate; no smooth-fit condition is imposed.
The function $KV$ and its first derivative are continuous. Continuity of
$KV$ at $a$ follows automatically from $V(a)=a$; continuity of $(KV)'$
gives
\begin{equation}
\label{eq:double-exp-boundary}
a\left[
\nu(r+\kappa)\beta\tanh(\beta a)
+r(\nu+\kappa)\gamma_\lambda
\right]=\lambda\kappa.
\end{equation}
The left-hand side is strictly increasing from zero to infinity, so this
equation has a unique positive root $a=a_\lambda$. Substitution yields
exactly \eqref{eq:double-exp-poisson-value}. Conversely, the resulting piecewise
function satisfies the value equation~\eqref{eq:double-exp-renewal}, as on each of
the three regions it satisfies the differential equation, while the matching conditions make the corresponding expressions for $KV$ and
$(KV)'$ agree at $\pm a_\lambda$. The difference from the actual convolution
then solves $F''=\alpha^2F$ globally and has
at most linear growth, so it vanishes identically.

It remains to verify the stop--continue inequalities. On
$0\le x<a_\lambda$,
\[
V_\lambda'(x)
\le a_\lambda\beta\tanh(\beta a_\lambda)
<\frac{\lambda\kappa}{(r+\lambda)(r+\kappa)}<1.
\]
Since $V_\lambda(a_\lambda)=a_\lambda$, this implies
$V_\lambda(x)>x$ for $0\le x<a_\lambda$. On $x>a_\lambda$,
\[
x-V_\lambda(x)
=\frac r{r+\lambda}
\left[x-a_\lambda
 \ee^{-\gamma_\lambda(x-a_\lambda)}\right]>0.
\]
Symmetry gives the inequalities on the negative half-line. Also
$V_\lambda$ has at most linear growth, and
$\EE^x|X_t|\le |x|+\kappa t/\alpha$, so $V_\lambda\in\calH_r$.
Corollary~\ref{cor:post-verification} therefore applies.

Differentiating \eqref{eq:double-exp-poisson-value} on the two sides of the
positive threshold and using \eqref{eq:double-exp-boundary} gives
\[
V_\lambda'(a_\lambda+)-V_\lambda'(a_\lambda-)
=
\frac{r\lambda(1+a_\lambda\gamma_\lambda)}
{(r+\lambda)(r+\kappa)}>0,
\]
which proves the failure of smooth fit stated in the example.

Finally, divide \eqref{eq:double-exp-boundary} by $\lambda$.
The roots $a_\lambda$ are bounded for large $\lambda$, and every limit point
solves
\begin{equation}
\label{eq:double-exp-classical-boundary}
a\left[(r+\kappa)\beta\tanh(\beta a)+r\alpha\right]=\kappa.
\end{equation}
The left-hand side is strictly increasing, so the root is unique and
$a_\lambda\to a_\infty$. Passing to the limit in
\eqref{eq:double-exp-poisson-value} gives
\begin{equation}
\label{eq:double-exp-classical-value}
\sJ(x)=
\begin{cases}
\displaystyle
a_\infty\frac{\cosh(\beta x)}{\cosh(\beta a_\infty)},
& |x|<a_\infty,\\[2ex]
|x|,& |x|\ge a_\infty.
\end{cases}
\end{equation}
The classical derivative jump is then
\[
1-a_\infty\beta\tanh(\beta a_\infty)
=
\frac{r(1+\alpha a_\infty)}{r+\kappa}>0.
\]

\subsection{Proof details for Proposition~\ref{prop:reward-robustness}}
\label{app:proof:prop:reward-robustness}

\begin{proof}
Fix $\tau\in\calT_\lambda$. The terms involving $f$ cancel, and the
absolute difference between the two terms involving $g$ contributions is at most
\[
\EE^x\!\left[
\ee^{-r\tau}|g-\widetilde g|(X_\tau)1_{\{\tau<\infty\}}
\right].
\]
Since $\tau$ can occur only at a Poisson arrival,
\begin{align*}
&\EE^x\!\left[
\ee^{-r\tau}|g-\widetilde g|(X_\tau)1_{\{\tau<\infty\}}
\right]\\
&\qquad\le
\EE^x\!\left[
\sum_{i=1}^\infty \ee^{-rT_{i,\lambda}}
|g-\widetilde g|(X_{T_{i,\lambda}})
\right]
=\lambda R_r|g-\widetilde g|(x),
\end{align*}
where the last equality is the Campbell formula. We can take a supremum over
$\tau\in\calT_\lambda$, which gives~\eqref{eq:value-reward-lipschitz}. If $g=\widetilde g$ \Rae, then Lemma~\ref{lem:resolvent-null} gives
$R_r|g-\widetilde g|=0$. The right-hand
side thus vanishes for every $\lambda>0$.
\end{proof}

\end{appendix}

\end{document}